\pdfoutput=1
\documentclass{agn_article}
\usepackage[lastauthorbreak=false]{agn_all}
\pgfplotsset{compat=1.18}
\usepackage{graphicx}
\usepackage{booktabs}
\usepackage{placeins}
\usepackage[hidelinks]{hyperref}
\usepackage{caption}
\makeatletter
\g@addto@macro{\UrlBreaks}{\do\=\do\&\do\_}
\patchcmd{\maketitle}{\parbox{.833\textwidth}}{\parbox{.94\textwidth}}{}{}
\patchcmd{\maketitle}{\large}{\normalsize}{}{}
\patchcmd{\@authors@readnextauthorchar}{\if@authors@lastauthorbreak\linebreak\else\nolinebreak\quad\nolinebreak\fi~\if@authors@german und\else and\fi~\quad}{\\\if@authors@german und\else and\fi\\}{}{\PackageError{v10}{author patch failed}{}}
\newcommand{\cofirst}{$^{,\dagger}$}
\makeatother

\newcommand{\gred}{g^{\rm red}}

\newcommand{\gredtilde}{\gtilde^{\,\rm red}}
\newcommand{\TBiot}{T_{\rm Biot}}
\newcommand{\tBiot}{t_{\rm Biot}}

\newcommand{\citet}[2][]{\citeauthor{#2} \cite[#1]{#2}}

\DeclareFontFamily{U}{wasy}{}
\DeclareFontFamily{U}{bbold}{}
\DeclareFontShape{U}{bbold}{m}{n}{<-5.5> bbold5 <5.5-6.5> bbold6 <6.5-7.5> bbold7 <7.5-8.5> bbold8 <8.5-9.5> bbold9 <9.5-11> bbold10 <11-14.5> bbold12 <14.5-> bbold17}{}
\DeclareFontShape{U}{wasy}{m}{n}{<-5.5> wasy5 <5.5-6.5> wasy6 <6.5-7.5> wasy7 <7.5-8.5> wasy8 <8.5-9.5> wasy9 <9.5-> wasy10}{}
\DeclareFontShape{U}{wasy}{b}{n}{<-> wasyb10}{}
\begin{document}
\title{Dead-load planar stress structural stability in incompressible hyperelasticity: surprising in-plane wrinkling in planar tension}
\hypersetup{pdftitle={Dead-load planar stress structural stability in incompressible hyperelasticity: surprising in-plane wrinkling in planar tension}}

\defineaffiliation{bmsd}{%
	Institute for Structural Mechanics and Dynamics, Technical University Dortmund, August-Schmidt-Str.~8, 44227 Dortmund, Germany, email: \href{mailto:jendrik.voss@tu-dortmund.de}{jendrik.voss@tu-dortmund.de}%
}

\defineaffiliation{portsmouth}{%
	Cardiovascular Engineering Research Lab (CERL), School of Electrical and Mechanical Engineering, University of Portsmouth, Anglesea Road, Portsmouth, PO1 3DJ, United Kingdom%
}
\defineauthor{benam}{Afshin~Anssari-Benam}{portsmouth}{afshin.anssari-benam@port.ac.uk}

\defineaffiliation{tongji}{%
	School of Aerospace Engineering and Applied Mechanics, Tongji University, Shanghai 200092, China, emails: \href{mailto:2512255@tongji.edu.cn}{2512255@tongji.edu.cn} (D.~Bai), \href{mailto:kaizhang@tongji.edu.cn}{kaizhang@tongji.edu.cn} (K.~Zhang)%
}
\defineauthor{bai}{Dongxin~Bai}{tongji}{2512255@tongji.edu.cn}
\defineauthor{zhang}{Kai~Zhang}{tongji}{kaizhang@tongji.edu.cn}

\defineaffiliation{bingen}{%
	Mechanical Engineering, University of Applied Sciences Bingen, Berlinstr.~109, 55411~Bingen, Germany, email: \href{mailto:h.baaser@th-bingen.de}{h.baaser@th-bingen.de}%
}
\defineauthor{baaser}{Herbert~Baaser}{bingen}{h.baaser@th-bingen.de}

\defineaffiliation{agn}{%
	Chair for Nonlinear Analysis and Modeling, Faculty of Mathematics, University of Duisburg-Essen, Thea-Leymann-Str.~9, 45127~Essen, Germany, email: \href{mailto:patrizio.neff@uni-due.de}{patrizio.neff@uni-due.de}%
}
\defineauthor{neff}{Patrizio~Neff}{agn}{patrizio.neff@uni-due.de}

\makeatletter
\appto\@authors@author@vossd{\cofirst}
\appto\@authors@author@bai{\cofirst}
\makeatother
\knownauthors[benam]{vossd,bai,benam,baaser,zhang,neff}
\date{\vspace{-1.0em}December 31, 2026}

\maketitle
\begingroup
\renewcommand{\thefootnote}{\fnsymbol{footnote}}%
\footnotetext[2]{These authors contributed equally to this work.}%
\endgroup
\vspace{-1.1em}

\begin{abstract}
    \noindent
    Dead-load structural instabilities in incompressible isotropic hyperelasticity separate local constitutive inequalities from equilibrium uniqueness under prescribed reference tractions. Global positive definiteness $\D^2\gred \in \Sym^{++}(2)$ of the plane-stress reduced energy $\gred(x,y) \colonequals g\bigl(x,y,(xy)^{-1}\bigr)$ with $g(\lambda_1,\lambda_2,\lambda_3) = W\bigl(\diag(\lambda_1,\lambda_2,\lambda_3)\bigr)$ on $\Rp^2 \colonequals (0,\infty)^2$ ensures strict monotonicity and global injectivity of the active Biot stress along all three classical Treloar modes and simultaneously excludes uniaxial Consid\`ere (1885) necking, equibiaxial Treloar--Kearsley bifurcation, and in-plane wrinkling under planar tension. Global strict convexity of $\gred$ on $\Rp^2$ is incompatible with tension--compression symmetry $W(F) = W(F^{-1})$ for any objective isotropic incompressible energy, while positive-weight Ogden models with all $\alpha_n \ge 1$ have strictly convex reduced energies. For multi-term fits with negative or sub-linear exponents, convexity depends on the coefficients. For planar tension of incompressible Mooney--Rivlin strips ($W(F) = c_1(I_1 - 3) + c_2(I_2 - 3)$), aligned plane-strain and plane-stress formulations yield closed $2 \times 2$ finite-strip dispersion relations for each model. For equal coefficients ($c_1 = c_2$), short-wave in-plane wrinkling occurs at $\lambda \approx 2.090$ in plane stress and $\lambda \approx 2.093$ in plane strain. In the incompressible plane-stress membrane half-space, whenever the Hessian $\D^2\gred(x,1)$ of the reduced energy is positive definite (so $\det\D^2\gred(x,1) > 0$), the transverse nominal stress $t_2^{\rm ps}$ must exceed the axial stress $t_1^{\rm ps}$ for in-plane wrinkling. For $c_1=c_2$ the stresses cross at $x=2$, before the membrane surface mode becomes neutral at $x\approx2.0903$. Wrinkling persists for $0<c_2/c_1\le1/3$, where $\D^2\gred(x,1)$ stays positive definite along the entire planar-tension path. Three-dimensional mixed finite-element calculations verify post-Consid\`ere hourglass necking of a nearly incompressible quadratic Hencky bar (despite TSTS-M$^{++}$) and show predominantly in-plane wrinkles at onset at the loaded edge of thin Mooney--Rivlin strips. The direct exponential hyper-Hooke Carroll energy guarantees $\D^2\gred \in \Sym^{++}(2)$ on $\Rp^2$ and preserves planar-tension stability in its compressible extension under two additional volumetric bounds. Testing the predicted edge mode calls for experiments under uniform dead traction. By Occam's razor, absent reproducible evidence for spontaneous dead-load symmetry breaking, energies with globally strictly convex $\gred$ are preferable.
\end{abstract}
\\[.65em]
\par\vspace{1.4em}

{\parskip=-0.4mm\tableofcontents}

\section{Introduction}
\label{sec:introduction}

%
Dead-load structural instabilities in incompressible isotropic hyperelasticity separate local material stability conditions from global equilibrium uniqueness. Classical constitutive criteria such as polyconvexity \cite{ball1976convexity}, Legendre--Hadamard ellipticity, Hill's logarithmic inequality \cite{Hill68,hill1970}, strict true-stress--true-strain monotonicity (TSTS-M$^{++}$) \cite{agn_wollner2025search,agn_wollner2026concurrent,agn_voss2026TBiotLog,bai2026hyperhooke,bai2026carroll}, and commercial finite-element stability diagnostics \cite{ADINA2012} control local material response or existence of energy minimizers, yet they do not guarantee uniqueness under prescribed reference tractions. Three canonical tensile loading modes expose this separation. In uniaxial tension, a turning point of the nominal (Biot) stress curve marks the Consid\`ere necking threshold \cite{considere1885,hutchinson1983necking}. In equibiaxial dead-load tension, symmetric square sheets (and symmetrically dead-loaded three-dimensional bodies) bifurcate into asymmetric homogeneous states in the Treloar--Kearsley instability \cite{treloar1948stresses,rivlin1974stability,ball1983bifurcation,kearsley1986asymmetric,ogden1987stability,tarantino2006asymmetric,Steigmann_TK,ciambella2026stable}. In planar tension (pure shear), where one in-plane stretch $\lambda_1 = x > 1$ increases under constant reference traction while the transverse stretch is held at $\lambda_2 = 1$ and the thickness face remains traction-free, loaded edges can develop spatially periodic surface wrinkles \cite{Biot1963,Biot1965Book,OgdenBook}. Understanding how one constitutive criterion controls all three tensile modes is essential for selecting physically admissible elastic strain-energy functions.

\looseness=-1
At the constitutive level, plane-stress response splits sharply between convexity in principal stretches and convexity in logarithmic stretches. For an isotropic incompressible strain energy with spectral representation $g(\lambda_1,\lambda_2,\lambda_3)$ on $\Rp^3 \colonequals (0,\infty)^3$, writing $(x,y) = (\lambda_1,\lambda_2) \in \Rp^2$ and eliminating the thickness stretch $\lambda_3 = (xy)^{-1}$ under vanishing thickness principal Biot stress ($t_3^{\rm ps} = 0$, superscript ``$\mathrm{ps}$'' denoting plane stress rather than pure shear) defines the plane-stress reduced energy $\gred(x,y) \colonequals g\bigl(x,y,(xy)^{-1}\bigr)$, where $g(\lambda_1,\lambda_2,\lambda_3) = W\bigl(\diag(\lambda_1,\lambda_2,\lambda_3)\bigr)$ and $W$ is the isotropic incompressible elastic energy. Its gradient with respect to $(x,y)$ equals the in-plane principal Biot-stress vector $\D\gred(x,y) = (t_1^{\rm ps}, t_2^{\rm ps})^T$, and positive definiteness of the Hessian $\D^2\gred(x,y)$ of the plane-stress reduced energy throughout $\Rp^2$ implies global strict convexity of $\gred$, a criterion partially enforced through iso-energy contour convexity in elastomer and soft-tissue modeling \cite{ABB_Model_1,ABB_Model_2,anssari2023large,anssari2023comparative}. Recent analyses of Biot-stress monotonicity, Hill's inequality, and concurrent constitutive compatibility \cite{agn_voss2026TBiotLog,agn_voss2026monotonicity,agn_wollner2025search,agn_wollner2026concurrent,baaser2026hyperelastic}, together with the constitutive stability synthesis connecting uniaxial necking, Treloar--Kearsley bifurcation, and $\D^2\gred \in \Sym^{++}(2)$ in \cite{neff2024hauptproblem_slides} and the dedicated analysis of avoiding the Treloar--Kearsley bifurcation in \cite{voss2026tk}, show that positive definiteness of $\D^2\gred$ in principal stretches is neither implied by nor equivalent to positive definiteness of $\D^2\gredtilde$ for the logarithmic representation $\gredtilde(\xi,\eta) \colonequals \gred(e^\xi, e^\eta)$ in logarithmic stretches $(\xi,\eta) = (\log x, \log y)$. Two classical energies make this dichotomy explicit. The incompressible quadratic Hencky energy \cite{Hencky1928,neff2015henckymain} satisfies global logarithmic convexity and strict TSTS-M$^{++}$, yet it suffers equibiaxial Treloar--Kearsley bifurcation at common in-plane stretch $\lambda_1 = \lambda_2 = s = e^{1/3} \approx 1.3956$ and uniaxial Consid\`ere necking at $\lambda_1 = e \approx 2.7183$. Conversely, the incompressible Mooney--Rivlin energy $W(F) = c_1(I_1 - 3) + c_2(I_2 - 3)$ ($I_1 = \norm{F}^2$, $I_2 = \norm{\Cof F}^2$, $c_1, c_2 > 0$) is polyconvex and globally Hill-monotone, yet $\D^2\gred$ loses positive definiteness in equibiaxial tension and, for $c_2/c_1 > 1/3$, along the planar-tension path. Global principal-stretch convexity $\D^2\gred \in \Sym^{++}(2)$ on $\Rp^2$ therefore provides a single sufficient condition excluding all three tensile dead-load instabilities.

Planar tension leads to two boundary-value questions beyond homogeneous reduced-energy analysis. For the Mooney--Rivlin model with $c_1 = c_2$, the determinant $\det\D^2\gred(x,1)$ vanishes at planar-tension stretch $x = s_\ast \approx 2.22512$, marking the plane-stress ($t_3^{\rm ps} = 0$) homogeneous-to-homogeneous biaxial bifurcation threshold of a laterally unconstrained sheet (analogous to the plane-strain biaxial bifurcation analyzed in \cite{ogden1985biaxial}). On a rectangular strip $[0,a_1]\times[0,a_2]\times[-a_3/2,a_3/2]$ in reference coordinates $(X_1,X_2,X_3)$ with displacement $u = (u_1,u_2,u_3)^T$, holding the transverse ends $X_2 \in \{0, a_2\}$ at $u_2 = 0$ blocks that homogeneous secondary biaxial branch $y_{\rm sec}(x) < 1$ ($x > s_\ast$), whereas non-homogeneous incremental deformations can still produce loaded-edge surface wrinkles \cite{Biot1963,dowaikh1990surface}. Unlike classical plane-strain uniaxial free-edge bifurcation \cite{hill1975bifurcation,OgdenBook} or compression-induced out-of-plane wrinkling of clamped stretched sheets \cite{cerda2003geometry,puntel2011wrinkling,healey2013wrinkling}, the in-plane membrane edge mode under purely tensile dead loading has, to the best of our knowledge, not been reported previously. How do the finite-width dispersion curves of a thick-block plane-strain strip ($u_3 = 0$) and a thin-sheet plane-stress strip (vanishing incremental thickness first Piola--Kirchhoff stress, $\delta (S_1)_{33} = 0$, where $S_1 = \D_F W - p F^{-T}$ in incompressible elasticity) connect homogeneous convexity thresholds to half-space surface complementing thresholds, and does the edge mode persist for $0<c_2/c_1\le1/3$, where the Hessian $\D^2\gred$ of the reduced energy stays positive definite along planar tension (i.e., $\D^2\gred(x,1) \in \Sym^{++}(2)$)? How much out-of-plane displacement accompanies the leading modes of a three-dimensional strip with traction-free thickness faces, and how do the competing post-bifurcation branches evolve?

The constitutive origin of planar-tension wrinkling in Mooney--Rivlin solids suggests a remedy through the second invariant. Along the planar-tension path $(x, 1, x^{-1})$, the linear $c_2\.I_2$ term generates quadratic transverse nominal Biot stress growth $t_2^{\rm ps}(x,1) \sim 2\.c_2\.x^2$, which eventually overtakes the linear axial stress $t_1^{\rm ps}(x,1) \sim 2\.(c_1 + c_2)\.x$ for every $c_2 > 0$. For $x > 1$, the symmetric in-plane reference shear stiffness $\mathcal{A}_{1212} + \mathcal{A}_{1221} = (t_1^{\rm ps} - t_2^{\rm ps})/(x - 1)$ (with $\mathcal{A}_{ijkl} = \partial (S_1)_{ij}/\partial F_{kl}$) vanishes at the nontrivial nominal stress crossover $t_1^{\rm ps} = t_2^{\rm ps}$ and becomes negative once $t_2^{\rm ps} > t_1^{\rm ps}$. Even while $\det\D^2\gred(x,1) > 0$, this negative symmetric shear stiffness allows the membrane half-space surface complementing determinant to vanish at a larger stretch, before (or without) homogeneous loss of reduced-energy convexity. Replacing $I_2$ by the square-root cofactor invariant $\sqrt{I_2}$ from Carroll's constitutive basis \cite{carroll2011strain} reduces the transverse growth from quadratic to linear in $x$. Embedding this basis in the compressible direct exponential hyper-Hooke Carroll energy \cite{bai2026carroll}, formulated within the polyconvex TSTS-M$^{++}$ hyper-Hooke framework \cite{bai2026hyperhooke,xie2026polyconvex}, retains high accuracy on Treloar's rubber data together with polyconvexity and TSTS-M$^{++}$. It remains to find an explicit parameter condition that excludes uniaxial necking, equibiaxial bifurcation, and planar-tension wrinkling at all tensile stretches.

\begin{figure}[htbp]
    \centering
    \includegraphics[width=\linewidth]{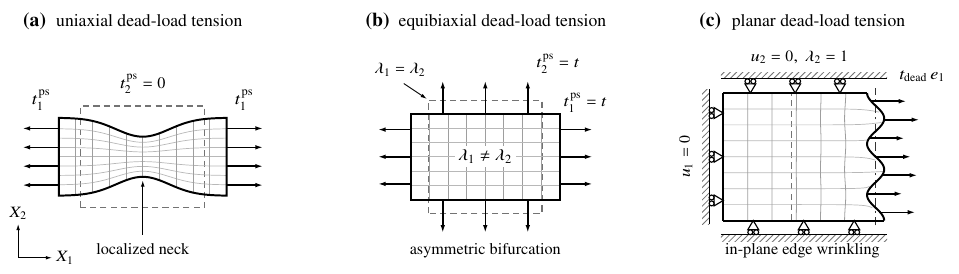}
    \caption{Overview of the three canonical dead-load tensile boundary-value problems examined across this study (dashed lines indicate undeformed or symmetric reference states; the dash-dotted line in~(c) marks the mean flat loaded edge). (a) Uniaxial dead-load tension of a prismatic bar with traction-free lateral faces ($t_2^{\rm ps} = t_3^{\rm ps} = 0$), leading to Consid\`ere peak instability and post-fold hourglass snap-back necking in logarithmically convex energies such as the quadratic Hencky solid (Sections~\ref{sec:considere} and~\ref{sec:hencky3dNecking}; Fig.~\ref{fig:s3_hencky_3d_necking} and Supplementary Video~1). (b) Equibiaxial dead-load tension of a square sheet with traction-free thickness faces ($t_3^{\rm ps} = 0$) under equal reference tractions $t_1^{\rm ps} = t_2^{\rm ps} = t$, admitting asymmetric homogeneous Treloar--Kearsley equilibria ($\lambda_1 \neq \lambda_2$; Sections~\ref{sec:ADINA} and~\ref{sec:unifiedConvexity}, Appendix~\ref{app:adina}). (c) Planar-tension strip of reference dimensions $a_1 \times a_2 \times a_3$ with roller back ($u_1 = 0$ on $X_1 = 0$), frictionless lateral guides ($u_2 = 0$ on $X_2 \in \{0, a_2\}$ enforcing $\lambda_2 = 1$ in the homogeneous base state with tensile reaction $t_2^{\rm ps} > 0$), and traction-free thickness faces ($X_3 = \pm a_3/2$): whereas rigid pure-shear clamps lock the loaded edge flat, uniform nominal dead traction $t_{\mathrm{dead}}\,e_1$ on $X_1 = a_1$ leaves both in-plane edge displacement traces $(u_1, u_2)$ free, permitting loaded-edge in-plane wrinkling once $t_2^{\rm ps} > t_1^{\rm ps}$ softens the symmetric shear channel sufficiently (Sections~\ref{sec:analyticalBifurcation}--\ref{sec:3dVerification}; Figs.~\ref{Wrinkle_Profile}--\ref{fig:baaser_model_20} and~\ref{fig:s5_1}--\ref{fig:s5_global_minimizer}; Supplementary Videos~2 and~3).}
    \label{fig:intro_deadload_regimes}
\end{figure}

\looseness=-1
Four linked results answer these questions across Sections~\ref{sec:planeStressConvexity}--\ref{sec:3dVerification} and Appendices~\ref{app:adina} and~\ref{app:globalLowerBound}, with the three dead-load tensile boundary-value regimes contrasted schematically in Fig.~\ref{fig:intro_deadload_regimes}. First, for any isotropic incompressible solid, global positive definiteness $\D^2\gred \in \Sym^{++}(2)$ on $\Rp^2$ makes the active Biot stress strictly increasing and uniquely invertible along all three classical Treloar modes. It implies the strict planar stress ordered-forces inequality and simultaneously excludes uniaxial Consid\`ere necking \cite{considere1885}, equibiaxial Treloar--Kearsley bifurcation, and tensile dead-load planar-tension in-plane wrinkling ($x > 1$). By contrast, global strict convexity of $\gred$ on $\Rp^2$ is incompatible with tension--compression inversion symmetry $W(F) = W(F^{-1})$ for any objective isotropic incompressible energy. Furthermore, an exact matrix congruence derived from the ADINA$^{\rm TM}$ theory formulation \cite[Section~3.8.8]{ADINA2012} (detailed together with the Bentley Communities benchmark examples in Appendix~\ref{app:adina}) proves that the commercial uniaxial and equibiaxial stability indicators are equivalent to $\D^2\gred \in \Sym^{++}(2)$ along these modes, whereas its constrained pure-shear check misses both the homogeneous planar-tension singularity $s_\ast$ and loaded-edge in-plane wrinkling. A constitutive comparison shows that positive-weight Ogden models with all exponents $\alpha_n \ge 1$ are structurally strictly convex, whereas multi-term elastomer Ogden calibrations with negative or sub-linear exponents no longer guarantee global convexity term by term, so convexity of $\gred$ depends on the coefficients. The Carroll-based direct exponential hyper-Hooke core \cite{carroll2011strain,bai2026hyperhooke,xie2026polyconvex,bai2026carroll} guarantees global strict convexity structurally whenever $C \le 2A$ with $A > 0$ and $B, C, k \ge 0$.

Second, aligning Ogden's spatial stream-function equations and solving the reference plane-stress membrane system yields closed $2 \times 2$ finite-strip dispersion relations for thick-block plane strain ($u_3 = 0$) and thin-sheet plane stress ($\delta (S_1)_{33} = 0$). For the incompressible plane-stress membrane half-space, if $\D^2\gred(x,1)$ is positive definite at a short-wave neutral stretch, then the nominal stresses must cross earlier ($t_1^{\rm ps} = t_2^{\rm ps}$) so that $t_2^{\rm ps} > t_1^{\rm ps}$ at neutrality. For $c_1 = c_2$, the finite-strip dispersion curves descend monotonically as the dimensionless wavenumber $k_2 a_1$ increases from $0^+$ to $\infty$, from $\sqrt{5} \approx 2.2361$ to $\lambda_{\mathrm{HS,3D}} = 2.0934$ in plane strain and from $s_\ast \approx 2.2251$ to $\lambda_{\mathrm{HS,2D}} = 2.0903$ in plane stress. Tensile in-plane wrinkling persists for $0 < c_2/c_1 \le 1/3$ even though $\det\D^2\gred(x,1) > 0$ holds for all $x > 1$. Testing whether this tensile loaded-edge mode occurs in elastomers calls for planar-tension experiments under uniform nominal dead tractions.

Third, a unified locking-free three-dimensional mixed finite-element framework verifies post-Consid\`ere hourglass snap-back necking of a nearly incompressible quadratic Hencky bar, contrasted with neck-free extension of the modulus-matched (Treloar-calibrated) direct exponential hyper-Hooke Carroll bar (Fig.~\ref{fig:s3_hencky_3d_necking} and Supplementary Video~1). Beyond a maximum overall elongation, both the axial load and the total end-to-end bar length retreat simultaneously as elastic shortening of the unloading outer shoulders outpaces localized elongation inside the softening neck.

On thin Ciarlet--Geymonat compressible Mooney--Rivlin strips, the three-dimensional calculations confirm predominantly in-plane loaded-edge wrinkling near $\lambda_{\mathrm{cr}} \approx 2.0913$, with the onset stretch changing by less than $3 \times 10^{-6}$ when doubling the strip length from $1 \times 20 \times 0.1$ to $1 \times 40 \times 0.1$ at fixed element size. The nonlinear Riks \cite{riks1979incremental} post-bifurcation branches exhibit shallow subcritical folds followed by restiffening (Figs.~\ref{fig:baaser_model_20}, \ref{fig:s5_1}, and~\ref{fig:s5_2} and Supplementary Video~2).

\looseness=-1
Fourth, for the incompressible direct exponential hyper-Hooke Carroll model, $C \le 2A$ ensures global strict convexity of $\gred$. In the compressible extension of Section~\ref{sec:hyperHooke}, $C \le 2A$ and two linear volumetric bounds preserve strict nominal stress ordering $(S_1)_{11} > (S_1)_{22} > 0$ and positive surface complementing determinants for all $\lambda > 1$ in planar tension. This stability is verified by three-field Hu--Washizu spectra up to $\lambda = 4.0$ and finite-amplitude perturbation snap-back tests at $\lambda \in \{2.5, 3.0\}$, and no in-plane wrinkling occurs up to $\lambda = 4.0$.

\looseness=-1
The paper separates pure continuum-mechanics analysis (Sections~\ref{sec:planeStressConvexity}--\ref{sec:analyticalBifurcation}) from unified three-dimensional mixed finite-element verification (Section~\ref{sec:3dVerification}) and constitutive selection conclusions (Section~\ref{sec:conclusion}), with two technical appendices (Appendices~\ref{app:adina} and~\ref{app:globalLowerBound}). Section~\ref{sec:planeStressConvexity} develops the plane-stress Biot, Cauchy, and engineering stress relations, connects $\D^2\gred$ to the ADINA$^{\rm TM}$ material stability check (with the full matrix congruence derivation and ADINA$^{\rm TM}$--Bentley benchmark comparisons deferred to Appendix~\ref{app:adina}), and contrasts principal-stretch convexity with logarithmic-stretch convexity. Section~\ref{sec:neckingConvexity} formulates the analytical uniaxial Consid\`ere necking criterion, links global strict convexity of $\gred$ to Treloar-mode Biot monotonicity, the planar stress ordered-forces inequality, planar-tension dead-load stability, and incompatibility with $W(F) = W(F^{-1})$, and compares Ogden power-law models with hyper-Hooke Carroll energies. Section~\ref{sec:analyticalBifurcation} derives closed-form thick-block plane-strain and thin-sheet plane-stress dispersion relations for planar tension, examines how the strip dimensions enter the neutral stretches (Figs.~\ref{Wrinkle_Profile} and~\ref{fig:strip_geometry_modes}), and explains why purely tensile dead loading produces in-plane surface wrinkling. Section~\ref{sec:3dVerification} summarizes the three-dimensional boundary-value problems and locking-free mixed variational setup (Section~\ref{sec:stripFormulation}, Fig.~\ref{fig:baaser_model_20}) and applies them to three benchmarks: three-dimensional uniaxial necking of the quadratic Hencky bar (Section~\ref{sec:hencky3dNecking}, Fig.~\ref{fig:s3_hencky_3d_necking}), planar-tension wrinkling onset, strip-length comparisons, and Riks post-bifurcation of Mooney--Rivlin strips (Section~\ref{sec:mrVerification}, Figs.~\ref{fig:s5_1} and~\ref{fig:s5_2}), and the $C \le 2A$ analytical stability proof and full-spectrum verification for the direct exponential hyper-Hooke Carroll model (Section~\ref{sec:hyperHooke}, Fig.~\ref{fig:s5_3}). Section~\ref{sec:conclusion} synthesizes the constitutive and Occam's-razor implications for selecting hyperelastic strain energies. Appendix~\ref{app:globalLowerBound} derives a crude global lower bound for the potential energy of the planar-tension strip of Section~\ref{sec:mrVerification} and shows that no admissible deformation attains it.

\section{Plane-stress formulation and convexity of the reduced energy}
\label{sec:planeStressConvexity}

%
This section establishes the plane-stress constitutive framework used throughout the paper. We first derive the equivalence between the in-plane principal Biot stresses and the gradient of the reduced energy $\gred$, then compare the positive definiteness of $\D^2\gred$ with the ADINA$^{\rm TM}$ stability indicator and directional convexity along the individual classical deformation paths, and finally contrast convexity in principal stretches with convexity in logarithmic stretches. Section~\ref{sec:unifiedConvexity} further shows that global strict convexity of $\gred$ is incompatible with tension--compression symmetry $W(F) = W(F^{-1})$.

\subsection{Plane-stress Biot, Cauchy and engineering stresses and the reduced energy \texorpdfstring{$\gred$}{g\textasciicircum red}}
\label{sec:planeStressBiot}

We begin by deriving the identity between the gradient of the reduced energy $\gred$ and the in-plane principal Biot stresses, establishing the pathwise stress--stretch monotonicity identities used throughout the remainder of the paper.
We follow the notation for incompressible Biot stresses introduced in \cite{agn_voss2026TBiotLog}.

Consider an isotropic elastic energy $W\col\GLp(3)\to\R$ of the deformation gradient $F \in \GLp(3) \colonequals \{F \in \R^{3\times 3} \mid \det F > 0\}$ and its representation $\What(U)=W(F)$ in terms of the right stretch tensor $U=\sqrt{F^T F}\in\Sym^{++}(3)$.
For an incompressible material, the full extrinsic Biot-stress tensor is
\begin{equation}
    \TBiot^{\rm ext}(U)
    =\D_U\What(U)-p\,U^{-1},
    \label{eq:appExtrinsicBiot}
\end{equation}
where $p\in\R$ is the Lagrange multiplier associated with the constraint $\det U=1$.
Let $\lambda_1,\lambda_2,\lambda_3\in\Rp \colonequals (0,\infty)$ denote the eigenvalues of $U$ and consider the isotropic spectral representation
\begin{equation}
    g(\lambda_1,\lambda_2,\lambda_3)
    =\What\bigl(\diag(\lambda_1,\lambda_2,\lambda_3)\bigr)\,.
\end{equation}
The principal values of \eqref{eq:appExtrinsicBiot} are then
\begin{equation}
    t_i^{\rm ext}
    =\frac{\partial g}{\partial\lambda_i}-\frac{p}{\lambda_i}\,,
    \qquad i=1,2,3\,.
    \label{eq:appExtrinsicBiotPrincipal}
\end{equation}
For the plane-stress representative, the third principal direction is distinguished, and we impose $t_3^{\rm ps}=0$.
Using \eqref{eq:appExtrinsicBiotPrincipal}, this determines the pressure as
\begin{equation}
    p^{\rm ps}
    =\lambda_3\frac{\partial g}{\partial\lambda_3}\,.
    \label{eq:appPressurePlaneStress}
\end{equation}
Consequently, the principal values of the plane-stress Biot-stress tensor are
\begin{align}
    t_1^{\rm ps}
    =\frac{\partial g}{\partial\lambda_1}-\frac{\lambda_3}{\lambda_1}\.\frac{\partial g}{\partial\lambda_3}\,, \quad
    \qquad t_2^{\rm ps}
    =\frac{\partial g}{\partial\lambda_2}-\frac{\lambda_3}{\lambda_2}\.\frac{\partial g}{\partial\lambda_3}\,, \quad
    \qquad t_3^{\rm ps}=0\,.
    \label{eq:appBiot123}
\end{align}
Equivalently, if $N_3 = n_3 \otimes n_3 \in \Sym(3)$ denotes the second-order rank-one orthogonal projector tensor associated with the unit normal vector $n_3 \in \R^3$ ($\norm{n_3} = 1$) along the distinguished third principal direction, the corresponding tensor representative\footnote{Indeed, with Frobenius inner product $\iprod{A,B} \colonequals \tr(A^T B)$, since $\D_U\What(U)$ and $U$ are coaxial,
\begin{equation*}
    \iprod{\D_U\What(U)\.U,N_3}
    =\lambda_3\frac{\partial g}{\partial\lambda_3}
    =p^{\rm ps}\,.
\end{equation*}} is
\begin{equation}
    \TBiot^{\rm ps}(U)
    =\D_U\What(U)-\iprod{\D_U\What(U)\.U,N_3}\.U^{-1}.
    \label{eq:appPlaneStressBiotTensor}
\end{equation}
Under incompressibility, i.e.\ $\lambda_3=\frac{1}{\lambda_1\lambda_2}$, we introduce the reduced energy
\begin{equation}
    \gred(\lambda_1,\lambda_2)
    \colonequals g\left(\lambda_1,\lambda_2,\frac{1}{\lambda_1\lambda_2}\right)
    \equiv W^{\rm inc}\left(\lambda_1,\lambda_2,\frac{1}{\lambda_1\lambda_2}\right),
    \label{eq:W_inc}
\end{equation}
where $W^{\rm inc}$ denotes the spectral incompressible strain-energy notation used in Section~\ref{sec:ADINA}. Since
\begin{equation}
    \frac{\partial\lambda_3}{\partial\lambda_1}
    =-\frac{1}{\lambda_1^2\lambda_2}
    =-\frac{\lambda_3}{\lambda_1}\,,
    \qquad
    \frac{\partial\lambda_3}{\partial\lambda_2}
    =-\frac{1}{\lambda_1\lambda_2^2}
    =-\frac{\lambda_3}{\lambda_2}\,,
    \label{eq:appLambda3Derivatives}
\end{equation}
the chain rule yields
\begin{align}
    \frac{\partial\gred}{\partial\lambda_1}
    =\frac{\partial g}{\partial\lambda_1}
    +\frac{\partial g}{\partial\lambda_3}\.\frac{\partial\lambda_3}{\partial\lambda_1}
    =\frac{\partial g}{\partial\lambda_1}
    -\frac{\lambda_3}{\lambda_1}\.\frac{\partial g}{\partial\lambda_3}
    =t_1^{\rm ps},
    \label{eq:appReducedBiot1}
\end{align}
and similarly
\begin{align}
    \frac{\partial\gred}{\partial\lambda_2}
    =\frac{\partial g}{\partial\lambda_2}
    +\frac{\partial g}{\partial\lambda_3}\.\frac{\partial\lambda_3}{\partial\lambda_2}
    =\frac{\partial g}{\partial\lambda_2}
    -\frac{\lambda_3}{\lambda_2}\.\frac{\partial g}{\partial\lambda_3}
    =t_2^{\rm ps}.
    \label{eq:appReducedBiot2}
\end{align}
Therefore,
\begin{equation}
    \matr{t_1^{\rm ps}(\lambda_1,\lambda_2)\\ t_2^{\rm ps}(\lambda_1,\lambda_2)}
    =\D\gred(\lambda_1,\lambda_2)\,.
    \label{eq:appReducedBiot}
\end{equation}
With the notation $\lambda_1=x$, $\lambda_2=y$ (and $\lambda_3=z$), this gives
\begin{equation}
    \tBiot^{\rm red}(x,y)
    =\matr{t_1^{\rm ps}(x,y)\\ t_2^{\rm ps}(x,y)}
    =\D\gred(x,y)\,.
\end{equation}

The identity \eqref{eq:appReducedBiot}, or equivalently its extended relationships in \eqref{eq:appReducedBiot1} and \eqref{eq:appReducedBiot2}, evinces a direct connection between convexity of $\gred$ and monotonicity of the Biot-stress response along the classical homogeneous deformation paths.

\begin{figure}[htbp]
    \centering
    \includegraphics[width=0.70\linewidth]{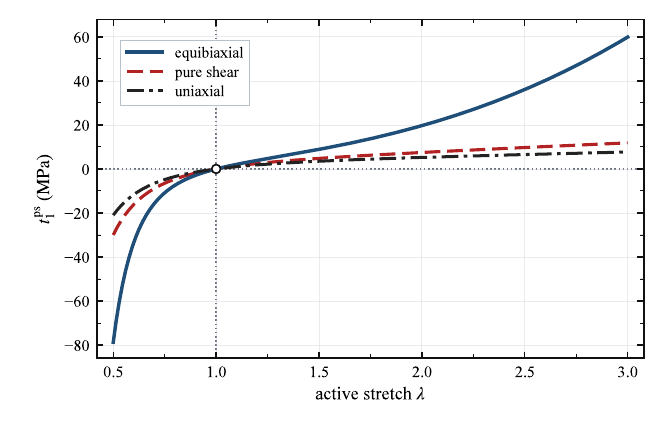}
    \caption{Principal Biot-stress--stretch responses of the Mooney--Rivlin model with $c_1=c_2=1\,\mathrm{MPa}$ considered in Section~\ref{sec:ADINA}.
    The uniaxial, equibiaxial and pure-shear responses remain monotone over the displayed interval.
    The corresponding tangent moduli are $\frac{\det\D^2\gred}{\gred_{,yy}}$, $\omega_{\rm rad}$ and $\gred_{,xx}$, respectively.
    For clarity, the displayed deformation range is restricted to active stretch $0.5\leq\lambda \equiv s\leq 3$.}
    \label{Afshin_Monotonicity_of_the_Mooney_Rivlin_Example}
\end{figure}

\paragraph{Equibiaxial deformation:}
Along $F=\diag(s,s,\frac{1}{s^2})$, the common in-plane Biot stress (with comma subscripts denoting partial derivatives, $\gred_{,x}\colonequals\partial\gred/\partial x$) is
\begin{equation}
    t^{\rm ps}(s)=\gred_{,x}(s,s)=\gred_{,y}(s,s)\,.
\end{equation}
Differentiating along the radial path (the equibiaxial diagonal in the $(x,y)$ stretch plane), where $x(s)=y(s)=s$ and hence $x'(s)=y'(s)=1$, gives
\begin{equation}
    \dds t^{\rm ps}(s)
    =\gred_{,xx}(s,s)\.x'(s)+\gred_{,xy}(s,s)\.y'(s)
    =\gred_{,xx}(s,s)+\gred_{,xy}(s,s)
    =\omega_{\rm rad}(s)\,.
    \label{eq:equiSlope}
\end{equation}
By symmetry of $\gred(x,y)=\gred(y,x)$, the Hessian $\D^2\gred(s,s)$ has the two eigenvalues \cite{agn_voss2026TBiotLog,baaser2026hyperelastic}
\begin{equation}
    \omega_{\rm TK}(s)=\gred_{,xx}(s,s)-\gred_{,xy}(s,s)\,,
    \qquad\qquad
    \omega_{\rm rad}(s)=\gred_{,xx}(s,s)+\gred_{,xy}(s,s)\,.
    \label{eq:TK_eigenvalues}
\end{equation}
Hence, positive definiteness of $\D^2\gred(s,s)$ implies $\omega_{\rm rad}(s)>0$ and $\omega_{\rm TK}(s)>0$.
The first inequality guarantees a strictly increasing equibiaxial Biot-stress--stretch response, whereas the second excludes a local Treloar--Kearsley (TK) degeneracy \cite{treloar1948stresses,kearsley1986asymmetric,ogden1987stability,Steigmann_TK,ciambella2026stable}.
Conversely, at a local TK-degeneracy with $\omega_{\rm TK}=0$, the radial response may remain strictly increasing as long as $\omega_{\rm rad}>0$.
See the plot in Fig.~\ref{Afshin_Monotonicity_of_the_Mooney_Rivlin_Example} in this regard, using the Mooney--Rivlin model example with $c_1 = c_2 = 1\,\mathrm{MPa}$ examined in Section~\ref{sec:ADINA}, where despite the occurrence of a bifurcation, the radial response remains monotone increasing because $\omega_{\rm rad}>0$.

\paragraph{Uniaxial deformation:}
For incompressible uniaxial tension in the first principal direction, we have $F=\diag\bigl(s,\frac{1}{\sqrt{s}},\frac{1}{\sqrt{s}}\bigr)$.
By isotropy, since $y=z$, the corresponding second and third principal stresses coincide, $\frac{\partial g}{\partial\lambda_2}=\frac{\partial g}{\partial\lambda_3}$.
The plane-stress representation \eqref{eq:appBiot123} therefore yields
\begin{equation}
    t_2^{\rm ps}
    =
    \frac{\partial g}{\partial\lambda_2}
    -\frac{\lambda_3}{\lambda_2}\frac{\partial g}{\partial\lambda_3}
    =0\,,
\end{equation}
and hence
\begin{equation}
    \gred_{,y}(s,y(s))
    =t_2^{\rm ps}(s)
    =0\,.
\end{equation}
The axial Biot stress is $t_1^{\rm ps}(s)=\gred_{,x}(s,y(s))$.
On the one hand, the uniaxial kinematics gives $y'(s)=-\frac{1}{2\.s^{3/2}}$.
On the other hand, differentiation of the transverse equilibrium condition yields
\begin{equation}
    0=\dds \gred_{,y}(s,y(s))
    =\gred_{,xy}(s,y(s))+\gred_{,yy}(s,y(s))\.y'(s)
    \qquad\iff\qquad
    y'(s)=-\frac{\gred_{,xy}}{\gred_{,yy}}\,,
\end{equation}
provided $\gred_{,yy}>0$, i.e.\ the material is stable against lateral perturbations. Consequently,
\begin{equation}
    \dds t_1^{\rm ps}(s)
    =\gred_{,xx}+\gred_{,xy}\,y'(s)
    =\gred_{,xx}-\frac{(\gred_{,xy})^2}{\gred_{,yy}}
    =\frac{\gred_{,xx}\gred_{,yy}-(\gred_{,xy})^2}{\gred_{,yy}}
    =\frac{\det\D^2\gred}{\gred_{,yy}}\,.
    \label{eq:uniSlope}
\end{equation}
If $\D^2\gred$ is positive definite, then $\gred_{,yy}>0$ and $\det\D^2\gred>0$, and therefore $\dds t_1^{\rm ps}>0$.
Thus, positive definiteness of $\D^2\gred$ is sufficient, but not necessary, for a strictly increasing uniaxial Biot-stress--stretch response.
The equal-coefficient Mooney--Rivlin model in Section~\ref{sec:ADINA} satisfies this condition. Its axial Biot stress increases monotonically (Fig.~\ref{Afshin_Monotonicity_of_the_Mooney_Rivlin_Example}).

\paragraph{Planar tension (pure shear) deformation:}
The same holds for the monotonicity of Biot stress under planar tension (pure shear) deformation.
Along the pure-shear path $F=\diag\bigl(s,1,\frac{1}{s}\bigr)$, we have $y=1$ and therefore $\dds\. y(s)=0$. The first principal Biot stress is
\begin{equation}
    t_1^{\rm ps}(s)=\gred_{,x}(s,1)\,,
\end{equation}
and therefore
\begin{equation}
    \dds t_1^{\rm ps}(s)
    =\gred_{,xx}(s,1)+\gred_{,xy}(s,1)\.\dds y(s)
    =\gred_{,xx}(s,1)\,.
    \label{eq:psSlope}
\end{equation}
Again, positive definiteness of $\D^2\gred$ is sufficient for a strictly increasing Biot-stress--stretch response, as it guarantees $\gred_{,xx}(s,1)>0$.
In this regard, the exemplar Mooney--Rivlin model with $c_1 = c_2 = 1\,\mathrm{MPa}$ satisfies this monotonicity condition in pure shear, and the ensuing $t^{\rm ps}_1$--stretch curve is also monotone; see Fig.~\ref{Afshin_Monotonicity_of_the_Mooney_Rivlin_Example}.
The foregoing results extend to the engineering (first Piola--Kirchhoff) stress $S_1$, which in pure homogeneous deformations coincides with the Biot stress tensor.

\paragraph{Remark:}
Global positive definiteness of $\D^2\gred$ therefore provides a common sufficient condition for monotonicity of the relevant Biot-stress--stretch responses in uniaxial, equibiaxial and pure-shear (planar-tension) deformation, cf.\ Figure~\ref{Afshin_Monotonicity_of_the_Mooney_Rivlin_Example}.
In the equibiaxial case, it additionally guarantees positive stiffness in the symmetry-breaking TK mode.
These statements for the three modes should not be interpreted as necessary stability conditions for the respective Treloar deformation modes.
If $\D^2\gred\in\Sym^{++}(2)$ throughout $\Rp^2$, then $\D\gred$ is strictly monotone and therefore globally injective.
The pathwise monotonicity results above may thus be viewed as consequences of this stronger global property of the complete plane-stress Biot-stress mapping.

For completeness, the relations between the principal Biot, engineering and Cauchy stresses are particularly simple for the diagonal pure stretches considered here.
In general, $S_1=\det F\.\sigma\.F^{-T}$ (where $\sigma$ is the Cauchy stress tensor with principal values $\sigma_i$) and for the incompressible diagonal deformations considered here, $\det F=1$ and $F=U$, so that the principal engineering (first Piola--Kirchhoff) stresses satisfy $(S_1)_{ii}=\frac{\sigma_i}{\lambda_i}$.
Moreover, since the polar rotation in $F=R\.U$ is $R=\id$ (fixed principal axes, with identity tensor $\id$), the Biot stress satisfies $\TBiot=R^T S_1=S_1$.
Hence
\begin{equation}
    (S_1)_{ii}=t_i^{\rm ps}=\gred_{,i}
    \qquad\text{while}\qquad
    \sigma_i=\lambda_i\.(S_1)_{ii}=\lambda_i\.t_i^{\rm ps}\,,
    \qquad i=1,2\,.
\end{equation}
Equivalently, using the invariant representation $W=W(I_1,I_2)$, we have
\begin{equation}
    \sigma=-p_{\rm inv}\.\id+2\.W_{,1}\.B-2\.W_{,2}\.B^{-1},
\end{equation}
where $W_{,1}$ and $W_{,2}$ are the partial derivatives of $W$ with respect to the principal invariants $I_1$ and $I_2$ of $B=FF^T$. Here the invariant-form hydrostatic pressure $p_{\rm inv} = p - 2 I_2 W_{,2}$ differs from the spectral Lagrange multiplier $p$ in \eqref{eq:appExtrinsicBiot} by the Cayley--Hamilton shift $2 I_2 W_{,2}$, and reduces to $p_{\rm inv} = p^{\rm ps} - 2 I_2 W_{,2}$ under the plane-stress condition \eqref{eq:appPressurePlaneStress}.
The plane-stress condition gives
\begin{equation}
    0=\sigma_3
    =-p_{\rm inv}+2\.W_{,1}\lambda_3^2-\frac{2\.W_{,2}}{\lambda_3^2}
    \qquad\iff\qquad
    p_{\rm inv}=2\.W_{,1}\lambda_3^2-\frac{2\.W_{,2}}{\lambda_3^2}.
\end{equation}
Therefore
\begin{equation}
    \sigma_i=-p_{\rm inv}+2\.W_{,1}\lambda_i^2-\frac{2\.W_{,2}}{\lambda_i^2}
    =2\left[W_{,1}\left(\lambda_i^2-\lambda_3^2\right)+W_{,2}\left(\frac{1}{\lambda_3^2}-\frac{1}{\lambda_i^2}\right)\right],
    \qquad i=1,2\,.
\end{equation}
Accordingly,
\begin{equation}
    (S_1)_{ii}=t_i^{\rm ps}=\frac{\sigma_i}{\lambda_i}
    =\frac{2}{\lambda_i}\left[W_{,1}\left(\lambda_i^2-\lambda_3^2\right)+W_{,2}\left(\frac{1}{\lambda_3^2}-\frac{1}{\lambda_i^2}\right)\right],
    \qquad i=1,2\,.
\end{equation}
The kinematics of uniaxial deformation reads $\lambda_3 = \lambda_2 = \frac{1}{\sqrt{\lambda_1}}$, and thus $I_1 = \lambda_1^2 + \frac{2}{\lambda_1}$, $I_2 = 2 \lambda_1 + \frac{1}{\lambda_1^2}$, and $\sigma_2 = \sigma_3 = 0$.
For the case of equibiaxial deformation we have $\lambda_1 = \lambda_2$, $\lambda_3 = \frac{1}{\lambda_1^2}$, $I_1 = 2\lambda_1^2 + \frac{1}{\lambda_1^4}$ and $I_2 = \lambda_1^4 + \frac{2}{\lambda_1^2}$.
These can equally be expressed in terms of $\lambda_2$.
For pure shear deformations where $\lambda_2 = 1$ and $\lambda_3 = \frac{1}{\lambda_1}$, we have $I_1 = I_2 = \lambda_1^2 + 1 + \frac{1}{\lambda_1^2}$.

\subsection{ADINA\texorpdfstring{$^{\rm TM}$}{ TM} material stability check and its relation with Treloar--Kearsley bifurcation and \texorpdfstring{$\gred$}{g\textasciicircum red}}
\label{sec:ADINA}

Having established how $\D^2\gred(x,y)$ controls pathwise monotonicity along the three classical loading trajectories in Section~\ref{sec:planeStressBiot}, we next compare its positive-definiteness domain across the $(x,y)$ plane with the material stability check implemented in the commercial finite-element package ADINA$^{\rm TM}$ and with the onset of equibiaxial Treloar--Kearsley bifurcation.
Specifically, there is a notable correlation between the positive definiteness of $\D^2 \gred(x , y)$ (with $\gred$ defined in \eqref{eq:W_inc} as $\gred(\lambda_1,\lambda_2)\colonequals W^{\rm inc}\bigl(\lambda_1,\lambda_2,(\lambda_1\lambda_2)^{-1}\bigr)$), the initiation of the TK-bifurcation and the check that the ADINA$^{\rm TM}$ simulation package performs on the stability of a strain energy model\footnote{\raggedright See also \url{https://bentleysystems.service-now.com/community?id=kb_article&sysparm_article=KB0115733}, accessed on 29/12/2026.\par}.
As a prototype example, let us consider the Mooney--Rivlin model with $c_1 = c_2 = 1\,\mathrm{MPa}$, as used in a student thesis supervised by Professor Bathe \cite{BatheStudentThesis}, founder of ADINA$^{\rm TM}$, leading to the following $\gred$ form:
\begin{equation}
    \gred(\lambda_1,\lambda_2) = \left[\lambda_1^2 + \lambda_2^2 + \left(\lambda_1 \. \lambda_2\right)^{-2} - 3\right] + \left[\lambda_1^{-2} + \lambda_2^{-2} + \left(\lambda_1 \. \lambda_2\right)^2 - 3\right] \,.
    \label{A1}
\end{equation}
Therein \cite[pp.~76--79]{BatheStudentThesis} it is shown that the ADINA$^{\rm TM}$ check flags up the Mooney--Rivlin model as unstable where the true strain $\log\lambda$ reaches $\approx 0.33$, equivalent to the stretch $\lambda \approx 1.39$.
It is straightforward to verify that this stretch level is exactly where the TK-bifurcation occurs for $\gred$ defined by \eqref{A1}.
Using the equibiaxial symmetry-breaking condition $\omega_{\rm TK}(s) = 0$ from \eqref{eq:TK_eigenvalues} \cite{agn_voss2026TBiotLog,baaser2026hyperelastic,voss2026tk}, we find that the onset of bifurcation is reached at $\lambda_1 = \lambda_2 = s_{\rm TK} \approx 1.3918$.
Further, on forming the Hessian of $\gred$, i.e., $\D^2 \gred\left(x , y\right)$, we obtain
\begin{equation} \label{AA.2}
    \D^2 \gred\left(x , y\right) = \matr{\cfrac{2 \left(y^2 + 1\right) \left(x^4 y^2 + 3\right)}{x^4 y^2} & \cfrac{4}{x^3 y^3} + 4xy \\[3ex]
\cfrac{4}{x^3 y^3} + 4xy & \cfrac{2 \left(x^2 + 1\right) \left(x^2 y^4 + 3\right)}{x^2 y^4}} \,.
\end{equation}

\begin{figure}[htbp]
    \centering
    \includegraphics[width=\linewidth]{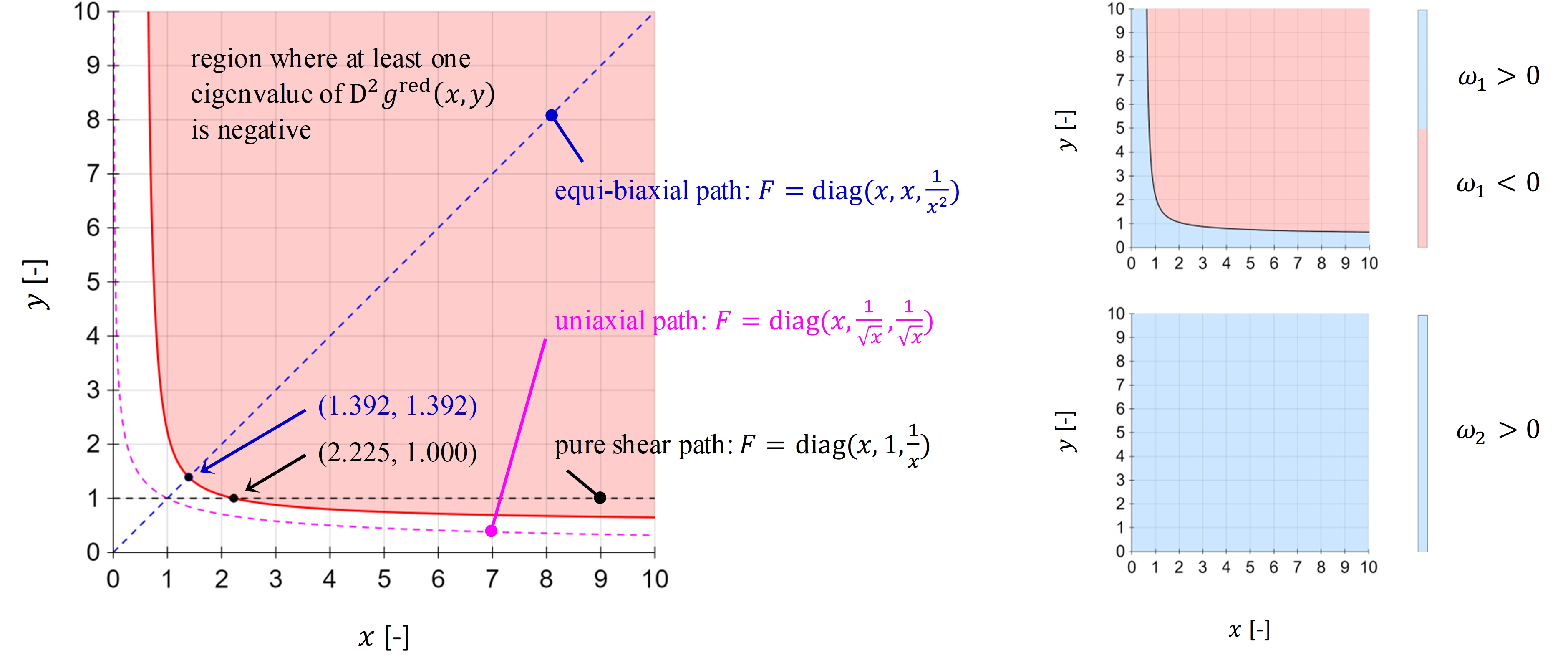}
    \caption{TK-degeneracy point and loss of positive definiteness of $\D^2\gred(x,y)$ for the Mooney--Rivlin model with $c_1=c_2=1\,\mathrm{MPa}$, together with the instability threshold reported by the ADINA$^{\rm TM}$ stability indicator.
    The shaded area in red indicates the region where $\D^2\gred(x,y)$ is not positive definite.
    The insets in the right-hand side panels show the behavior of the independent eigenvalues of $\D^2\gred(x,y)$, say $\omega_1$ and $\omega_2$, and the regions wherein each are positive or negative.
    The second eigenvalue ($\omega_2$) always remains positive (the bottom inset), while the first one ($\omega_1$) switches between positive and negative values (the top panel).
    The dotted lines show the uniaxial, equibiaxial and pure-shear deformation paths, given by $\lambda_2=\lambda_1^{-1/2}$, $\lambda_1=\lambda_2$ and $\lambda_2=1$, respectively.
    Along the equibiaxial deformation path, $\D^2 \gred\left(x , y\right)$ ceases to be positive definite at $x \approx 1.392$, corresponding to the instability point identified by the ADINA$^{\rm TM}$ check too.
    Along the pure-shear path, positive definiteness is lost at approximately $x=2.225$; this indicates a loss of local convexity/invertibility but does not by itself establish the occurrence of a bifurcation.
    The Mooney--Rivlin model with $c_1,c_2>0$ nevertheless satisfies Hill's inequality globally \cite{baaser2026hyperelastic,agn_wollner2025search}.}
    \label{Afshin_ADINACheckPlot}
\end{figure}

At the radial stretch $\lambda_1=\lambda_2\approx 1.392$, the symmetry-breaking eigenvalue $\omega_{\rm TK}$ vanishes while the radial eigenvalue remains positive.
Consequently, $\det\D^2\gred(\lambda_1,\lambda_2)=0$ at this point, and positive definiteness of $\D^2\gred$ is lost upon crossing the TK-degeneracy point.
The instability threshold reported by the ADINA$^{\rm TM}$ check therefore coincides numerically, for this particular example, with the loss of positive definiteness associated with the TK mode.
This notion is illustrated graphically in the plots of Fig.~\ref{Afshin_ADINACheckPlot}.
However, in planar tension ADINA$^{\rm TM}$ fixes the transverse logarithmic increment. The remaining scalar stability indicator stays positive at the onset of in-plane surface wrinkling. For $c_2/c_1>1/3$, it also remains positive across the homogeneous singularity. Appendix~\ref{app:adina} gives the ADINA$^{\rm TM}$ stability comparison and the ADINA$^{\rm TM}$--Bentley benchmark calculations.

In contrast to testing the full two-dimensional Hessian $\D^2\gred(x,y)$ against arbitrary in-plane perturbations, a weaker stability check evaluates directional convexity strictly within each classical deformation mode.
In terms of the in-plane principal stretches, these modes are the curves $s\mapsto(\lambda_1(s),\lambda_2(s))$ given by $(s,s^{-1/2})$, $(s,1)$ and $(s,s)$, respectively.
Along each of these curves the quadratic form of $\D^2_{(\lambda_1,\lambda_2)}\gred$ is evaluated in the incremental direction of the mode, i.e.\ one checks that
\begingroup
\advance\abovedisplayskip by -1.5pt
\advance\belowdisplayskip by -2pt
\advance\belowdisplayshortskip by -2pt
\begin{equation}
    \iprod{\D^2_{(\lambda_1,\lambda_2)}\gred(\lambda_1(s),\lambda_2(s)).\eta(s),\eta(s)}\ge0\,,\qquad
    \eta(s)=\bigl(\lambda_1'(s),\lambda_2'(s)\bigr)^T\,.
    \label{eq:withinModeCheck}
\end{equation}
\looseness=-1For $\lambda(s)=(\lambda_1(s),\lambda_2(s))^T$, the chain rule gives $\frac{\mathrm{d}^2}{\mathrm{d}s^2}\gred(\lambda(s)) = \iprod{\D^2_{(\lambda_1,\lambda_2)}\gred(\lambda(s)).\eta(s),\eta(s)} + \iprod{\D\gred(\lambda(s)),\lambda''(s)}$. The planar-tension and equibiaxial paths are affine, so $\lambda''(s)=(0,0)^T$. On the uniaxial path, $\lambda''(s)=\bigl(0,\tfrac{3}{4}s^{-5/2}\bigr)^T$ and the lateral faces are traction-free, so \eqref{eq:appReducedBiot} gives $\gred_{,y}(s,s^{-1/2})=t_2^{\rm ps}(s,s^{-1/2})=0$. Thus the last term vanishes on all three paths. On each path, \eqref{eq:withinModeCheck} holds for all $s>0$ if and only if $s\mapsto\gred(\lambda(s))$ is convex. Full monotonicity of the Biot stress defined in \eqref{eq:appReducedBiot} tests arbitrary pairs of in-plane stretches \cite{agn_voss2026TBiotLog,agn_voss2026monotonicity}.

\subsection{The positive definiteness of \texorpdfstring{$\D^2 \gred$}{D2 g\textasciicircum red} and the convexity of \texorpdfstring{$\gred$}{g\textasciicircum red} iso-energy contours: an analytical view}
\label{sec:convexity_plots}

The Mooney--Rivlin examples in Section~\ref{sec:ADINA} show that loss of positive definiteness of $\D^2\gred(x,y)$ can occur in a restricted subset of the $(x,y)$ plane while pathwise monotonicity and Hill's inequality still hold. To inspect these stability domains geometrically and separate stretch-space convexity from logarithmic-stretch convexity, we next relate $\D^2\gred$ to the curvature of its iso-energy contours and to the Hessian of its logarithmic representation $\gredtilde$.
From elementary convex analysis, the sublevel sets of a convex energy $\gred\col\R^2_+\to\R$ are themselves convex.
Here, we provide an analytical perspective on this statement.
The Hessian matrix of $\gred\left(x,y\right)$, namely $\D^2 \gred$, is simply given by
\begin{equation} \label{Eq. Afshin0}
    \D^2 \gred\left(x , y\right) = \matr{\cfrac{\partial^2{\gred}}{\partial{x^2}} & \cfrac{\partial^2{\gred}}{\partial{x} \. \partial{y}} \\[3ex]
\cfrac{\partial^2{\gred}}{\partial{x} \. \partial{y}} & \cfrac{\partial^2{\gred}}{\partial{y^2}}} \,.
\end{equation}
The symmetric matrix $\D^2 \gred\left(x , y\right)$ is positive definite if and only if its quadratic form is strictly positive for any non-zero vector
\begin{equation} \label{Eq. Afshin1}
    \iprod{\D^2 \gred(x,y).a, \. a} > 0 \,, \qquad \forall \;a \in \R^2 \setminus \{0\} \,.
\end{equation}
Let one such non-zero vector be $a = \matr{-\cfrac{\partial{\gred}}{\partial{y}}, \. \cfrac{\partial{\gred}}{\partial{x}}}^{\textnormal{T}} = \matr{-\gred_{,y}, \. \gred_{,x}}^{\textnormal{T}}$.
On expanding the inequality \eqref{Eq. Afshin1} using the foregoing defined vector $a$ we find
\begin{equation} \label{Eq. Afshin2}
    \gred_{,xx} \left(\gred_{,y}\right)^2 - 2 \. \gred_{,xy} \. \gred_{,x} \. \gred_{,y} + \gred_{,yy} \left(\gred_{,x}\right)^2 > 0 \,.
\end{equation}
The inequality \eqref{Eq. Afshin2} has a direct geometric interpretation in terms of the curvature of the regular level sets of $\gred$.
Consider a regular point $(x,y)$ of the level set
\begin{equation}
    \gred(x,y)=c\,,
\end{equation}
where $c\in\R$ is a constant level of energy.
A tangent vector to this level set is
\begin{equation}
    r(x,y)=\matr{-\gred_{,y}\\ \phantom{-}\gred_{,x}}\,.
\end{equation}
Choosing the normal $n=\D\gred/\norm{\D\gred}$, the curvature with respect to the chosen normal is
\begin{equation}
    \kappa
    =\frac{\iprod{\D^2\gred.r,r}}{\norm{\D\gred}^3}
    =\frac{\gred_{,xx}(\gred_{,y})^2-2\gred_{,xy}\gred_{,x}\gred_{,y}+\gred_{,yy}(\gred_{,x})^2}
    {\left((\gred_{,x})^2+(\gred_{,y})^2\right)^{3/2}}\,.
\end{equation}
\endgroup
Hence, if $\D^2\gred$ is positive definite, then $\kappa>0$ at every regular point of every level set.
In particular, the regular level curves form boundaries of convex sublevel sets.
Conversely, if the above curvature numerator is negative at some regular point, then $\D^2\gred$ cannot be positive semidefinite there.
Thus, a visibly non-convex level contour is sufficient to rule out global convexity of $\gred$, whereas convex level contours alone do not imply convexity of the energy.
The interested reader may also refer to \cite{Ogden_Biomech} for a different analysis and approach on this proof. The condition $\D^2\gred \in \Sym^{++}(2)$ and the convexity of $\gred$ iso-energy contours have been enforced and checked for invariant- and stretch-based incompressible elastomer and soft-tissue models in \cite{ABB_Model_1,ABB_Model_2,anssari2023large,anssari2023comparative}. Sufficient constitutive criteria excluding the equibiaxial Treloar--Kearsley bifurcation without global convexity of $\gred$ are established in \cite{voss2026tk}.

\begin{figure}[htbp]
    \centering
    \includegraphics[width=0.9\linewidth]{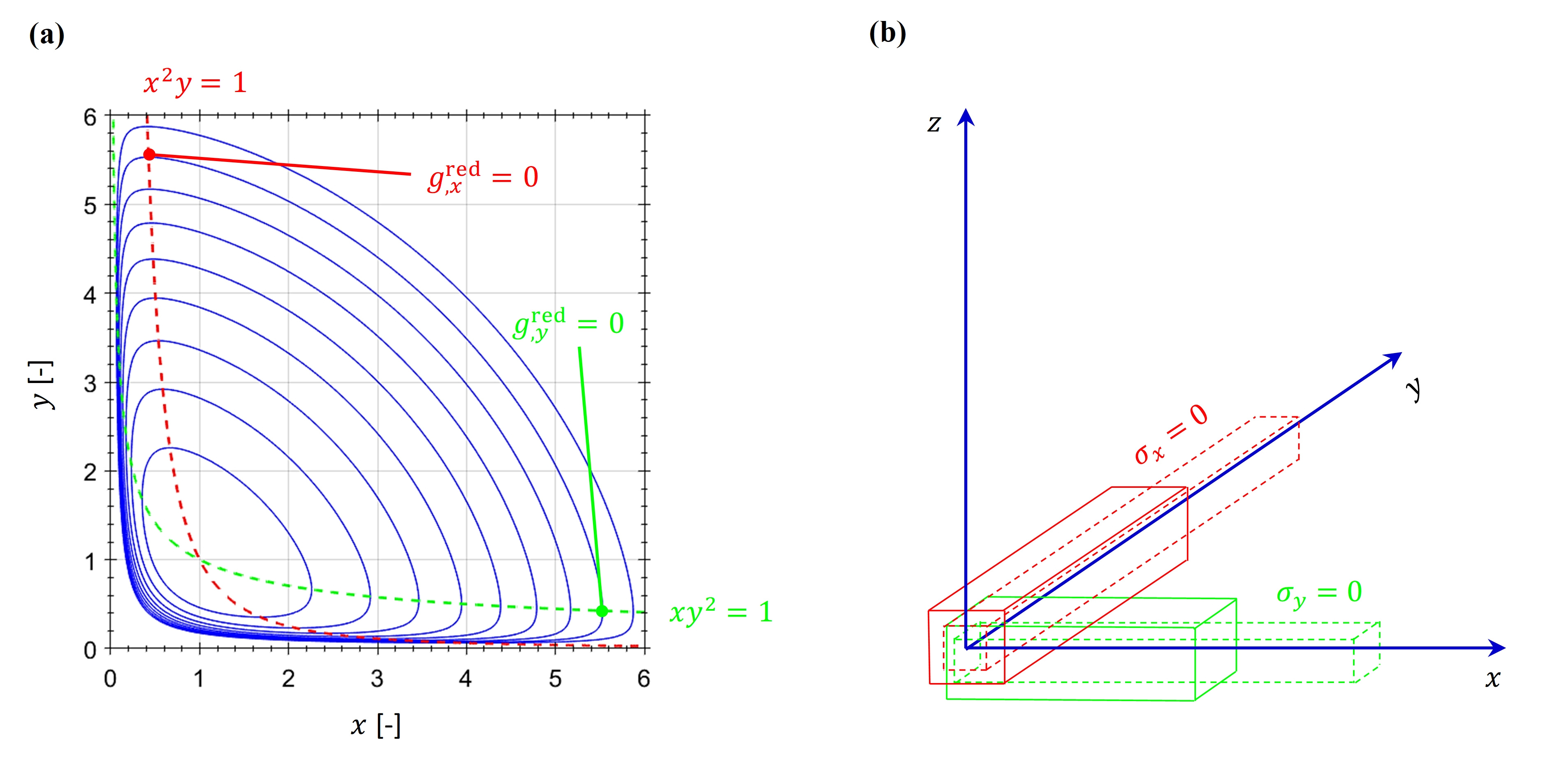}
    \caption{(a) Archetypical convex iso-energy contours of a $\gred$ in the $(x,y)$ plane. The red and green dotted lines represent the $x^2 y = 1$ and $x y^2 = 1$ curves, respectively. Note, as indicated, that $x^2 y = 1$ and $x y^2 = 1$ correspond to $\gred_{,x} \equiv \frac{\partial{\gred}}{\partial{x}} = 0$ and $\gred_{,y} \equiv \frac{\partial{\gred}}{\partial{y}} = 0$; (b) $\gred_{,x} = 0$ and $\gred_{,y} = 0$ correspond to uniaxial deformations along the second principal axis where $\sigma_1 = 0$, and along the first principal axis where $\sigma_2 = 0$, respectively.}
    \label{Afshin_Convexity_Plot_1}
\end{figure}

A further useful consequence of the permutation symmetry of $\gred$ (due to isotropy) concerns the two uniaxial incompressible paths
\begin{equation}
    x^2y=1\,,\qquad xy^2=1\,.
\end{equation}
Along $x^2y=1$, the first and third principal stretches coincide,
\begin{equation}
    \lambda_1=x=\lambda_3=\frac{1}{xy}\,.
\end{equation}
By isotropy, the corresponding derivatives of the spectral energy with respect to $\lambda_1$ and $\lambda_3$ are equal, and the plane-stress reduction therefore gives
\begin{equation}
    \gred_{,x}=0
    \qquad\text{on}\qquad
    x^2y=1\,.
\end{equation}
Similarly,
\begin{equation}
    \gred_{,y}=0
    \qquad\text{on}\qquad
    xy^2=1\,.
\end{equation}
Consequently, under positive empirical response factors ($W_{,I_1} > 0$, $W_{,I_2} \ge 0$), these two curves exhaust the zeros of $\gred_{,x}$ and $\gred_{,y}$, identify horizontal and vertical tangent points of regular iso-energy contours as illustrated in Fig.~\ref{Afshin_Convexity_Plot_1}, and correspond to the incompressible uniaxial deformation paths with vanishing transverse Cauchy stress.

\begin{figure}[htbp]
    \centering
    \includegraphics[width=0.96\linewidth]{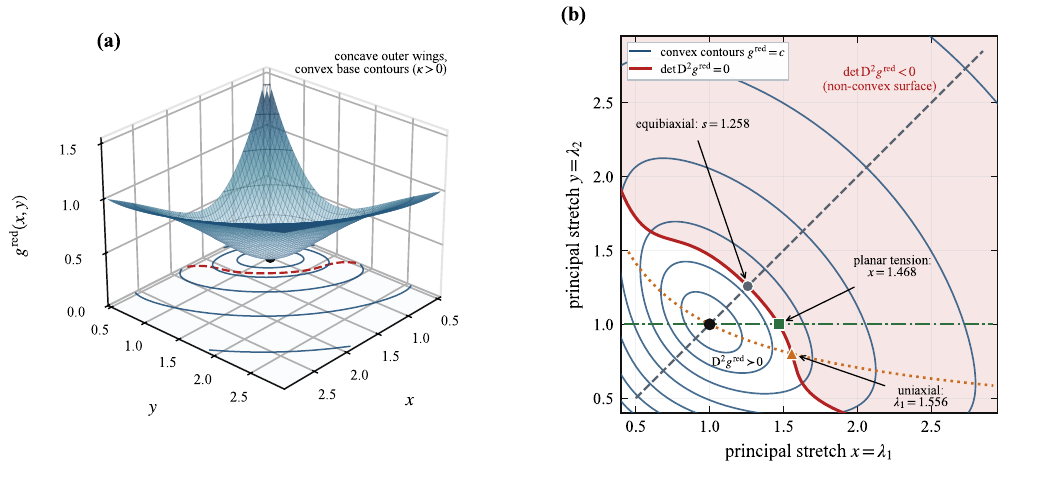}
    \caption{Isotropic incompressible counterexample \eqref{eq:log_nh_counterexample} ($\mu_0 = 1$): (a) surface $\gred(x,y)$ and its strictly convex base contours ($\kappa > 0$ everywhere); (b) principal-stretch plane showing the non-convex outer domain $\det\D^2\gred < 0$ and the three Treloar-path zero crossings labeled in the plot.}
    \label{Afshin_convexity_counter_example}
\end{figure}

The convexity of the iso-energy plots on its own does not imply, or guarantee, the convexity of $\gred\left(x, y\right)$.
An explicit isotropic incompressible counterexample is the logarithmic neo-Hookean-type energy $W(F) = \tfrac{\mu_0}{2}\log\bigl(1 + (I_1 - 3)\bigr) =\ \tfrac{\mu_0}{2}\log(I_1 - 2)$ with $I_1 = \norm{F}^2 = \lambda_1^2 + \lambda_2^2 + \lambda_3^2 \ge 3$ and infinitesimal shear modulus $\mu_0 > 0$, whose plane-stress reduced energy reads
\begin{equation}
    \gred(x,y) = \frac{\mu_0}{2}\log\bigl(x^2 + y^2 + (xy)^{-2} - 2\bigr)\,.
    \label{eq:log_nh_counterexample}
\end{equation}
At the undeformed state $(1,1)$, this energy matches the incompressible neo-Hookean reference tangent with $\gred(1,1) = 0$, $\D\gred(1,1) = 0$, and $\D^2\gred(1,1) = \mu_0\matrs{4 & 2 \\ 2 & 4} \in \Sym^{++}(2)$ (hereafter written $\D^2\gred(1,1) \succ 0$, with $M_1 \succeq M_2$ denoting positive semidefiniteness of $M_1 - M_2$). Because $x^2 + y^2 + (xy)^{-2} - 3$ is strictly convex on $\Rp^2$, every positive sublevel set $\{\gred \le c\} = \bigl\{x^2 + y^2 + (xy)^{-2} - 3 \le e^{2c/\mu_0} - 1\bigr\}$ coincides identically with a strictly convex neo-Hookean sublevel set and has positive contour curvature $\kappa(x,y) > 0$ at every regular point. Yet the concave outer logarithm causes $\det\D^2\gred(x,y)$ to turn negative at moderate stretches, crossing zero at $s \approx 1.2579$ in equibiaxial tension, $x \approx 1.4677$ in planar tension, and $\lambda_1 \approx 1.5559$ in uniaxial tension, as illustrated in Fig.~\ref{Afshin_convexity_counter_example}.
It is therefore only when the iso-energy contours are non-convex that the conclusion may be drawn that $\D^2 \gred\left(x , y\right)$ is not positive definite.

\begin{figure}[htbp]
    \centering
    \includegraphics[width=0.6\linewidth]{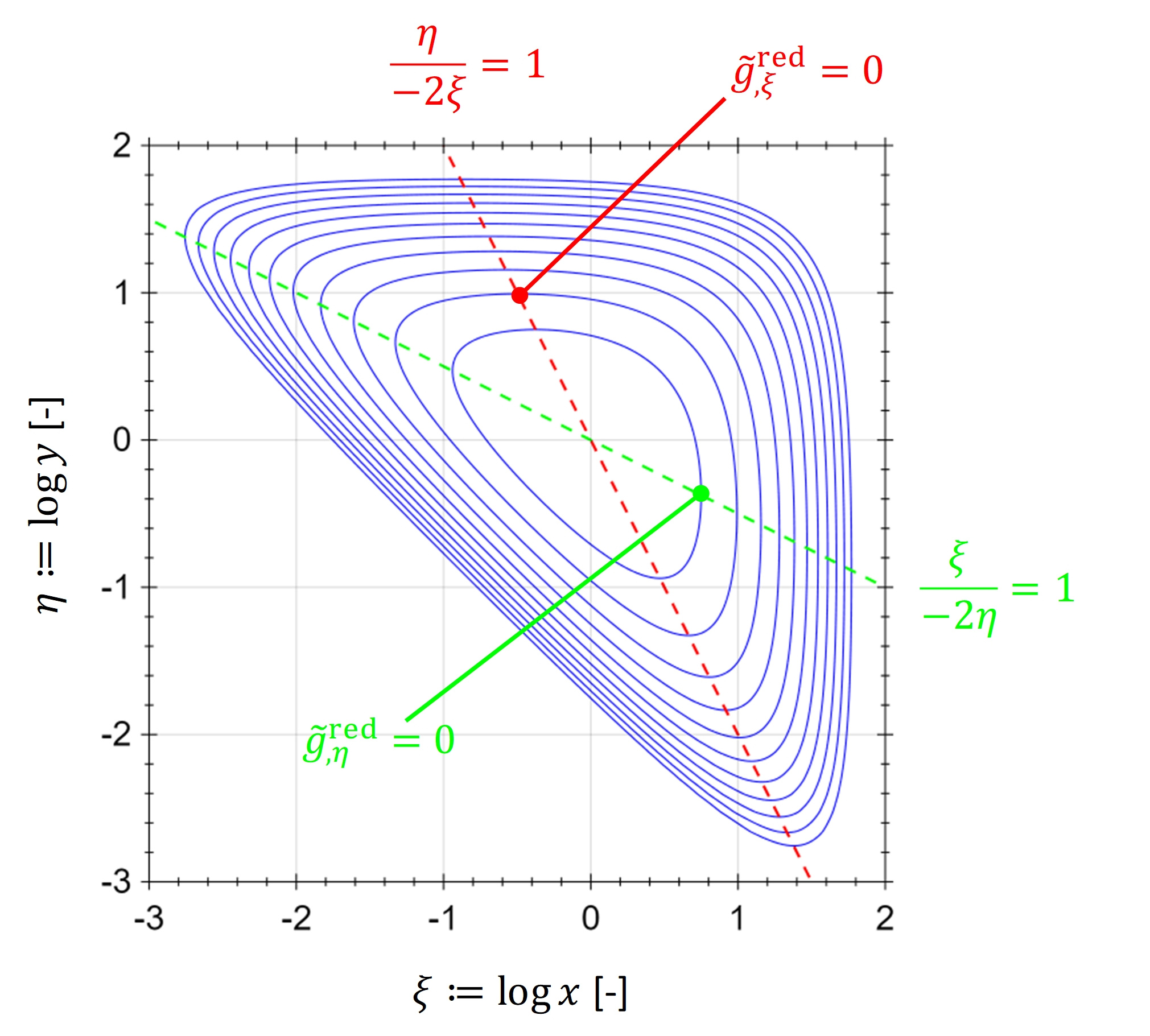}
    \caption{Illustrative iso-energy contours of $\gredtilde$ in the logarithmic stretch plane $(\xi,\eta)$.
    The red and green dotted lines represent the incompressible uniaxial paths $\eta=-2\.\xi$ and $\xi=-2\.\eta$, respectively.
    Along these paths, $\gredtilde_{,\xi}=0$ and $\gredtilde_{,\eta}=0$, respectively.}
    \label{Afshin_Logarithmic_Convexity_Plot}
\end{figure}

A distinct and stronger constitutive requirement is convexity in the logarithmic stretches, corresponding to Hill's inequality.
The local Treloar--Kearsley criterion concerns the incremental tangent on the symmetric branch.
Let $\xi=\log x$, $\eta=\log y$ and define
\begin{equation}
    \gredtilde(\xi,\eta)\colonequals\gred(e^\xi,e^\eta)\,.
\end{equation}
Equivalently,
\begin{equation}
    \gredtilde(\log x,\log y)=\gred(x,y)\,.
\end{equation}
We therefore now investigate convexity of $\gredtilde$ in the logarithmic variables $(\xi,\eta)$.
For twice differentiable energies, Hill's inequality \cite{baaser2026hyperelastic} in the incompressible setting corresponds to positive definiteness of
\begin{equation}
    \D^2_{(\xi,\eta)}\gredtilde(\xi,\eta)\,.
\end{equation}
As before, a non-convex iso-energy contour in the $(\log x,\log y)$ plane provides a simple graphical argument that this condition fails.
An illustrative example of convex contours in the logarithmic domain is given in Fig.~\ref{Afshin_Logarithmic_Convexity_Plot}, obtained from the same energy by plotting $\gredtilde(\xi,\eta)=\gred(e^\xi,e^\eta)$ in the logarithmic variables $(\xi,\eta)$.

The corresponding relations in logarithmic stretches follow directly from the chain rule.
Indeed, since $x=e^\xi$ and $y=e^\eta$, we compute
\begin{equation}
    \gredtilde_{,\xi}(\xi,\eta)
    =e^\xi\.\gred_{,x}(e^\xi,e^\eta)
    =x\.\gred_{,x}(x,y)
    \qquad\text{and}\qquad
    \gredtilde_{,\eta}(\xi,\eta)
    =e^\eta\.\gred_{,y}(e^\xi,e^\eta)
    =y\.\gred_{,y}(x,y)\,.
\end{equation}
Hence,
\begin{equation}
    \gredtilde_{,\xi}=0
    \quad\iff\quad
    \gred_{,x}=0
    \qquad\text{and}\qquad
    \gredtilde_{,\eta}=0
    \quad\iff\quad
    \gred_{,y}=0\,.
\end{equation}

\begin{equation}
    x^2y=1
    \quad\iff\quad
    \eta=-2\.\xi
    \qquad\text{and}\qquad
    xy^2=1
    \quad\iff\quad
    \xi=-2\.\eta\,.
\end{equation}
Consequently,
\begin{equation}
    \gredtilde_{,\xi}=0
    \quad\text{on}\quad
    \eta=-2\.\xi
    \qquad\text{and}\qquad
    \gredtilde_{,\eta}=0
    \quad\text{on}\quad
    \xi=-2\.\eta\,.
\end{equation}
Thus, the same uniaxial paths appear as straight lines in the logarithmic stretch plane, cf.\ Figure~\ref{Afshin_Logarithmic_Convexity_Plot}.

\begin{figure}[htbp]
    \centering
    \includegraphics[width=0.9\linewidth]{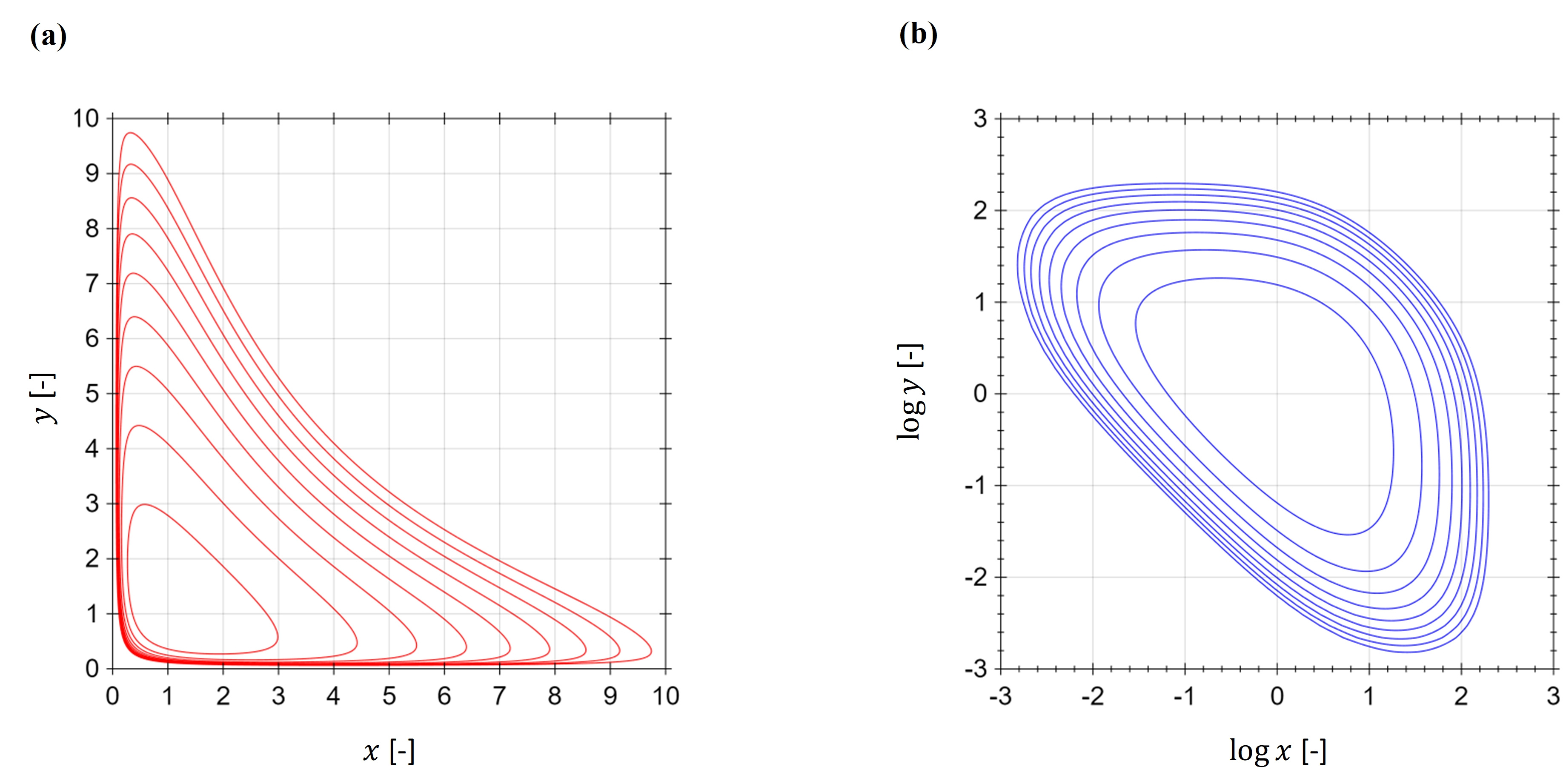}
    \caption{Iso-energy contours of an illustrative incompressible Mooney--Rivlin strain energy, with $c_1 = 0.4\,\mathrm{MPa}$ and $c_2 = 0.1\,\mathrm{MPa}$, in: (a) the principal stretches $(x,y)$; and (b) the true strains $(\log x, \log y)$ domains.}
    \label{Afshin_Mooney_Rivlin_Convexity_Plots}
\end{figure}

Convex sublevel sets in the principal stretches need not remain convex in logarithmic stretches. Convexity of the sublevel sets alone does not establish convexity of the energy.
Indeed, the incompressible Mooney--Rivlin strain energy, with positive parameters, produces non-convex iso-contours in the $(x,y)$ domain (for $c_2/c_1 > 0$), while it is convex in the logarithmic (true strain) space.
A representative example is shown in Fig.~\ref{Afshin_Mooney_Rivlin_Convexity_Plots}.

\begin{figure}[htbp]
    \centering
    \def\tikzB{5.1}
    \begin{tikzpicture}[
        box/.style={draw,rounded corners,align=center,inner sep=5pt,text width=5cm},
        note/.style={align=center,font=\small},
        arrow/.style={
            thick,
            -{Latex[length=2mm]}
        },
        impl/.style={
            thick,
            double,
            double distance=1pt,
            -{Implies}
        }
    ]
        \node[box, text width=4.1cm] (gred) at (0,3.7)
        {$\displaystyle
        \gred(x,y)
        \colonequals
        g\biggl(x,y,\frac{1}{x\.y}\biggr)$};

        \node[box, text width=4.1cm] (transform) at (0,2.2)
        {$\displaystyle
        \gredtilde(\xi,\eta)
        \colonequals
        \gred(e^\xi,e^\eta)\,,$\\
        $\xi=\log x\,,\;\eta=\log y$};

        \node[box] (stretch) at (-\tikzB,1.4)
        {\textbf{principal stretches $(x,y)$}\\[1mm]
        $\D^2_{(x,y)}\gred(x,y)\in\Sym^{++}(2)$};

        \node[box] (log) at (\tikzB,1.4)
        {\textbf{logarithmic stretches $(\xi,\eta)$}\\[1mm]
        $\D^2_{(\xi,\eta)}\gredtilde(\xi,\eta)\in\Sym^{++}(2)$};

        \node[box,text width=8.6cm] at (0,0.0)
        {$\displaystyle\D^2\gredtilde
        =\diag(x,y)\.\D^2\gred\.\diag(x,y)
        +\diag\bigl(x\.\gred_{,x},y\.\gred_{,y}\bigr)$};

        \node[box,text width=7.4cm] (biot) at (-\tikzB+1.2,-2)
        {$\D\gred=\matr{t_1^{\rm ps}\\t_2^{\rm ps}}$ is strictly monotone
        with respect to the principal stretches for planar stress\\[1mm]
        $\implies$ global injectivity of $\D\gred$\\[1mm]
        $\implies$ no asymmetric equal-load states};

        \node[box,text width=7.2cm] (hill) at (\tikzB-1.1,-2)
        {$\D\gredtilde
        =
        \matr{x\.t_1^{\rm ps}\\y\.t_2^{\rm ps}}
        =
        \matr{\tau_1^{\rm ps}\\\tau_2^{\rm ps}}$ is strictly monotone
        with respect to the logarithmic stretches\\[2mm]
        $\iff$ Hill's inequality for incompressibility};

        \node[box,text width=9cm] (equilibrium) at (0,-4.7)
        {\textbf{local dead-load stability at an equilibrium}\\[1mm]
        $\displaystyle \Pi(x,y)\colonequals\gred(x,y)-t_1\.x-t_2\.y\,,\quad\widetilde\Pi(\xi,\eta)\colonequals\Pi(e^\xi,e^\eta)\,,$\\[1mm]
        $\displaystyle\D^2\widetilde\Pi=\diag(x,y)\,\D^2\Pi\.\diag(x,y)\,,\quad\text{at equilibrium}\;\D\Pi=0$\\[1mm]
        $\implies$ same local stability classification and critical states};

        \node[box,text width=15.2cm] (equi) at (0,-8.4)
        {\centering \textbf{equibiaxial deformation $F=\diag\bigl(s,s,\frac{1}{s^2}\bigr)$}\\[-1mm]
        $\displaystyle\dds\. t^{\rm ps}(s)=\gred_{,xx}+\gred_{,xy}=\omega_{\rm rad}(s)>0$
        \hfill$\displaystyle\dd\xi\.\tau^{\rm ps}(e^\xi)=\gredtilde_{,\xi\xi}+\gredtilde_{,\xi\eta}>0$\\[1mm]
        \textbf{uniaxial deformation $F=\diag\bigl(s,\frac{1}{\sqrt{s}},\frac{1}{\sqrt{s}}\bigr)$}\\[-1mm]
        $\displaystyle\dds\.t_1^{\rm ps}(s)=\frac{\det\D^2\gred}{\gred_{,yy}}>0$
        \hfill$\displaystyle\dd\xi\.\tau_1^{\rm ps}(e^\xi)=\frac{\det\D^2\gredtilde}{\gredtilde_{,\eta\eta}}>0$\\[1mm]
        \textbf{pure shear deformation $F=\diag\bigl(s,1,\frac{1}{s}\bigr)$}\\[-1mm]
        $\displaystyle\dds\. t_1^{\rm ps}(s)=\gred_{,xx}>0$
        \hfill$\displaystyle\dd\xi\.\tau_1^{\rm ps}(e^\xi)=\gredtilde_{,\xi\xi}>0$};

        \draw[impl] (gred) -- (transform);
        \draw[impl] (stretch) -- (stretch.south|-biot.north);
        \draw[impl] (log) -- (log.south|-hill.north);
        \draw[impl] (stretch.south|-biot.south) -- (stretch.south|-equi.north);
        \draw[impl] (log.south|-hill.south) -- (log.south|-equi.north);

        \draw[dashed, thick] (stretch) -- node[note,below]
        {not equivalent in general} (log);
    \end{tikzpicture}
    \caption{Comparison between global constitutive convexity in the principal stretches and in the logarithmic stretches.
    Convexity of $\gred(x,y)$ yields monotonicity of the plane-stress Biot stress with respect to the principal stretches, whereas convexity of $\gredtilde(\xi,\eta)=\gred(e^\xi,e^\eta)$ corresponds to \textbf{Hill's inequality} for incompressibility, i.e.\ monotonicity of the logarithmically conjugate Kirchhoff stress with respect to the logarithmic stretches.
    The two convexity requirements are not equivalent in general and further consequences for equibiaxial, uniaxial, and pure-shear deformation are summarized at the bottom.
    In contrast, at a dead-load equilibrium, i.e.\ a specific boundary value problem, the Hessians of the total potentials $\Pi,\widetilde\Pi$, respectively, in the two strain parametrizations are related by a congruence transformation and therefore give the same local stability classification (sign of eigenvalues) and the same critical states.}
    \label{fig:stretchLogConvexity}
\end{figure}
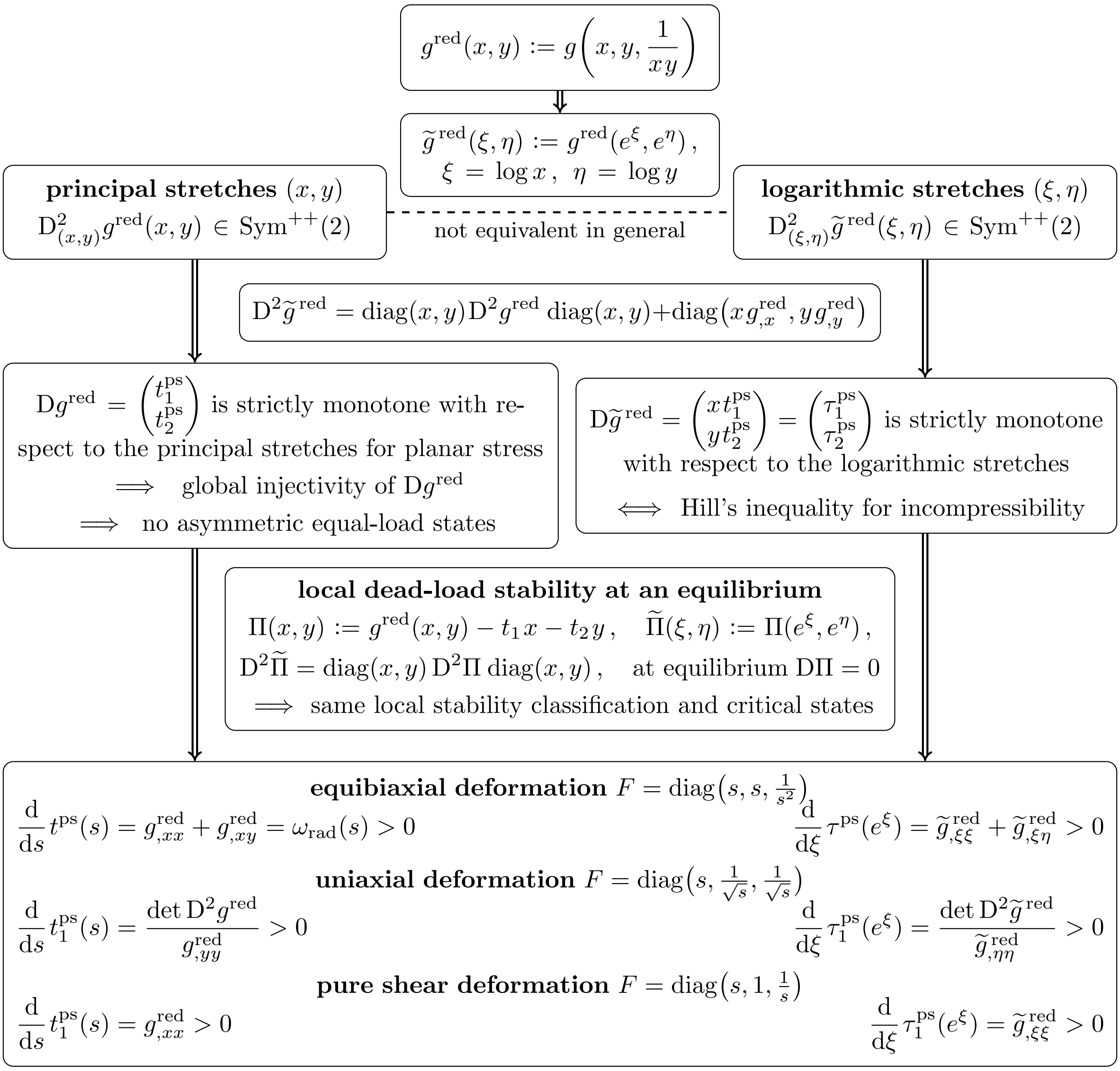

Introducing $\xi=\log x$ and $\eta=\log y$, the chain rule gives
\begin{equation}
    \D\gredtilde(\xi,\eta)
    =\diag(x,y)\,\D\gred(x,y)
    =\matr{x\.t_1^{\rm ps}\\y\.t_2^{\rm ps}}
    =\matr{\tau_1^{\rm ps}\\\tau_2^{\rm ps}}.
\end{equation}
Since $\det F=1$, the quantities $x\.t_1^{\rm ps}$ and $y\.t_2^{\rm ps}$ are the corresponding principal Kirchhoff stresses $\tau_i^{\rm ps}$, which coincide with the principal Cauchy stresses.
Differentiating once more yields
\begin{equation}
    \D^2\gredtilde
    =
    \diag(x,y)\,\D^2\gred\.\diag(x,y)
    +
    \diag\left(x\.\gred_{,x},y\gred_{,y}\right).
\end{equation}
Thus, positive definiteness of $\D^2\gred$ and positive definiteness of $\D^2\gredtilde$ are not equivalent in general, despite the simple change of variables between the two representations.
The distinction is summarized in Fig.~\ref{fig:stretchLogConvexity}.

At a dead-load equilibrium, the Hessians of the total potential in the two coordinate systems are congruent and have the same inertia, so principal and logarithmic stretches give the same local stability classification (\eqref{eq:potentialHessianStretch}--\eqref{eq:potentialHessianLog} and Fig.~\ref{fig:stretchLogConvexity}).

To clarify the role of the chosen strain variables for the stability of a dead-load planar stress solution, let $t_1,t_2$ denote prescribed in-plane dead loads.
In the principal stretches, a homogeneous equilibrium satisfies
\begin{equation}
    \D\gred(x,y)
    =\matr{t_1\\t_2}.
    \label{eq:deadLoadEquilibrium}
\end{equation}
Equivalently, introducing the total potential
\begin{equation}
    \Pi(x,y)
    \colonequals\gred(x,y)-t_1\.x-t_2\.y\,,
\end{equation}
the equilibrium \eqref{eq:deadLoadEquilibrium} can be immediately written as
\begin{equation}
    \D\Pi(x,y)=0\,.
\end{equation}
Since the dead-load contribution is linear in $(x,y)$, we directly have
\begin{equation}
    \D^2\Pi(x,y)=\D^2\gred(x,y)\,.
    \label{eq:potentialHessianStretch}
\end{equation}
We now introduce the logarithmic stretches $\xi=\log x$ and $\eta=\log y$.
The same equilibrium \eqref{eq:deadLoadEquilibrium} multiplied with $\diag(x,y)$ may be written as
\begin{equation}
    \D\gredtilde(\xi,\eta)
    =\matr{e^\xi\.t_1\\e^\eta\.t_2}
    =\matr{x\.t_1\\y\.t_2}
    =\matr{\tau_1^{\rm ps}\\\tau_2^{\rm ps}},
    \label{eq:DgredtildeEqui2}
\end{equation}
which corresponds to the same algebraic equation written in the principal Kirchhoff stresses.
Accordingly, the total potential in logarithmic stretches is
\begin{equation}
    \widetilde\Pi(\xi,\eta)
    \colonequals\gredtilde(\xi,\eta)-t_1\.e^\xi-t_2\.e^\eta,
\end{equation}
and the same equilibrium can be characterized by
\begin{equation}
    \D\widetilde\Pi(\xi,\eta)=0\,,
\end{equation}
which is \eqref{eq:DgredtildeEqui2}. Its Hessian is
\begin{align}
    \D^2\widetilde\Pi
    &=\D^2\gredtilde-\diag(e^\xi\.t_1,e^\eta\.t_2)\notag\\
    &=\diag(x,y)\,\D^2\gred\.\diag(x,y)+\diag(x\.\gred_{,x},y\.\gred_{,y})-\diag\left(x\.t_1,y\.t_2\right)\notag\\
    &=\diag(x,y)\,\D^2\gred\.\diag(x,y)\,,
    \label{eq:potentialHessianLog}
\end{align}
where the last equality follows from the equilibrium conditions $\gred_{,x}=t_1$ and $\gred_{,y}=t_2$.
Because $\diag(x,y)$ is invertible on $\Rp^2$, Sylvester's law of inertia implies that $\D^2\widetilde\Pi$ and $\D^2\Pi = \D^2\gred$ share the exact same eigenvalue signature at equilibrium, with $\det\D^2\widetilde\Pi = x^2 y^2 \det\D^2\Pi$.
Hence, $\D^2\Pi$ is positive definite if and only if $\D^2\widetilde\Pi$ is positive definite at the equilibrium, so the local stability of the same dead-load equilibrium problem is independent of whether principal stretches or logarithmic stretches are used.

This relation also becomes apparent by perturbing the prescribed loads.
Let
\begin{equation}
    \delta q\colonequals\matr{\delta\xi\\\delta\eta},
    \qquad
    \delta t\colonequals\matr{\delta t_1\\\delta t_2}.
\end{equation}
Starting from the equilibrium relation in terms of the logarithmic variables
\begin{equation}
    \D\gredtilde(\xi,\eta)
    =\matr{e^\xi\.t_1\\e^\eta\.t_2},
    \label{eq:DgredtildeEqui}
\end{equation}
the perturbed equilibrium satisfies
\begin{equation}
    \D\gredtilde(\xi+\delta\xi,\eta+\delta\eta)
    =\matr{e^{\xi+\delta\xi}(t_1+\delta t_1)\\e^{\eta+\delta\eta}(t_2+\delta t_2)}.
\end{equation}
Linearizing both sides about the equilibrium $(\xi,\eta)$ gives
\begin{align}
    \D\gredtilde(\xi,\eta)+\D^2\gredtilde(\xi,\eta).\!\delta q
    &=
    \matr{e^\xi\.t_1\\e^\eta\.t_2}
    +\diag\left(e^\xi\.t_1,e^\eta\.t_2\right).\!\delta q
    +\diag\left(e^\xi,e^\eta\right).\!\delta t
    +\text{higher-order terms}.
\end{align}
Using again the equilibrium relation \eqref{eq:DgredtildeEqui}, we obtain
\begin{equation}
    \left[\D^2\gredtilde(\xi,\eta)-\diag\left(e^\xi\.t_1,e^\eta\.t_2\right)\right].\delta q
    =\diag(e^\xi,e^\eta).\delta t
    +\text{higher-order terms}\,.
\end{equation}
Since the expression in brackets is precisely $\D^2\widetilde\Pi(\xi,\eta)$, this becomes
\begin{equation}
    \D^2\widetilde\Pi(\xi,\eta).\!\matr{\delta\xi\\\delta\eta}
    =\diag(x,y)\.\matr{\delta t_1\\\delta t_2}
    +\text{higher-order terms}\,.
\end{equation}
Thus, if $\D^2\widetilde\Pi$ is invertible, sufficiently small changes of the prescribed loads determine a unique infinitesimal change of the equilibrium state.
If $\D^2\widetilde\Pi$ becomes singular, this local relation can no longer be inverted, indicating a critical state of the dead-load problem.

\subsubsection{Mooney--Rivlin example}
We visualize the difference between $\gred$ and $\gredtilde$ compared to $\Pi$ and $\widetilde\Pi$ for the Mooney--Rivlin strain energy
\begin{equation}
    W(I_1,I_2)=c_1\.(I_1-3)+c_2\.(I_2-3)\,,\qquad c_1=c_2=1\,\mathrm{MPa}\,.
\end{equation}
For these material parameters, the reduced energy is
\begin{equation}
    \gred(x,y)
    =x^2+y^2+\frac{1}{x^2y^2}+x^2y^2+\frac{1}{x^2}+\frac{1}{y^2}-6\,.
    \label{eq:MooneyRivlinReduced}
\end{equation}
In logarithmic stretches, $x=e^\xi$ and $y=e^\eta$, this becomes
\begin{align}
    \gredtilde(\xi,\eta)
    =\gred\bigl(e^\xi,e^\eta\bigr)
    &=e^{2\.\xi}+e^{2\.\eta}+e^{-2\.(\xi+\eta)} +e^{2\.(\xi+\eta)}+e^{-2\.\xi}+e^{-2\.\eta}-6\notag\\
    &=2\.\cosh(2\.\xi)+2\cosh(2\.\eta)+2\cosh\bigl(2\.(\xi+\eta)\bigr)-6\,.
\end{align}
We can show that (Hill's inequality for Mooney--Rivlin)
\begin{equation}
    \D^2\gredtilde(\xi,\eta)\in\Sym^{++}(2)
    \qquad\forall\;(\xi,\eta)\in\R^2,
\end{equation}
although $\gred$ itself is not globally convex.

By \eqref{eq:potentialHessianStretch} and \eqref{eq:potentialHessianLog}, however, the dead-load potentials $\Pi(x,y)$ and $\widetilde\Pi(\xi,\eta)$ behave differently from the constitutive energy $\gredtilde(\xi,\eta)$: although $\D^2\gredtilde \in \Sym^{++}(2)$ globally, subtracting the exponential dead-load terms shifts $\D^2\widetilde\Pi = \D^2\gredtilde - \diag(x\.t_1, y\.t_2)$, and at any equilibrium the congruence relation \eqref{eq:potentialHessianLog} ensures $\D^2\widetilde\Pi \in \Sym^{++}(2) \iff \D^2\Pi = \D^2\gred \in \Sym^{++}(2)$.
Thus, in this example $\gredtilde$ is globally strictly convex, whereas the local stability of a prescribed dead-load equilibrium is governed equivalently by $\Pi$ or $\widetilde\Pi$.

This distinction becomes particularly transparent along the pure-shear (planar tension) deformation path
\begin{equation}
    F=\diag\bigl(s,1,\tfrac{1}{s}\bigr),
    \qquad x=s\,,\quad y=1\,.
\end{equation}
For $\gred$ we obtain
\begin{equation}
    \D^2\gred(s,1)
    =
    \matr{4+\cfrac{12}{s^4} & 4s+\cfrac{4}{s^3}\\[3ex]
        4s+\cfrac{4}{s^3} & 2s^2+8+\cfrac{6}{s^2}},
    \label{eq:MooneyPureShearHessian}
\end{equation}
and
\begin{equation}
    \det\D^2\gred(s,1)
    =
    -\frac{8}{s^6}\left(s^8-4s^6-2s^4-12s^2-7\right).
    \label{eq:MooneyPureShearDet}
\end{equation}
The critical tensile stretch is therefore determined by
\begin{equation}
    s_\ast^8-4s_\ast^6-2s_\ast^4-12s_\ast^2-7=0
    \qquad\iff\qquad
    s_\ast\approx 2.22512\,.
    \label{eq:MooneyPureShearCritical}
\end{equation}
Since $\gred_{,xx}(s,1)=4+\frac{12}{s^4}>0$, the main pure-shear stress--stretch response remains monotone at $s=s_\ast$.
The loss of positive definiteness is therefore not a turning point of the pure-shear branch, as it results from a coupled homogeneous perturbation away from $y=1$.

The same conclusion is obtained from the logarithmic total potential.
Indeed, along the pure-shear equilibrium, we have
\begin{equation}
    \det\D^2\widetilde\Pi
    =
    \det\left(\diag(s,1)\.\D^2\gred(s,1)\.\diag(s,1)\right)
    =
    s^2\det\D^2\gred(s,1)\,.
\end{equation}
Thus, $\Pi$ and $\widetilde\Pi$ become singular at precisely the same critical stretch $s_\ast$, whereas $\D^2\gredtilde$ remains positive definite throughout.

To determine the direction of the bifurcation, we prescribe the dead-load path corresponding to the pure-shear solution,
\begin{equation}
    \matr{t_1(s)\\t_2(s)}
    =
    \D\gred(s,1)
    =\matr{4\left(s-\cfrac{1}{s^3}\right)\\[2ex]
        2\left(s^2-\cfrac{1}{s^2}\right)}.
\end{equation}
The pure-shear equilibrium $(x(s),y(s))=(s,1)$ therefore forms the main solution branch.
At $s=s_\ast$, the Hessian has a one-dimensional kernel in the direction
\begin{equation}
    \matr{1\\-\kappa_\ast},
    \qquad
    \kappa_\ast
    \colonequals
    \frac{s_\ast^4+3}{s_\ast(s_\ast^4+1)}
    \approx 0.48464.
    \label{eq:MooneyPureShearMode}
\end{equation}
Hence, the critical mode is neither tangent nor orthogonal to the pure-shear path $(1,0)^T$, pointing into the $(x,y)$ plane with increasing $x$ and decreasing $y$.

To determine how the secondary branch departs from the main pure-shear branch, we write
\begin{equation}
    q_{\rm ps}(s)\colonequals\matr{s\\1},
    \qquad
    q_{\rm sec}(s)\colonequals\matr{x_{\rm sec}(s)\\y_{\rm sec}(s)}.
\end{equation}
Here, $s$ parametrizes the prescribed dead loads $t(s)=\D\gred(q_{\rm ps}(s))$ (with subscript ``$\mathrm{ps}$'' in $q_{\rm ps}$ denoting the pure-shear branch) and the secondary branch is defined as a second solution corresponding to the same loads,
\begin{equation}
    \D\gred(q_{\rm sec}(s))
    =
    \D\gred(q_{\rm ps}(s)).
    \label{eq:secondaryEquilibrium}
\end{equation}
Differentiating \eqref{eq:secondaryEquilibrium} with respect to $s$ gives
\begin{equation}
    \D^2\gred(q_{\rm sec}(s))\.q_{\rm sec}'(s)
    =
    \D^2\gred(q_{\rm ps}(s))\.q_{\rm ps}'(s).
\end{equation}
At the bifurcation point,
\begin{equation}
    q_{\rm sec}(s_\ast)=q_{\rm ps}(s_\ast)=\matr{s_\ast\\1},
    \qquad
    q_{\rm ps}'(s_\ast)=\matr{1\\0}= e_1\,,
\end{equation}
and therefore
\begin{equation}
    \D^2\gred(s_\ast,1)
    \left[q_{\rm sec}'(s_\ast)-e_1\right]
    =0\,.
    \label{eq:secondaryTangentKernel}
\end{equation}
The corresponding zero-eigenvector of $\D^2\gred(s_\ast,1)$ is
\begin{equation}
    v_\ast=\matr{1\\-\kappa_\ast}.
\end{equation}
Since the zero eigenvalue is simple, \eqref{eq:secondaryTangentKernel} implies that, for some scalar $a_\ast$,
\begin{equation}
    q_{\rm sec}'(s_\ast)-e_1
    =
    a_\ast\.v_\ast,
\end{equation}
or equivalently
\begin{equation}
    q_{\rm sec}'(s_\ast)
    =
    \matr{1+a_\ast\\-a_\ast\kappa_\ast}.
    \label{eq:secondaryTangent}
\end{equation}
Thus, the zero-eigenvector $v_\ast$ describes the direction in which the secondary branch separates from the main pure-shear branch.
The scalar $a_\ast$ determines the rate of this separation with respect to the load parameter $s$ and is obtained by inserting
\begin{equation}
    q_{\rm sec}(s)
    =
    q_{\rm ps}(s_\ast)
    +(s-s_\ast)\left[e_1+a_\ast\.v_\ast\right]
    +\mathcal{O}\left((s-s_\ast)^2\right)
\end{equation}
into the equilibrium equation \eqref{eq:secondaryEquilibrium} and comparing the terms of second order in $s-s_\ast$.
For the present Mooney--Rivlin example, the next-order expansion gives
\begin{equation}
    a_\ast\approx 1.74612
    \qquad\implies\qquad
    q_{\rm sec}'(s_\ast)
    \approx
    \matr{2.74612\\-0.84624}.
\end{equation}
Thus, for increasing loading beyond $s_\ast$, the secondary solution satisfies
\begin{equation}
    x_{\rm sec}(s)>s\,,
    \qquad
    y_{\rm sec}(s)<1
\end{equation}
locally relative to the pure-shear solution at the same prescribed loads.
The secondary branch is therefore no longer a pure-shear deformation.
On a planar-tension strip whose transverse ends $X_2 \in \{0, a_2\}$ are held at zero transverse displacement ($u_2 = 0$), the end-to-end mean transverse stretch remains fixed at unity and this homogeneous secondary branch $y_{\rm sec}(s) < 1$ is kinematically inadmissible. Before turning to the non-homogeneous planar-tension boundary-value problem in Section~\ref{sec:analyticalBifurcation} (where $s_\ast \approx 2.22512$ reappears as the slender-strip long-wave limit of thin-sheet in-plane wrinkling), Section~\ref{sec:neckingConvexity} establishes how global strict convexity of $\gred$ governs uniaxial Consid\`ere necking, Biot-stress monotonicity across the three Treloar modes, and constitutive design.

\section{Uniaxial necking and consequences of reduced-energy convexity}
\label{sec:neckingConvexity}

%
Section~\ref{sec:planeStressConvexity} established that principal-stretch convexity of $\gred$ differs fundamentally from logarithmic-stretch convexity of $\gredtilde$. Before turning to non-homogeneous planar-tension in-plane wrinkling, we formulate uniaxial Consid\`ere necking, trace how global strict convexity of $\gred$ governs Biot-stress monotonicity and dead-load stability across the three classical Treloar modes, show why global strict convexity of $\gred$ rules out tension--compression inversion symmetry, and compare the reduced-energy convexity of Ogden and hyper-Hooke Carroll models.

\subsection{The Consid\`ere necking criterion in incompressible and compressible elasticity}
\label{sec:considere}

%
Consider first a general (possibly compressible) uniform isotropic hyperelastic bar undergoing symmetric uniaxial deformation with axial stretch $\lambda_1 > 0$ and equal traction-free lateral stretches $\lambda_2 = \lambda_3 = \lambda_2(\lambda_1) > 0$, so that $\sigma_2 = \sigma_3 = 0$ with volume ratio $J \colonequals \det F = \lambda_1\lambda_2\lambda_3 =\ \lambda_1\.(\lambda_2(\lambda_1))^2 > 0$, reducing to $J \equiv 1$ in the incompressible case. Let $\tBiot^{1,{\rm uni}}(\lambda_1)$ denote the axial Biot (engineering) stress, $\sigma_1^{\rm uni}(\lambda_1)$ the axial Cauchy stress, and $\tau_1^{\rm uni}(\lambda_1) = J(\lambda_1)\.\sigma_1^{\rm uni}(\lambda_1)$ the axial Kirchhoff stress. In terms of the logarithmic axial strain $\xi = \log\lambda_1$, we write $\widehat{\sigma}_1^{\rm uni}(\xi) \colonequals \sigma_1^{\rm uni}(e^\xi)$ and $\widehat{\tau}_1^{\rm uni}(\xi) \colonequals \tau_1^{\rm uni}(e^\xi)$. Because the current cross-sectional area ratio is $\lambda_2\lambda_3 =$\ $(\lambda_2(\lambda_1))^2 = J(\lambda_1)/\lambda_1$, equilibrium of the axial force gives the exact identity
\begin{equation}
    \tBiot^{1,{\rm uni}}(\lambda_1)
    = \bigl(\lambda_2(\lambda_1)\bigr)^2\,\sigma_1^{\rm uni}(\lambda_1)
    = \frac{J(\lambda_1)}{\lambda_1}\,\sigma_1^{\rm uni}(\lambda_1)
    = \frac{\tau_1^{\rm uni}(\lambda_1)}{\lambda_1}\,.
    \label{eq:uniaxialForceBalance}
\end{equation}
Under strict incompressibility ($J(\lambda_1) \equiv 1$, $\lambda_2(\lambda_1) = \lambda_1^{-1/2}$, and $\tau_1^{\rm uni} \equiv \sigma_1^{\rm uni}$), differentiating \eqref{eq:uniaxialForceBalance} with respect to $\lambda_1$ yields
\begin{equation}
    \frac{\mathrm{d}}{\mathrm{d}\lambda_1}\. \tBiot^{1,{\rm uni}}(\lambda_1)
    = \frac{1}{\lambda_1}\frac{\mathrm{d}\sigma_1^{\rm uni}(\lambda_1)}{\mathrm{d}\lambda_1}
      - \frac{\sigma_1^{\rm uni}(\lambda_1)}{\lambda_1^2}
    = \frac{1}{\lambda_1^2}\Bigl[\left.\frac{\mathrm{d}\widehat{\sigma}_1^{\rm uni}(\xi)}{\mathrm{d}\xi}\right|_{\xi=\log\lambda_1} - \widehat{\sigma}_1^{\rm uni}(\log\lambda_1)\Bigr].
    \label{eq:considereIncompDerivative}
\end{equation}
The Consid\`ere necessary condition for the onset of uniaxial necking \cite{considere1885,hutchinson1983necking} is a stationary point of the engineering stress curve, which by \eqref{eq:considereIncompDerivative} holds in three equivalent forms:
\begin{equation}
    \frac{\mathrm{d}}{\mathrm{d}\lambda_1}\. \tBiot^{1,{\rm uni}}(\lambda_1) = 0
    \quad\Longleftrightarrow\quad
    \frac{\mathrm{d}\sigma_1^{\rm uni}(\lambda_1)}{\mathrm{d}\lambda_1} = \frac{\sigma_1^{\rm uni}(\lambda_1)}{\lambda_1}
    \quad\Longleftrightarrow\quad
    \left.\frac{\mathrm{d}\widehat{\sigma}_1^{\rm uni}(\xi)}{\mathrm{d}\xi}\right|_{\xi=\log\lambda_1} = \widehat{\sigma}_1^{\rm uni}(\log\lambda_1)\,.
    \label{eq:considereEquiv}
\end{equation}
Geometrically, the middle equality in \eqref{eq:considereEquiv} states that a ray drawn from the coordinate origin $(0,0)$ in the $(\lambda_1, \sigma_1^{\rm uni})$ plane is tangent to the Cauchy-stress curve at the critical necking stretch.

For a compressible hyperelastic solid ($J(\lambda_1) \not\equiv 1$), differentiating $\tBiot^{1,{\rm uni}} = \tau_1^{\rm uni}/\lambda_1$ shows that the exact origin-tangent rule transfers verbatim to the Kirchhoff stress $\tau_1^{\rm uni}$:
\begin{equation}
    \frac{\mathrm{d}}{\mathrm{d}\lambda_1}\. \tBiot^{1,{\rm uni}}(\lambda_1) = 0
    \quad\Longleftrightarrow\quad
    \frac{\mathrm{d}\tau_1^{\rm uni}(\lambda_1)}{\mathrm{d}\lambda_1} = \frac{\tau_1^{\rm uni}(\lambda_1)}{\lambda_1}
    \quad\Longleftrightarrow\quad
    \left.\frac{\mathrm{d}\widehat{\tau}_1^{\rm uni}(\xi)}{\mathrm{d}\xi}\right|_{\xi=\log\lambda_1} = \widehat{\tau}_1^{\rm uni}(\log\lambda_1)\,.
    \label{eq:considereKirchhoff}
\end{equation}
Expressed in terms of the Cauchy stress $\sigma_1^{\rm uni}$, the derivative of \eqref{eq:uniaxialForceBalance} retains an explicit volume-change term,
\begin{equation}
    \frac{\mathrm{d}}{\mathrm{d}\lambda_1}\. \tBiot^{1,{\rm uni}}(\lambda_1)
    = \frac{J(\lambda_1)}{\lambda_1^2}\left[\lambda_1\frac{\mathrm{d}\sigma_1^{\rm uni}(\lambda_1)}{\mathrm{d}\lambda_1}
      - \left(1 - \frac{\lambda_1 J'(\lambda_1)}{J(\lambda_1)}\right)\sigma_1^{\rm uni}(\lambda_1)\right].
    \label{eq:considereCompCauchy}
\end{equation}
The quadratic Hencky strain energy $W_{\mathrm{Hencky}}(F) = \mu_0\norm{\log U}^2 + \frac{\lambda_{\mathrm{L},0}}{2}(\tr\log U)^2$ \cite{Hencky1928,neff2015henckymain} with Frobenius norm $\norm{A} \colonequals \sqrt{\tr(A^T A)}$, infinitesimal shear modulus $\mu_0 > 0$, first Lam\'e parameter $\lambda_{\mathrm{L},0}$, infinitesimal Poisson's ratio $\nu_0 = \lambda_{\mathrm{L},0}/\bigl[2(\lambda_{\mathrm{L},0} + \mu_0)\bigr]$, and Young's modulus $E_0 = 2\mu_0(1 + \nu_0)$ makes both the compressibility shift and the constitutive dichotomy transparent. Along uniaxial tension, $J(\lambda_1) = \lambda_1^{1 - 2\nu_0}$ and $\tau_1^{\rm uni}(\lambda_1) = E_0\log\lambda_1$, whence
\begin{equation}
    \tBiot^{1,{\rm uni}}(\lambda_1) = E_0\,\frac{\log\lambda_1}{\lambda_1}\,,
    \qquad
    \sigma_1^{\rm uni}(\lambda_1) = E_0\,\frac{\log\lambda_1}{\lambda_1^{1 - 2\nu_0}}\,.
    \label{eq:henckyUniaxial}
\end{equation}
For every Poisson ratio $\nu_0 \in (-1, 1/2]$, the engineering stress $\tBiot^{1,{\rm uni}}$ attains its unique maximum at $\lambda_1 = e \approx 2.7183$ with $(\tBiot^{1,{\rm uni}})''(e) = -E_0/e^3 < 0$, which coincides identically with the Kirchhoff origin-tangent point of \eqref{eq:considereKirchhoff}. By contrast, the Cauchy-stress origin-tangent equation $\lambda_1(\sigma_1^{\rm uni})' = \sigma_1^{\rm uni}$ gives $\lambda_1 = \exp\bigl(1/(2 - 2\nu_0)\bigr)$, yielding $2.1170$ at $\nu_0 = 1/3$, $2.6655$ at $\nu_0 = 0.49$, and $e \approx 2.7183$ only in the incompressible limit $\nu_0 = 1/2$ ($E_0 = 3\mu_0$, $J \equiv 1$). In that incompressible limit, the logarithmic reduced energy $\gredtilde_{\mathrm{Hencky}}(\xi,\eta) = \mu_0\bigl[\xi^2 + \eta^2 + (\xi + \eta)^2\bigr]$ has the constant positive definite Hessian $\D^2\gredtilde_{\mathrm{Hencky}} = 2\mu_0\matrs{2 & 1 \\ 1 & 2} \in \Sym^{++}(2)$. Thus, incompressible quadratic Hencky elasticity satisfies both global Hill monotonicity and strict TSTS-M$^{++}$ ($\mathrm{d}\widehat{\sigma}_1^{\rm uni}/\mathrm{d}\xi \equiv 3\mu_0 > 0$), yet loses positive definiteness of $\D^2\gred_{\mathrm{Hencky}}$ at equibiaxial stretch $s = e^{1/3} \approx 1.3956$ ($\omega_{\rm TK}(s) = \gred_{,xx}(s,s) - \gred_{,xy}(s,s) = 0$, \eqref{eq:TK_eigenvalues}) and undergoes uniaxial Consid\`ere necking at $\lambda_1 = e \approx 2.7183$ ($\det\D^2\gred_{\mathrm{Hencky}}(e, e^{-1/2}) = 0$).

\begin{figure}[htbp]
    \centering
    \includegraphics[width=\linewidth]{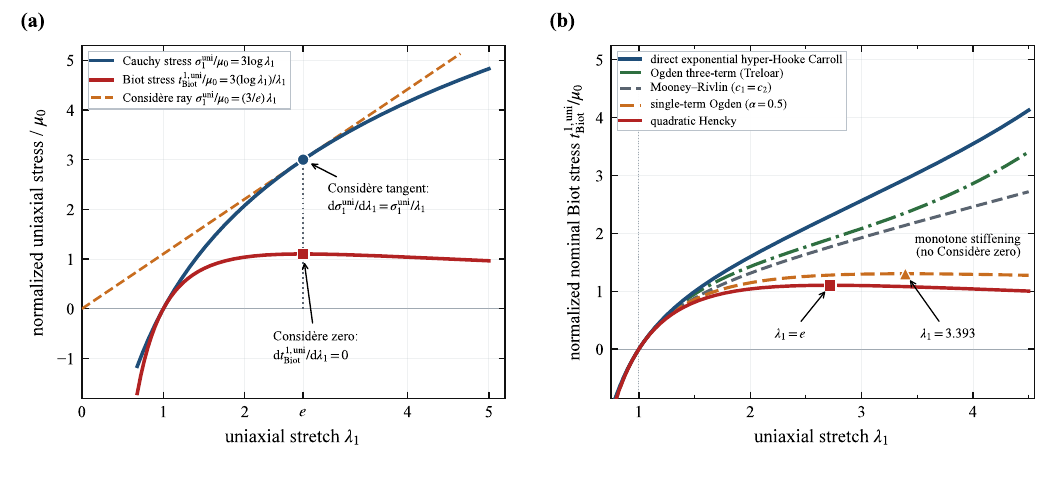}
    \caption{Uniaxial Consid\`ere origin-tangent construction and constitutive comparison of necking versus globally monotone incompressible hyperelastic responses, normalized by each model's infinitesimal shear modulus $\mu_0$ (matched initial uniaxial slope $3$). (a) Incompressible quadratic Hencky model: the Consid\`ere ray through $(0,0)$ is tangent to the Cauchy-stress curve at $\lambda_1 = e$, coinciding with the stationary Biot-stress peak despite global logarithmic convexity $\D^2\gredtilde_{\mathrm{Hencky}} \in \Sym^{++}(2)$. (b) Normalized uniaxial Biot stress $\tBiot^{1,{\rm uni}}(\lambda_1)/\mu_0$ across five incompressible models, contrasting two softening laws with finite Consid\`ere peaks (quadratic Hencky and sub-linear single-term Ogden, $\alpha = 0.5$) against three strictly monotone responses: equal-parameter Mooney--Rivlin, Ogden's 1972 three-term Treloar calibration \cite{ogden1972large}, and the Treloar-calibrated direct exponential hyper-Hooke Carroll model (Section~\ref{sec:whyConvexGred}), which satisfies $\D^2\gred \in \Sym^{++}(2)$ on $\Rp^2$ and excludes all three tensile dead-load instabilities (Section~\ref{sec:unifiedConvexity}).}
    \label{fig:s3_necking}
\end{figure}

In tensile uniaxial loading ($\lambda_1 > 1$) of an incompressible hyperelastic bar, \eqref{eq:considereEquiv} distinguishes three representative tensile responses. First, when a single tensile root $\lambda_{\rm neck} > 1$ solves $\frac{\mathrm{d}\sigma_1^{\rm uni}}{\mathrm{d}\lambda_1} = \frac{\sigma_1^{\rm uni}}{\lambda_1}$ with the engineering stress slope turning from positive to negative, the bar undergoes non-stabilized necking, as in the incompressible quadratic Hencky law at $\lambda_{\rm neck} = e$ (Fig.~\ref{fig:s3_necking}a). Second, when $\frac{\mathrm{d}\sigma_1^{\rm uni}(\lambda_1)}{\mathrm{d}\lambda_1} > \frac{\sigma_1^{\rm uni}(\lambda_1)}{\lambda_1}$ holds for every $\lambda_1 > 0$ (equivalently $\frac{\mathrm{d}}{\mathrm{d}\lambda_1}\tBiot^{1,{\rm uni}}(\lambda_1) > 0$ and $\mathrm{d}\widehat{\sigma}_1^{\rm uni}/\mathrm{d}\xi > \widehat{\sigma}_1^{\rm uni}$), no ray from the origin is tangent to the Cauchy-stress curve and necking is excluded globally, as for the incompressible Mooney--Rivlin energy ($c_1 > 0$, $c_2 \ge 0$) and the direct exponential hyper-Hooke Carroll calibrations satisfying the global reduced-energy convexity criterion of Section~\ref{sec:whyConvexGred} (Fig.~\ref{fig:s3_necking}b). Third, when two tensile roots $1 < \lambda_{\rm neck,1} < \lambda_{\rm neck,2}$ satisfy $\frac{\mathrm{d}\sigma_1^{\rm uni}}{\mathrm{d}\lambda_1} = \frac{\sigma_1^{\rm uni}}{\lambda_1}$, corresponding to a local maximum followed by a local minimum of $\tBiot^{1,{\rm uni}}$, neck initiation is followed by restiffening, and steady cold-drawing propagation at a constant coexistence dead load occurs when the Maxwell equal-area rule is also satisfied \cite{hutchinson1983necking}.

The derivative in \eqref{eq:considereIncompDerivative} includes lateral contraction. The fixed-lateral derivative holds the cross-sectional area constant. For a compressible spectral energy $g(\lambda_1,\lambda_2,\lambda_3)$, holding $(\lambda_2,\lambda_3)$ fixed keeps the cross-sectional area constant ($\tBiot^1 = \lambda_2\lambda_3\sigma_1$), so the partial derivatives share the same sign:
\begin{equation}
    \frac{\partial \tBiot^1}{\partial\lambda_1}(\lambda_1,\lambda_2,\lambda_3) > 0
    \quad\Longleftrightarrow\quad
    \frac{\partial\sigma_1}{\partial\lambda_1}(\lambda_1,\lambda_2,\lambda_3) > 0
    \quad\Longleftrightarrow\quad
    \frac{\partial\widehat{\sigma}_1}{\partial(\log\lambda_1)}(\log\lambda_1,\log\lambda_2,\log\lambda_3) > 0\,.
    \label{eq:tensionExtension}
\end{equation}
Strict Legendre--Hadamard ellipticity (tested on the rank-one perturbation $e_1 \otimes e_1$, where $\{e_1, e_2, e_3\}$ is the standard Cartesian basis of $\R^3$) and TSTS-M$^{++}$ each imply \eqref{eq:tensionExtension}. In traction-free uniaxial tension, however, lateral contraction ($\.\lambda_2'(\lambda_1) < 0$, as in incompressible solids or compressible solids with positive tangent Poisson contraction) reduces the cross-sectional area as $\lambda_1$ increases, adding the negative geometric softening term $-\sigma_1^{\rm uni}/\lambda_1^2$ in \eqref{eq:considereIncompDerivative} (and in incompressible elasticity, varying $\lambda_1$ at fixed $(\lambda_2,\lambda_3)$ leaves the constraint manifold $J = 1$). Consequently, neither strict Legendre--Hadamard ellipticity, nor Hill's inequality, nor TSTS-M$^{++}$ excludes uniaxial Consid\`ere necking.

How the one-dimensional Consid\`ere peak at $\lambda_1 = e$ translates into three-dimensional diffuse necking and post-fold hourglass snap-back in a nearly incompressible quadratic Hencky bar (in contrast to neck-free uniform extension of the initial-modulus-matched direct exponential hyper-Hooke Carroll bar) is verified numerically using locking-free mixed finite elements in Section~\ref{sec:hencky3dNecking}.

\subsection{Biot-stress monotonicity in the Treloar modes and dead-load stability}
\label{sec:unifiedConvexity}

%
Recall from Section~\ref{sec:convexity_plots} that three-dimensional permutation symmetry of $g(\lambda_1,\lambda_2,\lambda_3)$ gives $\gred(x,y) = \gred(y,x) = \gred\bigl(x,(xy)^{-1}\bigr)$ and $\gred_{,y}(x,y) = -(xy^2)^{-1}\gred_{,y}\bigl(x,(xy)^{-1}\bigr)$, so the lateral Biot stress vanishes identically along the symmetric uniaxial path $y = x^{-1/2}$ ($t_2^{\rm ps}(x,x^{-1/2}) = 0$ for all $x > 0$) and the undeformed state is stress-free, $\D\gred(1,1) = (0,0)^T$. For the incremental stability analysis, we impose global positive definiteness of the Hessian $\D^2\gred$ of the reduced energy (sufficient for strict convexity in the principal stretches),
\begin{equation}
    \D^2\gred(x,y) \in \Sym^{++}(2) \qquad \forall\;(x,y)\in\Rp^2\,,
    \label{eq:global_gred_pd}
\end{equation}
which implies strict monotonicity of the plane-stress Biot-stress map, $\iprod{\D\gred(q) - \D\gred(\widetilde{q}),\,q - \widetilde{q}} > 0$ for all $q \neq \widetilde{q}$ in $\Rp^2$, and makes $\D\gred\col\Rp^2\to\R^2$ globally one-to-one. Applying \eqref{eq:global_gred_pd} directly to the three Treloar-mode tangent formulas \eqref{eq:equiSlope}, \eqref{eq:uniSlope}, and \eqref{eq:psSlope} derived in Section~\ref{sec:planeStressBiot} (with active Biot stresses $\tBiot^{1,{\rm uni}}(\lambda_1) \colonequals t_1^{\rm ps}(\lambda_1,\lambda_1^{-1/2})$, $\tBiot^{\rm equi}(s) \colonequals t_1^{\rm ps}(s,s)$, and $\tBiot^{1,{\rm pt}}(x) \colonequals t_1^{\rm ps}(x,1)$) immediately enforces strictly positive slopes everywhere on $(0,\infty)$:
\begin{equation}
    \frac{\mathrm{d}\tBiot^{1,{\rm uni}}}{\mathrm{d}\lambda_1} = \frac{\det\D^2\gred}{\gred_{,yy}} > 0\,,
    \qquad
    \frac{\mathrm{d}\tBiot^{\rm equi}}{\mathrm{d}s} = \omega_{\rm rad}(s) > 0\,,
    \qquad
    \frac{\mathrm{d}\tBiot^{1,{\rm pt}}}{\mathrm{d}x} = \gred_{,xx}(x,1) > 0\,.
    \label{eq:treloar_slopes}
\end{equation}
(Even for a merely $C^1$ strictly convex $\gred$, testing $\iprod{\D\gred(\widetilde{q}) - \D\gred(q),\,\widetilde{q} - q} > 0$ along each curve directly gives strict monotonicity because $t_2^{\rm ps} = 0$ in uniaxial loading, $t_1^{\rm ps} = t_2^{\rm ps}$ in equibiaxial loading, and $\Delta y = 0$ in planar tension.) Consequently, the active principal Biot stress in every Treloar mode is strictly increasing and uniquely invertible as a one-dimensional stress--stretch curve on $(0,\infty)$. In uniaxial tension, $\mathrm{d}\tBiot^{1,{\rm uni}}/\mathrm{d}\lambda_1 > 0$ excludes Consid\`ere necking globally via \eqref{eq:considereIncompDerivative}, while global injectivity of $\D\gred$ rules out asymmetric uniaxial states. In equibiaxial dead-load tension, testing $\D^2\gred(s,s) \succ 0$ on $(1,-1)^T$ gives $\omega_{\rm TK}(s) = \gred_{,xx}(s,s) - \gred_{,xy}(s,s) > 0$, and global injectivity of $\D\gred$ together with $\D\gred(y,x) = \bigl(t_2^{\rm ps}(x,y), t_1^{\rm ps}(x,y)\bigr)^T$ forces $x = y$ whenever $t_1^{\rm ps} = t_2^{\rm ps}$, excluding both local and global Treloar--Kearsley bifurcations.

Strict monotonicity of the three one-dimensional Treloar curves is a necessary consequence of \eqref{eq:global_gred_pd}, whereas the converse does not hold. For incompressible Mooney--Rivlin with $c_1 = c_2 = 1\,\mathrm{MPa}$, all three uniaxial, equibiaxial, and planar-tension Biot-stress curves increase strictly on $(0,\infty)$ (with positive slope lower bounds $\inf \mathrm{d}\tBiot/\mathrm{d}\lambda$ of $2\,\mathrm{MPa}$ in uniaxial tension, $16.31\,\mathrm{MPa}$ in equibiaxial tension, and $4\,\mathrm{MPa}$ in planar tension, cf.~Fig.~\ref{Afshin_Monotonicity_of_the_Mooney_Rivlin_Example}), yet in-plane off-axis modes still trigger equibiaxial Treloar--Kearsley bifurcation at equibiaxial stretch $s_{\rm TK} \approx 1.3918$ (Section~\ref{sec:ADINA}, \eqref{eq:TK_eigenvalues}) and thin-sheet half-space planar-tension wrinkling at $\lambda_{\mathrm{HS,2D}} \approx 2.0903$ (Section~\ref{sec:thinSheetDispersion}). Global positive definiteness \eqref{eq:global_gred_pd}, which is sufficient for global strict convexity of $\gred$ on $\Rp^2$, restores stability in planar tension by controlling the lateral constraint stress and the in-plane incremental shear stiffness. More generally, for any $(x, y) \in \Rp^2$, exchange symmetry $\gred(y,x) = \gred(x,y)$ yields $\D\gred(y,x) = \bigl(t_2^{\rm ps}(x,y), t_1^{\rm ps}(x,y)\bigr)^T$; pairing $\D\gred(x,y) - \D\gred(y,x)$ with $(x - y, y - x)^T$ shows that convexity of $\gred$ on $\Rp^2$ directly implies the \emph{planar stress ordered-forces inequality} \cite{truesdell65},
\begin{equation}
    0 \le \frac{1}{2}\biginnerproduct{\D\gred(x,y) - \D\gred(y,x),\,\matr{x - y\\ y - x}}
      = \bigl(t_1^{\rm ps}(x,y) - t_2^{\rm ps}(x,y)\bigr)(x - y) \qquad \forall\;(x,y)\in\Rp^2\,,
    \label{eq:planar_tension_monotonicity_pairing}
\end{equation}
which is strict whenever $\gred$ is strictly convex (in particular under \eqref{eq:global_gred_pd}) and $x \neq y$, equivalently keeping the symmetric in-plane reference shear stiffness $\mathcal{A}_{1212} + \mathcal{A}_{1221} = \bigl(t_1^{\rm ps}(x,y) - t_2^{\rm ps}(x,y)\bigr)/(x - y) > 0$ throughout $\Rp^2$. Equation \eqref{eq:planar_tension_monotonicity_pairing} is the nominal (Biot) principal-stress analogue of the classical Baker--Ericksen inequality $\bigl(\sigma_1(x,y) - \sigma_2(x,y)\bigr)(x - y) > 0$ ($x \neq y$) for principal Cauchy stresses \cite{bakerEri54,truesdell65}, but the two conditions are not equivalent. On the one hand, both the incompressible Mooney--Rivlin model ($c_1, c_2 > 0$) and the incompressible quadratic Hencky model satisfy the strict Baker--Ericksen inequality throughout $\Rp^2$ yet violate \eqref{eq:planar_tension_monotonicity_pairing} beyond nominal-stress crossover ($x > 2$ along $y = 1$ for $c_1 = c_2$ and for Hencky). On the other hand, since $\sigma_1 = x \cdot t_1^{\rm ps}$ and $\sigma_2 = y \cdot t_2^{\rm ps}$ under incompressible plane stress ($J = 1$), the exact algebraic identity
\begin{equation}
    \bigl(\sigma_1(x,y) - \sigma_2(x,y)\bigr)(x - y)
    = \frac{x + y}{2}\bigl(t_1^{\rm ps}(x,y) - t_2^{\rm ps}(x,y)\bigr)(x - y)
    + \frac{(x - y)^2}{2}\bigl(t_1^{\rm ps}(x,y) + t_2^{\rm ps}(x,y)\bigr)
    \label{eq:planar_be_of_decomp}
\end{equation}
shows that strict planar stress ordered forces imply strict planar Baker--Ericksen wherever $t_1^{\rm ps} + t_2^{\rm ps} \ge 0$, whereas in biaxial compression ($t_1^{\rm ps} + t_2^{\rm ps} < 0$) the planar stress ordered-forces inequality alone does not imply the Baker--Ericksen inequality. For a three-dimensional permutation-symmetric incompressible energy, global strict convexity of $\gred$ on $\Rp^2$ nevertheless implies both inequalities simultaneously: restricting $\gred$ to $u \mapsto \gred(u, z)$ at fixed $z = (xy)^{-1}$ gives $\bigl(\gred_{,x}(x,z) - \gred_{,x}(y,z)\bigr)(x - y) = (x^{-1} + y^{-1})(\sigma_1 - \sigma_2)(x - y) > 0$. Specializing \eqref{eq:planar_tension_monotonicity_pairing} to planar tension ($x > 1$, $y = 1$, $t_3^{\rm ps} = 0$), and integrating $\gred_{,yy}(x,\widetilde{y}) > 0$ from the stress-free uniaxial contraction $\widetilde{y} = x^{-1/2}$ to $\widetilde{y} = 1$ so that $t_2^{\rm ps}(x,1) > 0$, shows that the axial pulling stress strictly dominates the transverse constraint stress at every tensile stretch:
\begin{equation}
    t_1^{\rm ps}(x,1) > t_2^{\rm ps}(x,1) > 0 \qquad \forall\; x > 1\,.
    \label{eq:planar_tension_ordering}
\end{equation}
At $(x,1,x^{-1})$ with $t_3^{\rm ps} = 0$, the off-diagonal components of the fixed-pressure reference elasticity tensor $\mathcal{A}_{ijkl} \colonequals \partial (S_1)_{ij}/\partial F_{kl}$, namely the reference shear moduli $\mathcal{A}_{ijij} = (\lambda_i t_i^{\rm ps} - \lambda_j t_j^{\rm ps})/(\lambda_i^2 - \lambda_j^2)$ and $\mathcal{A}_{ijji} = (\lambda_j t_i^{\rm ps} - \lambda_i t_j^{\rm ps})/(\lambda_i^2 - \lambda_j^2)$ ($i \neq j$), therefore satisfy $\mathcal{A}_{ijij} + \mathcal{A}_{ijji} = (t_i^{\rm ps} - t_j^{\rm ps})/(\lambda_i - \lambda_j) > 0$ and $\mathcal{A}_{ijij} - \mathcal{A}_{ijji} = (t_i^{\rm ps} + t_j^{\rm ps})/(\lambda_i + \lambda_j) > 0$ across all three principal planes $(1,2)$, $(1,3)$, and $(2,3)$. For any non-zero superimposed infinitesimal in-plane displacement-gradient increment $H = \nabla_X u \in \R^{2\times 2}\setminus\{0\}$ ($H_{ij} = \partial u_i/\partial X_j$), the incremental dead-load potential density decomposes accordingly into
\begin{equation}
\begin{aligned}
    &\iprod{\D^2\gred(x,1).\matr{H_{11}\\H_{22}},\,\matr{H_{11}\\H_{22}}}
    + \frac{\mathcal{A}_{1212} + \mathcal{A}_{1221}}{2}(H_{12} + H_{21})^2
    + \frac{\mathcal{A}_{1212} - \mathcal{A}_{1221}}{2}(H_{12} - H_{21})^2 \\[0.6ex]
    &\quad = \iprod{\D^2\gred(x,1).\matr{H_{11}\\H_{22}},\,\matr{H_{11}\\H_{22}}} \\[0.4ex]
    &\quad\phantom{= \langle\D^2\gred} {} + \frac{\gred_{,x}(x,1) - \gred_{,y}(x,1)}{2(x - 1)}(H_{12} + H_{21})^2
    + \frac{\gred_{,x}(x,1) + \gred_{,y}(x,1)}{2(x + 1)}(H_{12} - H_{21})^2 > 0\,,
\end{aligned}
\label{eq:planar_tension_quadratic_form}
\end{equation}
and for a three-dimensional increment $\widetilde{H} = \nabla_X u \in \R^{3\times 3}\setminus\{0\}$, eliminating $\widetilde{H}_{33}$ via the linearized incompressibility constraint $\widetilde{H}_{11}/x + \widetilde{H}_{22} + x\widetilde{H}_{33} = 0$ yields the same positive definite normal form plus all three positive shear blocks in three dimensions. Global positive definiteness \eqref{eq:global_gred_pd} therefore excludes non-trivial dead-load planar-tension wrinkling modes at all tensile stretches $x > 1$ and all wavenumbers in thin-sheet plane stress, thick-block plane strain, and three-dimensional incompressible elasticity.

Three-dimensional permutation symmetry of $g$ is indispensable for \eqref{eq:treloar_slopes}--\eqref{eq:planar_tension_ordering} (an arbitrary two-variable convex function such as $(x - 1)^2 + (y - 1)^2$ fails to give $t_2^{\rm ps}(x,x^{-1/2}) = 0$), and wrinkling exclusion is specific to tension ($x > 1$). Under planar compression ($0 < x < 1$), compressive stresses $t_1^{\rm ps}(x,1) < t_2^{\rm ps}(x,1) < 0$ turn the rotational shear stiffness $(t_1^{\rm ps} + t_2^{\rm ps})/(x + 1)$ negative, triggering standard compressive surface wrinkling even in a neo-Hookean solid ($x \approx 0.7265$ in plane stress and $x \approx 0.6907$ in plane strain). Global convexity on all of $\Rp^2$ is strictly stronger than local positive definiteness along the single line $y = 1$, as Section~\ref{sec:analyticalBifurcation} shows for Mooney--Rivlin solids with $0 < c_2/c_1 \le 1/3$.

\paragraph[Structural stability versus pointwise material stability.]{Structural stability versus pointwise material stability.}
Positive definiteness of the Hessian $\D^2\gred$ of the reduced energy \eqref{eq:global_gred_pd} on $\Rp^2$ is a structural stability property tied to the dead-load boundary-value problem, in contrast to pointwise material stability conditions such as Legendre--Hadamard ellipticity and TSTS-M$^{++}$. Classical material stability criteria, including Legendre--Hadamard ellipticity ($\D^2_F W(F).[a \otimes b, a \otimes b] > 0$ for all non-zero admissible rank-one perturbations $a\otimes b$, with $\iprod{a, F^{-T}b}=0$ under incompressibility) and TSTS-M$^{++}$ (positive definiteness of the logarithmic stress--strain tangent at a single deformation state), concern only one material point. They constrain the local constitutive tangent without coupling it to cross-sectional area changes, boundary loading conditions, or the global geometry of the body. A globally positive definite logarithmic stress--strain tangent implies $\iprod{\widehat{\sigma}(\log V_1)-\widehat{\sigma}(\log V_2),\log V_1-\log V_2}>0$ for distinct admissible left stretches $V_1,V_2\in\Sym^{++}(3)$ (with $V = \sqrt{F F^T}$ and $\widehat{\sigma}(\log V) = \sigma$ the Cauchy stress in terms of $\log V$), with $\det V_i=1$ under incompressibility. Accordingly, an incompressible strain energy can satisfy global TSTS-M$^{++}$ (as in the quadratic Hencky model) or polyconvexity and global Legendre--Hadamard ellipticity (as in the Mooney--Rivlin model) and still lose equilibrium uniqueness under prescribed reference tractions. By contrast, $\D^2\gred \in \Sym^{++}(2)$ on $\Rp^2$ incorporates three structural ingredients simultaneously. First, eliminating the thickness stretch $\lambda_3 = (\lambda_1\lambda_2)^{-1} = (xy)^{-1}$ (with $(x,y)=(\lambda_1,\lambda_2)$) under $t_3^{\rm ps} = 0$ embeds the finite geometric thinning of the cross-section directly into $\gred$, so that $\D\gred = (t_1^{\rm ps}, t_2^{\rm ps})^T$ gives nominal tractions per unit reference area rather than Cauchy stresses per unit current area. Second, positive definiteness of $\D^2\gred$ controls the second variation of the dead-load potential $\int_{\Omega_0} W(F)\,\mathrm{d}X - \int_{\Gamma_t} \iprod{t_{\mathrm{dead}}, u}\,\mathrm{d}A$ under constant prescribed reference tractions $t_{\mathrm{dead}}$ on the loaded boundary $\Gamma_t$, where boundary displacement traces remain free to vary. Third, the condition acts globally across the two-dimensional stretch quadrant $\Rp^2$ instead of at an isolated material point: by \eqref{eq:planar_tension_monotonicity_pairing}--\eqref{eq:planar_tension_quadratic_form}, the condition couples both in-plane principal directions in tension ($x > 1$) to enforce $t_1^{\rm ps} > t_2^{\rm ps} > 0$ and gives positive incremental energy for every admissible nonzero in-plane displacement gradient. The same Hessian condition excludes uniaxial necking and equibiaxial asymmetry on the other two Treloar paths.

\paragraph[Tension--compression symmetry and non-convexity of $\gred$.]{Tension--compression symmetry and non-convexity of $\gred$.}
Global strict convexity of $\gred$ on $\Rp^2$ is also incompatible with tension--compression inversion symmetry $W(F) = W(F^{-1})$ for any objective isotropic incompressible strain energy on $\SL(3) \colonequals \{F \in \R^{3\times 3} \mid \det F = 1\}$, without requiring differentiability. Evaluating $W(F) = W(F^{-1})$ on $F = \diag\bigl(x,y,(xy)^{-1}\bigr)$ gives $\gred(x^{-1}, y^{-1}) = \gred(x,y)$. Combining this inversion invariance with three-dimensional permutation symmetry of $g(\lambda_1,\lambda_2,\lambda_3)$ on the triple $(s^{-1}, s^{-1}, s^2)$ yields, for every $s > 1$,
\begin{equation}
    \gred(s^{-1}, s^{-1}) = \gred(s^2, s^{-1}) = \gred(s^{-1}, s^2) = \gred(s, s)\,.
    \label{eq:tension_compression_triangle}
\end{equation}
For any $s > (1 + \sqrt{5})/2$, the equibiaxial stretch pair $(x,y) = (s,s) \in \Rp^2$ lies strictly inside the triangle $\triangle_s$ in the $(x,y)$ plane with vertices $(s^{-1},s^{-1})$, $(s^2,s^{-1})$, and $(s^{-1},s^2)$ as the strictly positive convex combination
\begin{equation}
    (s,s) = (1 - 2\vartheta)(s^{-1},s^{-1}) + \vartheta(s^2,s^{-1}) + \vartheta(s^{-1},s^2)\,,
    \qquad
    \vartheta = \frac{s + 1}{s^2 + s + 1} \in \Bigl(0,\frac{1}{2}\Bigr)\,.
    \label{eq:tension_compression_convex_combination}
\end{equation}
For instance, at $s = 2$, the stretch pair $(x,y) = (2,2)$ decomposes as $\tfrac{1}{7}(\tfrac{1}{2},\tfrac{1}{2}) + \tfrac{3}{7}(4,\tfrac{1}{2}) + \tfrac{3}{7}(\tfrac{1}{2},4)$. By \eqref{eq:tension_compression_triangle}, even non-strict convexity of $\gred$ on $\Rp^2$ would imply $\gred(q) \le \gred(s,s)$ throughout $\triangle_s$ with equality at the interior point $(s,s)$, forcing $\gred$ to degenerate to a trivial constant on $\triangle_s$ and hence across $\bigcup_{s > 2}\triangle_s = \Rp^2$; global strict convexity is therefore impossible. The same obstruction holds for any differentiable energy satisfying \textbf{uniaxial Cauchy-stress antisymmetry},
\begin{equation}
    \sigma_1^{\rm uni}(\lambda^{-1}) = -\sigma_1^{\rm uni}(\lambda) \qquad \forall\;\lambda > 0\,.
\end{equation}
Setting $h(\lambda) \colonequals \gred(\lambda, \lambda^{-1/2})$, the derivative $\tfrac{\mathrm{d}}{\mathrm{d}t} h(e^t) = \sigma_1^{\rm uni}(e^t)$ is odd in $t$, so $h(e^t)$ is even, and permutation symmetry yields $\gred(s,s) = h(s^{-2}) = h(s^2) = \gred(s^{-1}, s^{-1})$, triggering the identical triangle contradiction. In particular, no law satisfying uniaxial Cauchy-stress antisymmetry (such as the equal-parameter incompressible Mooney--Rivlin model, $c_1 = c_2 > 0$, or the incompressible quadratic Hencky model, $\mu_0 > 0$) can possess a globally strictly convex $\gred$. Uniaxial Biot-stress antisymmetry $\tBiot^{1,{\rm uni}}(\lambda_1^{-1}) = -\tBiot^{1,{\rm uni}}(\lambda_1)$ is fully compatible with global positive definiteness \eqref{eq:global_gred_pd} (which suffices for global strict convexity of $\gred$ on $\Rp^2$), as realized by the quartic single-term Ogden energy $g(\lambda_1,\lambda_2,\lambda_3)$ $= \tfrac{\mu_0}{8}(\lambda_1^4 + \lambda_2^4 + \lambda_3^4 - 3)$, which gives $\tBiot^{1,{\rm uni}}(\lambda_1) = \tfrac{\mu_0}{2}(\lambda_1^3 - \lambda_1^{-3})$ and $\D^2\gred \in \Sym^{++}(2)$ throughout $\Rp^2$.

\subsection{Reduced-energy convexity of Ogden and hyper-Hooke Carroll models}
\label{sec:whyConvexGred}

%
To see what constitutive structure decides whether an incompressible strain-energy function satisfies \eqref{eq:global_gred_pd} on $\Rp^2$, write an incompressible $N$-term Ogden energy \cite{ogden1972large} with positive shear-modulus contributions $\mu_n\.\alpha_n > 0$ ($n = 1,\dots,N$):
\begin{equation}
    W_{\rm Ogden}(\lambda_1,\lambda_2,\lambda_3)
    = \sum_{n=1}^{N} \frac{\mu_n}{\alpha_n}\bigl(\lambda_1^{\alpha_n} + \lambda_2^{\alpha_n} + \lambda_3^{\alpha_n} - 3\bigr)
    = \sum_{n=1}^{N} (\mu_n\.\alpha_n)\,\gred_{\alpha_n}(x,y)\,.
    \label{eq:ogden_sum}
\end{equation}
Here $(x,y) = (\lambda_1,\lambda_2)$ with $\lambda_3 = (\lambda_1\lambda_2)^{-1}$, $\gred_\alpha(x,y) \colonequals \alpha^{-2}\bigl(x^\alpha + y^\alpha + (xy)^{-\alpha} - 3\bigr)$ ($\alpha \neq 0$), and the Hessian of this reduced energy is given by
\begin{equation}
    \D^2\gred_\alpha(x,y)
    = \frac{1}{\alpha}\matr{(\alpha - 1)x^{\alpha - 2} + (\alpha + 1)x^{-\alpha - 2}y^{-\alpha} & \alpha\.(xy)^{-\alpha - 1}\\[1.2ex]
    \alpha\.(xy)^{-\alpha - 1} & (\alpha - 1)y^{\alpha - 2} + (\alpha + 1)x^{-\alpha}y^{-\alpha - 2}}.
    \label{eq:ogden_hessian}
\end{equation}
Eliminating $\lambda_3 = (\lambda_1\lambda_2)^{-1} = (xy)^{-1}$ places all biaxial coupling into the product $(xy)^{-\alpha}$. A single Ogden power is globally strictly convex on $\Rp^2$ if and only if $\alpha \ge 1$ (including the Varga model with $\alpha = 1$, the neo-Hookean model with $\alpha = 2$, and the quartic-stretch model with $\alpha = 4$), where $x^\alpha$ and $y^\alpha$ are convex and $\det\D^2\bigl[(xy)^{-\alpha}\bigr] = \alpha^2(2\alpha + 1)(xy)^{-2\alpha - 2} > 0$. Consequently, any positive-weight Ogden combination whose exponents all satisfy $\alpha_n \ge 1$ ($\mu_n > 0$) is structurally strictly convex on $\Rp^2$ and excludes tensile planar-tension wrinkling across all wavenumbers in both two-dimensional reductions. Multi-mode elastomer calibrations that introduce sub-linear ($0 < \alpha_n < 1$) or negative ($\alpha_n < 0$) exponents to fit biaxial stiffening no longer guarantee global convexity term by term, so convexity depends on the coefficients. Sub-linear positive exponents $0 < \alpha < 1$ carry concave uniaxial powers that drive $\omega_{\rm TK}^{(\alpha)}(s) \colonequals \gred_{\alpha,xx}(s,s) - \gred_{\alpha,xy}(s,s) = \alpha^{-1}\bigl[(\alpha - 1)s^{\alpha - 2} + s^{-2\alpha - 2}\bigr] < 0$ at moderate equibiaxial stretch (and cause uniaxial Consid\`ere softening, e.g.\ at $\lambda_1 = (2.5)^{4/3} \approx 3.393$ for $\alpha = 0.5$ in Fig.~\ref{fig:s3_necking}b). Negative exponents $\alpha = -\beta < 0$ turn $(xy)^{-\alpha}$ into the non-convex product $(xy)^\beta$. When $0 < \beta < 1$ ($-1 < \alpha < 0$), $\gred_{-\beta,yy}(x,1) = \beta^{-1}\bigl[\beta + 1 - (1 - \beta)x^\beta\bigr] \to -\infty$ along planar tension while positive Ogden powers contribute only a bounded constant to $\gred_{,yy}(x,1)$ as $x \to \infty$, so every positive-weight Ogden calibration containing an exponent in $(-1,0)$ and no exponent $\le -1$ loses convexity directly at finite stretch, as in the three-term silicone-rubber calibration $\alpha = (16.0, 3.95, -0.20)$, $\mu = (1.18 \times 10^{-6}, 0.0451, -2.23)\,\mathrm{MPa}$ \cite{bai2026carroll}. For the coefficients printed here, the two planar-tension roots of $\det\D^2\gred(x,1) = 0$ and $\gred_{,yy}(x,1) = 0$ both round to $9.6795$. When $\beta \ge 1$ ($\alpha \le -1$, including the Mooney--Rivlin $I_2$ branch $\alpha = -2$), $\det\D^2\bigl[(xy)^\beta\bigr] = -\beta^2(2\beta - 1)(xy)^{2\beta - 2} < 0$ and $\omega_{\rm TK}^{(-\beta)}(s) = \beta^{-1} s^{-\beta - 2}\bigl(\beta + 1 - s^{3\beta}\bigr)$ turns negative for $s > (\beta + 1)^{1/(3\beta)}$. Equibiaxial convexity therefore fails unconditionally whenever the largest positive exponent $\alpha_+ \colonequals \max_{\alpha_n > 0}\alpha_n$ and most negative exponent $-\beta_-$ ($\beta_- \colonequals \max_{\alpha_n < 0}(-\alpha_n) \ge 1$) satisfy $\alpha_+ < 2\beta_-$. Even when $\alpha_+ > 2\beta_-$, global convexity survives only on a parameter-sensitive margin via high-exponent cancellation: in Ogden's original 1972 three-term Treloar fit $\alpha = (1.3, 5.0, -2.0)$ with $(\mu_1, \mu_2, \mu_3) = (0.620, 0.00118, -0.00981)\,\mathrm{MPa}$ \cite{ogden1972large}, $\alpha_2 = 5.0 > 2\beta_- = 4.0$ numerically maintains $\min_{\Rp^2}\det\D^2\gred \approx 0.0454 > 0$ (with no planar-tension wrinkling roots) after an $85.6\%$ drop in $\omega_{\rm TK}(s)$ \eqref{eq:TK_eigenvalues} near $s \approx 2.56$, losing convexity under slight increases in $\abs{\mu_3}$.

In the Carroll-based hyper-Hooke formulation \cite{carroll2011strain,bai2026hyperhooke,bai2026carroll}, the reduced-energy convexity obstacle posed by negative Ogden powers is resolved directly through the square-root cofactor invariant $K_2(F) \colonequals \sqrt{I_2(F)} = \norm{\Cof F} = \sqrt{\lambda_1^2\lambda_2^2 + \lambda_2^2\lambda_3^2 + \lambda_3^2\lambda_1^2}$ on $\GLp(3)$. Under incompressible plane stress $F = \diag\bigl(x, y, (xy)^{-1}\bigr)$, $K_2(x,y) \colonequals \sqrt{I_2} = \sqrt{(xy)^2 + x^{-2} + y^{-2}}$ has Hessian satisfying the uniform lower bound $\D^2 K_2(x,y) \succeq -(xy/K_2)\id \succ -\id$ throughout $\Rp^2$. For material constants $A > 0$ and $B, C \ge 0$ (distinct from the left Cauchy--Green tensor $B = F F^T$ in Section~\ref{sec:planeStressBiot}), combining $C K_2$ with $A I_1$ ($\D^2 I_1(x,y) \succ 2\id$) and $B I_1^4$ in the reduced core $Q_{\rm red}(x,y) = A(I_1 - 3) + B(I_1^4 - 81) + C(K_2 - \sqrt{3})$ gives the uniform lower bound
\begin{equation}
    \D^2 Q_{\rm red}(x,y)
    \succeq \left(2A + 8B (I_1(x,y))^3 - C\,\frac{xy}{K_2(x,y)}\right)\id \succ 0
    \qquad \forall\;(x,y)\in\Rp^2
    \label{eq:hh_core_convexity_bound}
\end{equation}
under the simple structural inequality $C \le 2A + 216B$ (and in particular $C \le 2A$). Applying the exponential stiffening outer function $\gred(x,y) = \bigl(e^{k \. Q_{\rm red}(x,y)} - 1\bigr)/k$ ($k \ge 0$, or more generally any increasing convex outer profile $\Phi(Q_{\rm red})$ with $\Phi' > 0$ and $\Phi'' \ge 0$, such as the derivative-weighted hyper-Hooke Carroll variant in \cite{bai2026carroll}) preserves global positive definiteness on $\Rp^2$ directly via the chain rule,
\begin{equation}
    \D^2\gred(x,y)
    = e^{k \. Q_{\rm red}}\bigl(\D^2 Q_{\rm red} + k\,\D Q_{\rm red}\otimes \D Q_{\rm red}\bigr)
    \in \Sym^{++}(2)
    \qquad \forall\;(x,y)\in\Rp^2\,.
    \label{eq:hh_outer_convexity_chain}
\end{equation}
For example, the Treloar rubber calibration from \cite{bai2026carroll} plotted in Fig.~\ref{fig:s3_necking}b ($A = 0.15\,\mathrm{MPa}$, $B = 3.1 \times 10^{-7}\,\mathrm{MPa}$, $C = 0.095\,\mathrm{MPa}$, $k = 2.95 \times 10^{-4}\,\mathrm{MPa}^{-1}$, $\mu_0 = 0.3549\,\mathrm{MPa}$) satisfies $C/(2A) = 0.317 < 1$ and therefore obeys \eqref{eq:hh_core_convexity_bound}--\eqref{eq:hh_outer_convexity_chain} structurally throughout $\Rp^2$.

\FloatBarrier
\section{Analysis of the bifurcation in planar tension}
\label{sec:analyticalBifurcation}

We now turn from homogeneous reduced-energy convexity to the non-homogeneous dead-load planar-tension boundary-value problem on a prestressed rectangular strip. Consider strips of the same material, reference width $a_1$ along $X_1$ and thickness $a_3$, with different loaded-edge lengths $a_2$ along $X_2$. Each strip is pulled across its width by a uniform nominal dead traction on $X_1 = a_1$, with a roller support on $X_1 = 0$, lateral guides on $X_2 \in \{0, a_2\}$, and traction-free thickness faces. How does increasing $a_2$ affect the stretch at which a single half-wave spanning the loaded edge becomes neutral? Does the first instability of the strip follow the same trend when all modes are admitted? The end guides allow $m$ half-waves of length $a_2/m$ along the loaded edge, with $k_2 = m\pi/a_2$ and $m = 1, 2, \dots$. The product $k_2 a_1$ measures the influence of the opposite support, while $k_2 a_3$ determines the relevant thickness scale.

In Section~\ref{sec:planeStrainStreamFunction} we use Ogden's spatial stream function to study plane-strain increments ($u_3 = 0$) in a thick block for $k_2 a_3 \gg 1$. In Section~\ref{sec:thinSheetDispersion} we work in reference coordinates and impose the incremental plane-stress condition $\delta (S_1)_{33} = 0$ for a thin sheet with $k_2 a_3 \ll 1$. A wave can be long compared with the thickness and short compared with the width when $a_3 \ll k_2^{-1} \ll a_1$. In the membrane model, the long-wave limit $k_2 a_1 \to 0^+$ recovers the condition $\det\D^2\gred(x,1) = 0$ for homogeneous bifurcation at $s_\ast \approx 2.22512$ in the equal-coefficient Mooney--Rivlin example. \textsl{The short-wave limit $k_2 a_1 \to \infty$ gives the half-space criterion and shows how shear softening can lead to in-plane wrinkling of the loaded edge while both principal in-plane stresses remain tensile.} A wrinkled mode with loaded-edge wavenumber $k_2$ exists at prestretch $x$ when $\Delta(x, k_2 a_1) = 0$; here $\Delta$ is the determinant of the linear system given by the incremental boundary conditions, derived below in \eqref{eq:thickStripDispersion} for plane strain and \eqref{eq:thinStripDispersion} for plane stress. We call such a stretch neutral: the linearized dead-load problem then admits a non-rigid wrinkled mode. If this is the only such mode modulo rigid motions and its eigenvalue crosses zero transversally with load, the Crandall--Rabinowitz theorem \cite{CrandallRabinowitz1971} gives a locally unique branch of wrinkled equilibria, provided the problem is smooth with self-adjoint Fredholm linearization. Higher-order terms determine whether the branch turns first toward higher loads (supercritical) or lower loads (subcritical). The Mooney--Rivlin branches computed in Section~\ref{sec:mrVerification} are weakly subcritical and fold before stiffening (Fig.~\ref{fig:s5_2}b).

\subsection{Plane-strain stream-function formulation and thick-block wrinkling}
\label{sec:planeStrainStreamFunction}

Consider a laterally unconstrained sheet $\Omega_0=[0,a_1]\times[0,a_2]\times[-a_3/2,a_3/2]$. Its thickness faces are traction-free. The sliding symmetry planes impose $u_1=0$ on $X_1=0$ and $u_2=0$ on $X_2=0$, both with zero shear traction. We fix $u_3(0,0,0)=0$. The faces $X_1=a_1$ and $X_2=a_2$ carry uniform nominal tractions $t_1^{\rm ps}(s,1)e_1$ and $t_2^{\rm ps}(s,1)e_2$, respectively. For this boundary-value problem, homogeneous-to-homogeneous biaxial bifurcations are governed by $\det\D^2\gred(x,y) = 0$ (analogous to the plane-strain homogeneous biaxial bifurcations with fixed $\lambda_3$ analyzed in \cite{ogden1985biaxial}, and to classical singularity-theoretic and variational analyses of dead-load homogeneous bifurcations in symmetric sheets and three-dimensional bodies \cite{ball1983bifurcation,ogden1987stability,tarantino2006asymmetric,Steigmann_TK}). Along the planar-tension path $y = 1$ of the incompressible Mooney--Rivlin model with $c_1 = c_2 = 1\,\mathrm{MPa}$, Section~\ref{sec:convexity_plots} showed that $\det\D^2\gred(x,1)$ vanishes at $s_\ast \approx 2.22512$ with zero-eigenvector $v_\ast = (1, -\kappa_\ast)^T$ ($\kappa_\ast \approx 0.48464$, \eqref{eq:MooneyPureShearCritical}--\eqref{eq:MooneyPureShearMode}), for which the homogeneous incremental displacement $\delta u(X) = \zeta_0\bigl(X_1, -\kappa_\ast X_2, (\kappa_\ast/s_\ast - s_\ast^{-2})X_3\bigr)^T$ ($\zeta_0 \in \R$) satisfies $\delta S_1 = 0$ and every boundary condition identically at all aspect ratios, producing a homogeneous secondary branch $y_{\rm sec}(s) < 1$. On a planar-tension strip whose transverse ends $X_2 \in \{0, a_2\}$ are held at zero transverse displacement ($u_2 = 0$), that homogeneous secondary branch is kinematically inadmissible because the end-to-end mean transverse stretch remains fixed at unity.

The guides still allow the normal displacement to vary along the loaded edge. We therefore examine whether the edge can wrinkle while the applied nominal traction remains fixed. In Biot's classical compression problem \cite{Biot1963,Biot1965Book}, the surface is traction-free. In the present planar-tension problem, the edge carries a non-zero nominal traction. In both cases, the incremental nominal traction vanishes. We apply the incremental theory of \citet{OgdenBook} and \citet{dowaikh1990surface} to this dead-load planar-tension problem.

We restrict attention to plane-strain increments ($u_3 = 0$) superimposed on the current homogeneous base state, with incremental displacement $u(x_1, x_2) = (u_1(x_1, x_2), u_2(x_1, x_2), 0)$ in the current configuration \cite[p.~415]{OgdenBook}. The spatial axes $x_1$ and $x_2$ lie along the principal directions associated with stretches $x$ and $y$.
Following Ogden~\cite{OgdenBook}, overdots denote static linearized increments rather than time or spatial derivatives. The incremental deformation gradient relative to the current configuration is given by the spatial gradient:
\begin{equation} \label{eq:spatialGradU}
	\dot{F}_0 = \nabla_x u \implies \left(\dot{F}_0\right)_{ij} = \cfrac{\partial u_i}{\partial x_j} \,.
\end{equation}

Linearizing the incompressibility constraint $\det(\id + \dot{F}_0) = 1$ about the current configuration gives
\begin{equation} \label{trace}
	\textnormal{tr} (\dot{F}_0) = 0 \iff \cfrac{\partial u_1}{\partial x_1} + \cfrac{\partial u_2}{\partial x_2} = 0  \iff  \cfrac{\partial u_1}{\partial x_1} = - \cfrac{\partial u_2}{\partial x_2} \,.
\end{equation}

The foregoing constraint is satisfied \textit{a priori} for a scalar stream function $\psi\left(x_1, x_2\right)$ defined such that (e.g., \citet[p.~161]{Biot1965Book}):
\begin{equation} \label{stream_function_components}
	u_1 = \cfrac{\partial{\psi}}{\partial x_2} \,, \qquad u_2 = - \cfrac{\partial{\psi}}{\partial{x_1}} \,.
\end{equation}
We shall make use of this stream function $\psi$ below, in \eqref{higher_order_partial_derivatives}, to express the higher-order partial derivatives of $u_1$ and $u_2$ and construct an explicit periodic solution for the governing incremental equilibrium equation.

About a homogeneous incompressible base deformation gradient $F_0$ ($\det F_0 = 1$), the stress increment is expressed in terms of Ogden's updated \emph{incremental} nominal stress tensor $\dot{\mathbf{S}}_0 = F_0\,\delta\mathbf{S}$, where $\mathbf{S} = S_1^T = J F^{-1}\sigma$ carries the reference surface normal in its first index and the traction direction in its second index (\citet[pp.~153, 343]{OgdenBook}). Along principal-axis deformations $F_0 = \diag(x,y,z)$ with $t_3^{\rm ps} = 0$, the diagonal nominal stress components coincide with the plane-stress Biot stresses, $(S_1)_{11} = t_1^{\rm ps}$ and $(S_1)_{22} = t_2^{\rm ps}$. Because $\dot{F}_0 = \nabla_x u$ in \eqref{eq:spatialGradU} uses the standard right spatial gradient $(\dot{F}_0)_{ij} = \partial u_i/\partial x_j$, which is the transpose of Ogden's left gradient $\Gamma_{ij} = \partial u_j/\partial x_i$ (\cite[Chapter~6, Sections~6.1.1--6.1.2 and~6.2.1]{OgdenBook}; see also \cite[Section~1.4]{ogden2001elements}), pushing forward $\delta S_{kj} = \delta(\partial W/\partial F_{jk} - p J F^{-1}_{kj})$ at $J = 1$ with $\delta J = 0$ gives the incremental nominal stress:
\begin{align}
    &\text{tensor form}       & \dot{\mathbf{S}}_0 & = \mathcal{A}_0[\dot{F}_0] + p \thinspace \dot{F}_0 - \dot{p} \. \id \,,\label{incremental_nominal_stress}\\[3pt]
    &\text{component form}\quad & \dot{S}_{0ij} & = \mathcal{A}_{0ijkl} \. \cfrac{\partial u_l}{\partial x_k} + p \cfrac{\partial u_i}{\partial x_j} - \dot{p}\,\delta_{ij} \,,\label{incremental_nominal_stress_components}
\end{align}
where $p = p^{\rm ps} = \lambda_3\,\partial g/\partial\lambda_3$ from \eqref{eq:appPressurePlaneStress} is the ground-state hydrostatic pressure determined by $t_3^{\rm ps} = 0$, $\dot{p}$ is the incremental hydrostatic pressure, and $\delta_{ij}$ is the Kronecker delta. As an independent objectivity check, an infinitesimal in-plane rigid rotation $\matrs{u_1 \\ u_2} = \matrs{0 & -\vartheta_0 \\ \vartheta_0 & 0}\matrs{x_1 \\ x_2}$ with $\dot{p} = 0$ requires $\dot{S}_{012} = \sigma_1\.\vartheta_0$. Because the elastic term gives $(\mathcal{A}_{01212} - \mathcal{A}_{01221})\.\vartheta_0 = (\sigma_1 + p)\.\vartheta_0$, the $+p\,\partial u_i/\partial x_j$ term contributes $-p\.\vartheta_0$ and restores the exact objective value $\sigma_1\.\vartheta_0$, whereas replacing it by $+p\,\partial u_j/\partial x_i$ would introduce a spurious $2p\.\vartheta_0$ error.

For $u_3 = 0$, the spatial instantaneous moduli $\mathcal{A}_{0ijkl} \colonequals (F_0)_{im}(F_0)_{kn}\allowbreak\,\partial^2 W/(\partial F_{jm}\partial F_{ln})\big|_{F_0}$ (with summation over repeated indices) are evaluated on the principal-axis base state $(\lambda_1,\lambda_2,\lambda_3) = (x,y,z)$ ($z = (xy)^{-1}$) from the three-dimensional spectral energy $g(\lambda_1,\lambda_2,\lambda_3)$ at fixed $\lambda_3 = z$ (\citet[pp.~343--345]{OgdenBook}):
\begin{equation} \label{A_ijk_moduli_general_representation_1}
	\mathcal{A}_{0iiii} = \lambda_i^2 \. \cfrac{\partial^2 g}{\partial \lambda_i^2} \,, \qquad
	\mathcal{A}_{0ijij} = \cfrac{\lambda_i g_{,\lambda_i} - \lambda_j g_{,\lambda_j}}{\lambda_i^2 - \lambda_j^2} \. \lambda_i^2 \qquad (\text{for\ } i \ne j) \,,
\end{equation}
and
\begin{equation} \label{A_ijk_moduli_general_representation_3}
	\mathcal{A}_{0iijj} = \mathcal{A}_{0jjii} = \lambda_i \. \lambda_j \. \cfrac{\partial^2 g}{\partial \lambda_i \. \partial \lambda_j} \,, \qquad
	\mathcal{A}_{0ijji} = \mathcal{A}_{0jiji} - \lambda_j \. g_{,\lambda_j} = \cfrac{\lambda_j g_{,\lambda_i} - \lambda_i g_{,\lambda_j}}{\lambda_i^2 - \lambda_j^2} \. \lambda_i \. \lambda_j \qquad (\text{for\ } i \ne j) \,.
\end{equation}
Whenever $\lambda_i = \lambda_j$ ($i \neq j$), the difference quotients in \eqref{A_ijk_moduli_general_representation_1} and \eqref{A_ijk_moduli_general_representation_3} (and in \eqref{A_ijk_moduli_2} and \eqref{eq:refShearModuli} below) are understood as their continuous limits $\mathcal{A}_{0ijij} = \tfrac{1}{2}\bigl[\lambda_i g_{,\lambda_i} + \lambda_i^2(g_{,\lambda_i\lambda_i} - g_{,\lambda_i\lambda_j})\bigr]$ and $\mathcal{A}_{0ijji} = \mathcal{A}_{0ijij} - \lambda_i g_{,\lambda_i}$.
For the in-plane components ($i,j \in \{1,2\}$) at $(\lambda_1,\lambda_2,\lambda_3) = (x,y,z)$, equations \eqref{A_ijk_moduli_general_representation_1}--\eqref{A_ijk_moduli_general_representation_3} yield
\begin{equation} \label{A_ijk_moduli_1}
	\mathcal{A}_{01111} = x^2 \. \cfrac{\partial^2 g}{\partial \lambda_1^2} \,, \qquad
	\mathcal{A}_{02222} = y^2 \. \cfrac{\partial^2 g}{\partial \lambda_2^2} \,, \qquad
	\mathcal{A}_{01122} = \mathcal{A}_{02211} = x \. y \. \cfrac{\partial^2 g}{\partial \lambda_1 \. \partial \lambda_2} \,,
\end{equation}
and
\begin{equation} \label{A_ijk_moduli_2}
	\begin{aligned}
	& \mathcal{A}_{01212} = \cfrac{x g_{,\lambda_1} - y g_{,\lambda_2}}{x^2 - y^2} \. x^2 \,, \qquad \mathcal{A}_{02121} = \cfrac{x g_{,\lambda_1} - y g_{,\lambda_2}}{x^2 - y^2} \. y^2 \,, \\[1.5ex]
	& \mathcal{A}_{01221} = \mathcal{A}_{02121} - y \. g_{,\lambda_2} = \cfrac{y g_{,\lambda_1} - x g_{,\lambda_2}}{x^2 - y^2} \. x \. y \,, \qquad \mathcal{A}_{02112} = \mathcal{A}_{01212} - x \. g_{,\lambda_1} = \mathcal{A}_{01221} \,.
	\end{aligned}
\end{equation}
Replacing $g(\cdot,\cdot,z)$ in \eqref{A_ijk_moduli_1}--\eqref{A_ijk_moduli_2} by the reduced energy $\gred(x,y) = g(x,y,(xy)^{-1})$ leaves $\mathcal{A}_{01212}$ and $\mathcal{A}_{02121}$ unchanged while shifting $\mathcal{A}_{01221}$ to $\mathcal{A}_{01221} + p^{\rm ps}$. Under the simultaneous pressure gauge shift $(p,\dot{p}) \mapsto \bigl(0,\dot{p} - (xz\,g_{,\lambda_1\lambda_3} - yz\,g_{,\lambda_2\lambda_3})\,\partial u_1/\partial x_1\bigr)$, both the bulk incremental equation and the boundary tractions below remain strictly invariant.

Substituting \eqref{A_ijk_moduli_1}--\eqref{A_ijk_moduli_2} into \eqref{incremental_nominal_stress_components} expands the four in-plane incremental nominal stress components as
\begin{equation} \label{equilibrium_equations_components}
	\begin{aligned}
	& \dot{S}_{011} = \left(\mathcal{A}_{01111} + p \right) \cfrac{\partial u_1}{\partial x_1} + \mathcal{A}_{01122} \cfrac{\partial u_2}{\partial x_2} - \dot{p} \,, \\[1.5ex]
	& \dot{S}_{012} = \left(\mathcal{A}_{01221} + p \right) \cfrac{\partial u_1}{\partial x_2} + \mathcal{A}_{01212} \cfrac{\partial u_2}{\partial x_1} \,, \\[1.5ex]
	& \dot{S}_{021} = \mathcal{A}_{02121} \cfrac{\partial u_1}{\partial x_2} + \left(\mathcal{A}_{02112} + p \right) \cfrac{\partial u_2}{\partial x_1} \,, \\[1.5ex]
	& \dot{S}_{022} = \mathcal{A}_{02211} \cfrac{\partial u_1}{\partial x_1} + \left(\mathcal{A}_{02222} + p \right) \cfrac{\partial u_2}{\partial x_2} - \dot{p} \,.
	\end{aligned}
\end{equation}
In the absence of body forces, linearizing the reference equilibrium equation $\partial S_{kj}/\partial X_k = 0$ about the homogeneous base state $F_0$ ($\det F_0 = 1$) and applying the chain rule $\partial/\partial x_i = (F_0^{-1})_{mi}\,\partial/\partial X_m$ to $\dot{S}_{0ij} = (F_0)_{ik}\,\delta S_{kj}$ gives $\partial\dot{S}_{0ij}/\partial x_i = (F_0^{-1})_{mi}(F_0)_{ik}\,\partial(\delta S_{kj})/\partial X_m = \partial(\delta S_{kj})/\partial X_k = \partial\bigl(\delta (S_1)_{jk}\bigr)/\partial X_k = 0$, yielding the first-index spatial equilibrium equations (\citet[p.~351, eq.~(6.2.15)]{OgdenBook}):
\begin{equation} \label{equilibrium_equations}
	\cfrac{\partial \dot{S}_{0ij}}{\partial x_i} = 0 \quad \Longleftrightarrow \quad \cfrac{\partial \dot{S}_{011}}{\partial x_1} + \cfrac{\partial \dot{S}_{021}}{\partial x_2} = 0 \,\mathpunct{,} \qquad\quad \cfrac{\partial \dot{S}_{012}}{\partial x_1} + \cfrac{\partial \dot{S}_{022}}{\partial x_2} = 0 \,.
\end{equation}
Inserting \eqref{equilibrium_equations_components} into \eqref{equilibrium_equations} produces
\begin{equation} \label{partial_differential_equations_of_equilibrium_expressions}
	\begin{cases}
	\left(\mathcal{A}_{01111} + p \right) \cfrac{\partial^2 u_1}{\partial x_1^2} + \mathcal{A}_{02121} \cfrac{\partial^2 u_1}{\partial x_2^2} + \left(\mathcal{A}_{01122} + \mathcal{A}_{02112} + p \right) \cfrac{\partial^2 u_2}{\partial x_1 \. \partial x_2} - \cfrac{\partial \dot{p}}{\partial x_1} = 0\,, \\[2.5ex]
	\mathcal{A}_{01212} \cfrac{\partial^2 u_2}{\partial x_1^2} + \left(\mathcal{A}_{02222} + p \right) \cfrac{\partial^2 u_2}{\partial x_2^2} + \left(\mathcal{A}_{02211} + \mathcal{A}_{01221} + p \right) \cfrac{\partial^2 u_1}{\partial x_1 \. \partial x_2} - \cfrac{\partial \dot{p}}{\partial x_2} = 0 \,.
	\end{cases}
\end{equation}

The higher-order partial derivatives of $u_1$ and $u_2$ in Eq.~\eqref{partial_differential_equations_of_equilibrium_expressions} may be rewritten in terms of the scalar function $\psi$ via \eqref{stream_function_components} as:
\begin{equation} \label{higher_order_partial_derivatives}
	\begin{aligned}
	\cfrac{\partial^2{u_1}}{\partial{x_1^2}} &= \cfrac{\partial^3{\psi}}{\partial{x_1^2} \. \partial{x_2}} \,\mathpunct{,} &\qquad\quad
	\cfrac{\partial^2{u_1}}{\partial{x_2^2}} &= \cfrac{\partial^3{\psi}}{\partial{x_2^3}} \,\mathpunct{,} &\qquad\quad
	\cfrac{\partial^2{u_2}}{\partial{x_1} \. \partial{x_2}} &= - \cfrac{\partial^3{\psi}}{\partial{x_1^2} \. \partial{x_2}} \,, \\[1.5ex]
	\cfrac{\partial^2{u_2}}{\partial{x_1^2}} &= - \cfrac{\partial^3{\psi}}{\partial{x_1^3}} \,\mathpunct{,} &\qquad\quad
	\cfrac{\partial^2{u_2}}{\partial{x_2^2}} &= - \cfrac{\partial^3{\psi}}{\partial{x_1} \. \partial{x_2^2}} \,\mathpunct{,} &\qquad\quad
	\cfrac{\partial^2{u_1}}{\partial{x_1} \. \partial{x_2}} &= \cfrac{\partial^3{\psi}}{\partial{x_1} \. \partial{x_2^2}} \,.
	\end{aligned}
\end{equation}

Substituting \eqref{higher_order_partial_derivatives} into \eqref{partial_differential_equations_of_equilibrium_expressions}, the ground-state pressure $p$ cancels identically and isolating the incremental pressure gradients yields
\begin{equation} \label{isolating_the_pressure_gradients}
	\begin{cases}
	\cfrac{\partial \dot{p}}{\partial x_1} = \left(\mathcal{A}_{01111} - \mathcal{A}_{01122} - \mathcal{A}_{02112}\right) \cfrac{\partial^3 \psi}{\partial x_1^2 \. \partial x_2} + \mathcal{A}_{02121} \cfrac{\partial^3 \psi}{\partial x_2^3} \,, \\[2.5ex]
	\cfrac{\partial \dot{p}}{\partial x_2} = - \mathcal{A}_{01212} \cfrac{\partial^3 \psi}{\partial x_1^3} + \left(\mathcal{A}_{01221} + \mathcal{A}_{02211} - \mathcal{A}_{02222}\right) \cfrac{\partial^3 \psi}{\partial x_1 \. \partial x_2^2} \,.
	\end{cases}
\end{equation}
The 2D-\textit{curl} of the pressure gradient field $\left(\frac{\partial \dot{p}}{\partial x_1}, \frac{\partial \dot{p}}{\partial x_2}\right)$ reads:
\begin{equation} \label{curl_pressure_gradient}
	\cfrac{\partial }{\partial x_1} \left(\cfrac{\partial \dot{p}}{\partial x_2}\right) - \cfrac{\partial }{\partial x_2}\left(\cfrac{\partial \dot{p}}{\partial x_1}\right) = \cfrac{\partial^2 \dot{p}}{\partial x_1 \. \partial x_2} - \cfrac{\partial^2 \dot{p}}{\partial x_2 \. \partial x_1} = 0 \,,
\end{equation}
where the order of differentiation does not matter for smooth fields, so these two mixed partial derivatives are identical.
Cross-differentiating \eqref{isolating_the_pressure_gradients} via \eqref{curl_pressure_gradient} gives the fourth-order bulk incremental equilibrium equation (\citet[p.~44, eqs.~(5.9)--(5.10)]{ogden2001elements}; cf.\ \citet[Section~6.2.7]{OgdenBook}):
\begin{equation} \label{the_original_governing_incremental_equilibrium_equation}
	\mathcal{A}_{01212} \cfrac{\partial^4 \psi}{\partial x_1^4} + \left(\mathcal{A}_{01111} + \mathcal{A}_{02222} - \mathcal{A}_{01122} - \mathcal{A}_{02211} - \mathcal{A}_{01221} - \mathcal{A}_{02112} \right) \cfrac{\partial^4 \psi}{\partial x_1^2 \. \partial x_2^2} + \mathcal{A}_{02121} \cfrac{\partial^4 \psi}{\partial x_2^4} = 0 \,,
\end{equation}%
which may be written in compact form as
\begin{equation} \label{the_governing_incremental_equilibrium_equation}
	\alpha \. \cfrac{\partial^4 \psi}{\partial x_1^4} + 2 \beta \. \cfrac{\partial^4 \psi}{\partial x_1^2 \. \partial x_2^2} + \gamma \. \cfrac{\partial^4 \psi}{\partial x_2^4} = 0 \,,
\end{equation}
where, using the symmetries $\mathcal{A}_{01122} = \mathcal{A}_{02211}$ and $\mathcal{A}_{01221} = \mathcal{A}_{02112}$,
\begin{equation} \label{alpha_gamma_beta}
	\alpha = \mathcal{A}_{01212} \,, \qquad \gamma = \mathcal{A}_{02121} \,, \qquad 2\beta = \mathcal{A}_{01111} + \mathcal{A}_{02222} - 2 \mathcal{A}_{01122} - 2 \mathcal{A}_{01221} \,.
\end{equation}

To express $(\alpha, 2\beta, \gamma)$ and the boundary coupling modulus $\mathcal{A}_{01221} + p^{\rm ps}$ directly in terms of the reduced energy $\gred(x,y)$, we define the in-plane shear components of the reference elasticity tensor $\mathcal{A}_{ijkl} = \partial (S_1)_{ij}/\partial F_{kl}$ (evaluated at fixed base pressure $p = p^{\rm ps}$) as
\begin{equation}
	\mathcal{A}_{1212} = \cfrac{x\,t_1^{\rm ps} - y\,t_2^{\rm ps}}{x^2 - y^2} = \cfrac{x\,\gred_{,x} - y\,\gred_{,y}}{x^2 - y^2} \,, \qquad
	\mathcal{A}_{1221} = \cfrac{y\,t_1^{\rm ps} - x\,t_2^{\rm ps}}{x^2 - y^2} = \cfrac{y\,\gred_{,x} - x\,\gred_{,y}}{x^2 - y^2} \,,
	\label{eq:refShearModuli}
\end{equation}
whose rotational (antisymmetric) and symmetric-shear combinations are
\begin{equation}
	\mathcal{A}_{1212} - \mathcal{A}_{1221} = \cfrac{t_1^{\rm ps} + t_2^{\rm ps}}{x + y} \,\mathpunct{,} \qquad\quad
	\mathcal{A}_{1212} + \mathcal{A}_{1221} = \cfrac{t_1^{\rm ps} - t_2^{\rm ps}}{x - y} \,.
	\label{eq:refShearEigenvalues}
\end{equation}
Direct substitution of \eqref{A_ijk_moduli_1}--\eqref{A_ijk_moduli_2} and $t_i^{\rm ps} = \gred_{,i} = g_{,\lambda_i} - p^{\rm ps}/\lambda_i$ yields, for every isotropic incompressible strain energy, the exact identities expressed solely in terms of $\gred$:
\begin{equation}
	\begin{aligned}
	\alpha &= x^2\mathcal{A}_{1212} = x^2\,\cfrac{x\,\gred_{,x} - y\,\gred_{,y}}{x^2 - y^2} \,, \qquad
	\gamma = y^2\mathcal{A}_{1212} = y^2\,\cfrac{x\,\gred_{,x} - y\,\gred_{,y}}{x^2 - y^2} \,, \\[0.8ex]
	\mathcal{A}_{01221} + p^{\rm ps} &= xy\,\mathcal{A}_{1221} = xy\,\cfrac{y\,\gred_{,x} - x\,\gred_{,y}}{x^2 - y^2} \,, \\[0.8ex]
	2\beta &= x^2\gred_{,xx} + y^2\gred_{,yy} - 2xy\,\gred_{,xy} - 2xy\,\mathcal{A}_{1221}
	= x^2\gred_{,xx} + y^2\gred_{,yy} - 2xy\,\gred_{,xy} - 2xy\,\cfrac{y\,\gred_{,x} - x\,\gred_{,y}}{x^2 - y^2} \,,
	\end{aligned}
	\label{eq:spatialToRefDict}
\end{equation}
with continuous equal-stretch limit $\alpha = \gamma = \beta = \tfrac{1}{2}\bigl[s^2(\gred_{,xx} - \gred_{,xy}) + s\,\gred_{,x}\bigr]$ as $y \to x = s$.

We now solve the fourth-order bulk equation \eqref{the_governing_incremental_equilibrium_equation} directly under the boundary conditions of planar tension (pure shear) along $y = 1$, $z = x^{-1}$, where $x_2 = X_2 \in [0, a_2]$ and $x_1 = x X_1$. Separating variables in the form
\begin{equation} \label{wrinkle_solution}
	\psi(x_1, x_2) = \widehat{\psi}(x_1) \sin(k_2 x_2) \,, \qquad k_2 = \cfrac{m\pi}{a_2} > 0 \quad \bigl(m \in \{1, 2, \dots\}\bigr) \,,
\end{equation}
with axial wavenumber $k_2$ and integer half-wave number $m$, yields $u_1(x_1, x_2) =$ $k_2\,\widehat{\psi}(x_1)\cos(k_2 x_2)$ and $u_2(x_1, x_2) =$ $-\widehat{\psi}'(x_1)\sin(k_2 x_2)$. At the transversely constrained sliding ends $x_2 \in \{0, a_2\}$, $\sin(m\pi x_2/a_2) = 0$ satisfies both zero transverse displacement $u_2 = 0$ and zero tangential shear increment $\dot{S}_{021} = 0$ identically, while the loaded-edge normal profile varies as $\cos(k_2 x_2)$. Inserting $\widehat{\psi}(x_1) \propto e^{\omega x_1}$ (with spatial decay exponent $\omega$) into \eqref{the_governing_incremental_equilibrium_equation} produces the characteristic polynomial
(\citet{Biot1963}):
\begin{equation} \label{characteristic_polynomial_omega_k}
	\alpha\left(\cfrac{\omega}{k_2}\right)^4 - 2 \beta\left(\cfrac{\omega}{k_2}\right)^2 + \gamma = 0 \,,
\end{equation}
with quadratic discriminant (\citet{Biot1963}):
\begin{equation} \label{discriminant}
	\mathcal{D} = (2\beta)^2 - 4 \. \alpha \. \gamma \,.
\end{equation}
For plane strain in an incompressible solid, strong ellipticity requires $\iprod{\mathcal{A}_0.(N \otimes a),\, N \otimes a} > 0$ (in components, $\mathcal{A}_{0ijkl}\,N_i a_j N_k a_l > 0$) for all non-zero orthogonal in-plane vectors $a, N \in \R^2$ ($\iprod{a, N} = 0$). Writing $a = \rho(-N_2, N_1)^T$ reduces this contraction to $\rho^2(\alpha N_1^4 + 2\beta N_1^2 N_2^2 + \gamma N_2^4) > 0$, which is equivalent to the three inequalities $\alpha > 0$, $\gamma > 0$, and $\beta + \sqrt{\alpha\gamma} > 0$ (\citet[Section~6.2.7]{OgdenBook}). Under these plane-strain strong-ellipticity conditions, equation \eqref{characteristic_polynomial_omega_k} in the dimensionless decay ratio $r = \omega/k_2$ admits two roots $r_1, r_2$ with $\real r_1 > 0$, $\real r_2 > 0$ satisfying $r_1^2 + r_2^2 = 2\beta/\alpha$ and $r_1 r_2 = \sqrt{\gamma/\alpha} > 0$. For the incompressible Mooney--Rivlin model with $c_1 > 0$ and $c_2 \ge 0$, equation \eqref{eq:spatialToRefDict} yields $2\beta = \alpha + \gamma$ and $\mathcal{D} = (\alpha - \gamma)^2 = (x^2 - y^2)^2 \mathcal{A}_{1212}^2 > 0$ for all $x > 1$ ($y = 1$), giving the two distinct real decay ratios $r_1 = 1$ and $r_2 = 1/x$.

With $x_1$ normal to the surface, the bulk equation \eqref{the_governing_incremental_equilibrium_equation} gives decay ratios $1$ and $1/x$ in Mooney--Rivlin tension, and $1$ and $\lambda^2$ in Biot's plane-strain compression of an incompressible neo-Hookean half-space at tangential stretch $\lambda<1$ \cite{Biot1963}. At both thresholds $\mathcal D=(\alpha-\gamma)^2>0$ and the incremental traction determinant vanishes, on the dead-loaded edge in \eqref{eq:thickHalfSpaceSystem} and on the traction-free surface in Biot's problem.

By contrast, degenerate roots $r_1 = r_2$ ($\mathcal{D} = 0$) can occur on $x > 1$ for other isotropic energies. For the classical Varga strain energy $g(\lambda_1,\lambda_2,\lambda_3) = 2\mu_0(\lambda_1 + \lambda_2 + \lambda_3 - 3)$, direct evaluation gives $\alpha = 2\mu_0 x^2/(x + y)$, $\gamma = 2\mu_0 y^2/(x + y)$, and $2\beta = 4\mu_0 xy/(x + y) = 2\sqrt{\alpha\gamma}$, so $\mathcal{D} \equiv 0$ throughout $\Rp^2$. The boundary-value solution below therefore treats both distinct and equal roots.

Integrating the second equation of \eqref{isolating_the_pressure_gradients} with respect to $x_2$ recovers the incremental pressure field
\begin{equation}
	\dot{p}(x_1, x_2) = \cfrac{1}{k_2}\Bigl[\alpha\,\widehat{\psi}'''(x_1) - k_2^2\bigl(\mathcal{A}_{02222} - \mathcal{A}_{01122} - \mathcal{A}_{01221}\bigr)\widehat{\psi}'(x_1)\Bigr]\cos(k_2 x_2)\,,
\end{equation}
which satisfies the first equation of \eqref{isolating_the_pressure_gradients} identically by virtue of $\alpha\,\widehat{\psi}'''' - 2\beta\,k_2^2\,\widehat{\psi}'' + \gamma\,k_2^4\,\widehat{\psi} = 0$. Substituting $\psi$ and $\dot{p}$ into \eqref{equilibrium_equations_components} yields the incremental dead-load traction components on any line $x_1 = \mathrm{const}$:
\begin{equation}
	\begin{aligned}
	\dot{S}_{011}(x_1, x_2) &= \cfrac{1}{k_2}\Bigl[-\alpha\,\widehat{\psi}'''(x_1) + k_2^2\bigl(2\beta + \mathcal{A}_{01221} + p\bigr)\widehat{\psi}'(x_1)\Bigr]\cos(k_2 x_2) \,, \\[1.5ex]
	\dot{S}_{012}(x_1, x_2) &= -\Bigl[\alpha\,\widehat{\psi}''(x_1) + k_2^2\bigl(\mathcal{A}_{01221} + p\bigr)\widehat{\psi}(x_1)\Bigr]\sin(k_2 x_2) \,.
	\end{aligned}
	\label{eq:thickBoundaryOperators}
\end{equation}

\begin{figure}[htbp]
\centering
\includegraphics[width=\linewidth]{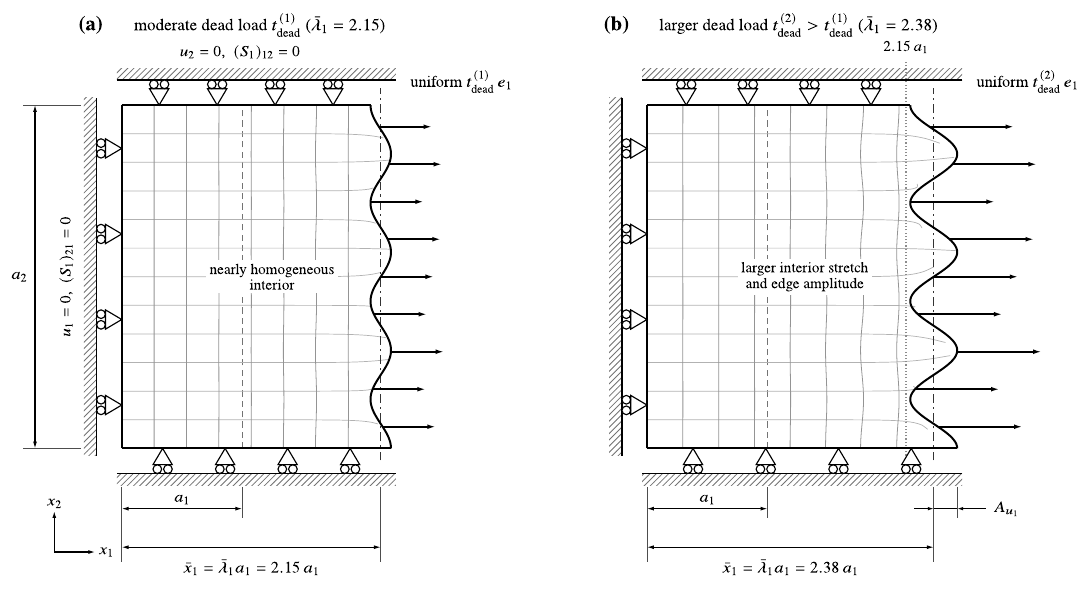}
\caption{Structural-mechanics schematic of the in-plane wrinkle profile along the dead-loaded edge of a rectangular strip of reference width $a_1$ and length $a_2$ under planar tension (pure shear) deformation, plotted on a common spatial scale $x_1/a_1$ across two uniform dead loads. The back face $X_1 = 0$ rests on standard roller supports ($u_1 = 0$, $(S_1)_{21} = 0$), the transverse ends $X_2 \in \{0, a_2\}$ rest on horizontal guided-roller supports ($u_2 = 0$, $(S_1)_{12} = 0$), and the dead-loaded edge carries strictly uniform reference traction vectors $t_{\mathrm{dead}}\,e_1$ (equal-length horizontal arrows). (a) Under a moderate uniform dead load $t_{\mathrm{dead}}^{(1)}$ (mean edge stretch $\bar{\lambda}_1 = 2.15$), deformed internal Lagrangian grid lines show a nearly homogeneous interior ($F \approx \diag(x, 1, x^{-1})$) decaying into the two-exponent loaded-edge boundary layer of \eqref{wrinkle_profile} as the wavy edge oscillates about the mean position $\bar{x}_1 = \bar{\lambda}_1 a_1 = 2.15\,a_1$. (b) Increasing the uniform dead load to $t_{\mathrm{dead}}^{(2)} > t_{\mathrm{dead}}^{(1)}$ (longer equal-length arrows, $\bar{\lambda}_1 = 2.38$) stretches the nearly homogeneous interior further to the right and enlarges the loaded-edge wrinkle amplitude $A_{u_1}$ about the shifted mean position $\bar{x}_1 = 2.38\,a_1$.}
\label{Wrinkle_Profile}
\end{figure}

On the prestressed thick-block half-space $x_1 < 0$ with loaded edge $x_1 = 0$ (and ground-state plane-stress pressure $p = p^{\rm ps}$ from \eqref{eq:appPressurePlaneStress}), the decaying solution for distinct roots ($r_1 \neq r_2$) is $\widehat{\psi}(x_1) = \psi_1 e^{k_2 r_1 x_1} + \psi_2 e^{k_2 r_2 x_1}$. Imposing the homogeneous dead-load boundary conditions $\dot{S}_{011}(0, x_2) = 0$ and $\dot{S}_{012}(0, x_2) = 0$ via \eqref{eq:thickBoundaryOperators} and using $2\beta - \alpha\,r_1^2 = \alpha\,r_2^2$ produces the $2 \times 2$ linear system
\begin{equation}
	\matr{r_1\bigl(\alpha r_2^2 + \mathcal{A}_{01221} + p\bigr) & r_2\bigl(\alpha r_1^2 + \mathcal{A}_{01221} + p\bigr) \\[1ex]
	\alpha r_1^2 + \mathcal{A}_{01221} + p & \alpha r_2^2 + \mathcal{A}_{01221} + p}
	\matr{\psi_1 \\ \psi_2} = \matr{0 \\ 0}\,.
	\label{eq:thickHalfSpaceSystem}
\end{equation}
Factoring out $-(r_1 - r_2) \neq 0$ from the determinant of \eqref{eq:thickHalfSpaceSystem} gives
\begin{equation}
	\alpha\gamma + 2\sqrt{\alpha\gamma}\,\bigl(\beta + \mathcal{A}_{01221} + p\bigr) - \bigl(\mathcal{A}_{01221} + p\bigr)^2 = 0\,.
	\label{eq:ogdenSurfaceEq}
\end{equation}
For the degenerate case $r_1 = r_2 = r > 0$ ($\beta = \alpha r^2 = \sqrt{\alpha\gamma}$), the general decaying solution $\widehat{\psi}(x_1) = (\psi_1 + \psi_2 k_2 x_1)e^{k_2 r x_1}$ yields the boundary determinant $3\alpha^2 r^4 + 2\alpha r^2(\mathcal{A}_{01221} + p) - (\mathcal{A}_{01221} + p)^2 = 0$, which coincides identically with \eqref{eq:ogdenSurfaceEq}. Substituting \eqref{eq:spatialToRefDict} into \eqref{eq:ogdenSurfaceEq} and dividing by the positive factor $x^2 y^2$ defines the normalized thick-block plane-strain surface complementing determinant (\citet{dowaikh1990surface}, where subscript ``$\mathrm{3D,12}$'' denotes three-dimensional plane-strain perturbations in the $(x_1, x_2)$ plane):
\begin{equation}
	\widehat{\Delta}_{\mathrm{comp,3D,12}}(x, y)
	\colonequals \mathcal{A}_{1212}\left(\cfrac{x}{y}\,\gred_{,xx}(x,y) + \cfrac{y}{x}\,\gred_{,yy}(x,y) - 2\,\gred_{,xy}(x,y)\right)
	+ \mathcal{A}_{1212}^2 - \mathcal{A}_{1221}^2 = 0\,.
	\label{eq:thickBlockLimit}
\end{equation}
For the incompressible Mooney--Rivlin energy along $(x, 1)$ with $c_1 = c_2 = 1\,\mathrm{MPa}$, equation \eqref{eq:thickBlockLimit} simplifies to
\begin{equation}
	\widehat{\Delta}_{\mathrm{comp,3D,12}}(x, 1)
	= -\cfrac{4(x^2 + 1)^2}{x^6}\bigl(x^4 + x^3 - 5x^2 - 5x + 4\bigr) = 0\,,
\end{equation}
whose unique tensile root ($x > 1$) defines the thick-block plane-strain half-space critical stretch $\lambda_{\mathrm{HS,3D}} = 2.09340$. For the weak second-invariant ratio $c_1 = 1\,\mathrm{MPa}$, $c_2 = 1/4\,\mathrm{MPa}$, where $\det\D^2\gred(x,1) > 0$ holds at all stretches, equation \eqref{eq:thickBlockLimit} still admits the unique tensile root $\lambda_{\mathrm{HS,3D}} = 10.09806$. At criticality ($r_1 \neq r_2$), the second row of \eqref{eq:thickHalfSpaceSystem} fixes the amplitude ratio between the two decaying boundary-layer modes and gives the exact critical displacement eigenmode
\begin{equation} \label{wrinkle_profile}
	u_1(x_1, x_2) = k_2 \psi_0\left(e^{k_2 r_1 x_1} - \cfrac{\alpha r_1^2 + \mathcal{A}_{01221} + p}{\alpha r_2^2 + \mathcal{A}_{01221} + p}\,e^{k_2 r_2 x_1}\right)\cos(k_2 x_2)\,, \qquad x_1 \le 0\,.
\end{equation}
Both exponential terms together satisfy $\dot{S}_{011} = \dot{S}_{012} = 0$ at $x_1 = 0$, fixing the relative amplitude of the two boundary-layer decay rates for any given $k_2$ up to the overall linear scale factor $\psi_0$ (Fig.~\ref{Wrinkle_Profile}). Because the half-space condition \eqref{eq:thickBlockLimit} is scale-free and independent of $k_2$, it leaves both the spatial frequency and the finite amplitude undetermined; on a finite strip of width $a_1$ and length $a_2$, the dispersion relation opens a continuous band of unstable wavenumbers at any supercritical stretch, populated by the admissible discrete axial harmonics $k_2 = m\pi/a_2$ (Sections~\ref{sec:thinSheetDispersion} and \ref{sec:mrVerification}, Fig.~\ref{fig:s5_1}a). The nonlinear post-bifurcation amplitude is computed by three-dimensional arc-length continuation in Section~\ref{sec:3dVerification}.

The roller at $x_1=0$ imposes $u_1=0$ and $\dot S_{012}=0$, hence $\widehat{\psi}(0)=\widehat{\psi}''(0)=0$. These conditions eliminate the two hyperbolic cosine terms. For a strip of reference width $a_1$ and current width $xa_1$, the remaining stream function is
\[
	\widehat{\psi}(x_1) =
	\begin{cases}
		\widetilde{\psi}_1\sinh(k_2 r_1 x_1) + \widetilde{\psi}_2\sinh(k_2 r_2 x_1)\,, & r_1 \neq r_2\,, \\[0.4ex]
		\widetilde{\psi}_1\sinh(k_2 r x_1) + \widetilde{\psi}_2 k_2 x_1\cosh(k_2 r x_1)\,, & r_1 = r_2 = r\,.
	\end{cases}
\]
Applying $\dot{S}_{011} = \dot{S}_{012} = 0$ on the loaded edge $x_1 = x a_1$ yields the closed $2 \times 2$ thick-block strip dispersion relation
\begin{equation}
	\begin{aligned}
	\Delta_{\mathrm{strip,3D,12}}(x, k_2 a_1)
	\colonequals \cfrac{1}{r_1 - r_2}\Bigl[&r_1\bigl(\alpha r_2^2 + \mathcal{A}_{01221} + p\bigr)^2 \cosh(r_1 x k_2 a_1)\sinh(r_2 x k_2 a_1) \\
	&- r_2\bigl(\alpha r_1^2 + \mathcal{A}_{01221} + p\bigr)^2 \cosh(r_2 x k_2 a_1)\sinh(r_1 x k_2 a_1)\Bigr] = 0\,,
	\end{aligned}
	\label{eq:thickStripDispersion}
\end{equation}
whose continuous limit as $r_2 \to r_1$ recovers the equal-root determinant. Equation \eqref{eq:thickStripDispersion} admits two exact asymptotic limits. In the short-wave limit $k_2 a_1 \to \infty$,
\begin{equation}
	\lim_{k_2 a_1 \to \infty} \cfrac{\Delta_{\mathrm{strip,3D,12}}(x, k_2 a_1)}{\cosh(r_1 x k_2 a_1)\cosh(r_2 x k_2 a_1)}
	= -x^2\,\widehat{\Delta}_{\mathrm{comp,3D,12}}(x,1) = 0\,,
\end{equation}
recovering $\lambda_{\mathrm{HS,3D}} = 2.09340$ for $c_1 = c_2 = 1\,\mathrm{MPa}$. In the long-wave limit $k_2 a_1 \to 0^+$ (corresponding to a long strip with $a_2 \gg a_1$), expanding the hyperbolic functions to first order gives
\begin{equation}
	\lim_{k_2 a_1 \to 0^+} \cfrac{\Delta_{\mathrm{strip,3D,12}}(x, k_2 a_1)}{k_2 a_1}
	= -\alpha\,r_1 r_2(r_1 + r_2)\,x\,\Bigl(x^2\gred_{,xx}(x,1) + \gred_{,yy}(x,1) - 2x\,\gred_{,xy}(x,1)\Bigr)\,.
	\label{eq:thickStripLongWave}
\end{equation}
Because the plane-strain constraint $u_3 = 0$ restricts long-wave normal stretch increments to the one-dimensional isochoric direction $\matrs{x\\-1}$, the bracket in \eqref{eq:thickStripLongWave} equals $\iprod{\D^2\gred(x,1).\matrs{x\\-1},\,\matrs{x\\-1}}$, so its root cannot lie below the homogeneous plane-stress singularity $s_\ast$ ($\det\D^2\gred(s_\ast,1) = 0$, \eqref{eq:MooneyPureShearCritical}) whenever the latter exists. For incompressible Mooney--Rivlin with $c_1 = c_2 = 1\,\mathrm{MPa}$, the thick-block dispersion curve $\lambda_{\mathrm{cr,3D}}(k_2 a_1)$ descends monotonically from $x = \sqrt{5} \approx 2.23607 > s_\ast = 2.22512$ ($k_2 a_1 \to 0^+$) to $\lambda_{\mathrm{HS,3D}} = 2.09340$ ($k_2 a_1 \to \infty$). For $0 < c_2/c_1 \le 1/2$, the bracket in \eqref{eq:thickStripLongWave} remains strictly positive for all $x > 0$ and $\lambda_{\mathrm{cr,3D}}(k_2 a_1) \to +\infty$ as $k_2 a_1 \to 0^+$ while finite-wavenumber surface roots still exist, whereas in the neo-Hookean limit $c_2 = 0$ no tensile root exists at any wavenumber.

\subsection{Plane-stress membrane formulation and thin-sheet wrinkling}
\label{sec:thinSheetDispersion}

On a thin strip whose upper and lower faces $X_3 = \pm a_3/2$ are traction-free ($a_3 \ll \min(a_1, a_2)$, with the slender strip $a_3 \ll a_1 \ll a_2$ as a special case), superimposed infinitesimal in-plane perturbations $u = (u_1, u_2)^T$ whose wavelength greatly exceeds the thickness ($k_2 a_3 \ll 1$) satisfy incremental plane stress $\delta (S_1)_{33} = 0$ with unconstrained through-thickness thinning $\delta\lambda_3 \neq 0$. The ideal membrane equations allow any positive in-plane aspect ratio $a_2/a_1$. Because nonzero $\delta\lambda_3$ breaks the in-plane divergence-free condition $\partial u_1/\partial x_1 + \partial u_2/\partial x_2 = 0$ \eqref{trace}, the scalar stream function $\psi$ of Section~\ref{sec:planeStrainStreamFunction} no longer applies. Instead, we switch from Ogden's updated spatial nominal stress $\dot{\mathbf{S}}_0$ back to the reference configuration $(X_1, X_2)$ and the first Piola--Kirchhoff stress increment $\delta S_1$, which directly employs $\D^2\gred(x,1)$ from Section~\ref{sec:planeStressConvexity} and the reference shear moduli $\mathcal{A}_{1212}, \mathcal{A}_{1221}$ in \eqref{eq:refShearModuli} (linked to $\mathcal{A}_{0ijkl}$ by \eqref{eq:spatialToRefDict}). Because the planar-tension base state has unit transverse stretch $y = 1$ ($x_2 = X_2$), both the axial wavenumber $k_2 = m\pi/a_2$ and the dimensionless width ratio $k_2 a_1$ coincide numerically with those in Section~\ref{sec:planeStrainStreamFunction}. On the reference strip $[0, a_1] \times [0, a_2]$, the in-plane incremental first Piola--Kirchhoff membrane stresses read:
\begin{equation}
	\begin{aligned}
	\delta (S_1)_{11} &= \gred_{,xx}\cfrac{\partial u_1}{\partial X_1} + \gred_{,xy}\cfrac{\partial u_2}{\partial X_2} \,, \qquad
	&\delta (S_1)_{12} &= \mathcal{A}_{1212}\cfrac{\partial u_1}{\partial X_2} + \mathcal{A}_{1221}\cfrac{\partial u_2}{\partial X_1} \,, \\[1ex]
	\delta (S_1)_{21} &= \mathcal{A}_{1221}\cfrac{\partial u_1}{\partial X_2} + \mathcal{A}_{1212}\cfrac{\partial u_2}{\partial X_1} \,, \qquad
	&\delta (S_1)_{22} &= \gred_{,xy}\cfrac{\partial u_1}{\partial X_1} + \gred_{,yy}\cfrac{\partial u_2}{\partial X_2} \,.
	\end{aligned}
	\label{eq:thinMembraneStress}
\end{equation}
Reference equilibrium $\partial\bigl(\delta (S_1)_{ij}\bigr)/\partial X_j = 0$ yields the coupled second-order system
\begin{equation}
	\begin{cases}
	\gred_{,xx}\cfrac{\partial^2 u_1}{\partial X_1^2} + \mathcal{A}_{1212}\cfrac{\partial^2 u_1}{\partial X_2^2} + \bigl(\gred_{,xy} + \mathcal{A}_{1221}\bigr)\cfrac{\partial^2 u_2}{\partial X_1\,\partial X_2} = 0\,, \\[2.5ex]
	\bigl(\gred_{,xy} + \mathcal{A}_{1221}\bigr)\cfrac{\partial^2 u_1}{\partial X_1\,\partial X_2} + \mathcal{A}_{1212}\cfrac{\partial^2 u_2}{\partial X_1^2} + \gred_{,yy}\cfrac{\partial^2 u_2}{\partial X_2^2} = 0\,.
	\end{cases}
	\label{eq:thinMembranePDE}
\end{equation}
Separating variables as $u_1(X_1, X_2) = \widehat{u}_1(X_1)\cos(k_2 X_2)$ and $u_2(X_1, X_2) = \widehat{u}_2(X_1)\sin(k_2 X_2)$ with $k_2 = m\pi/a_2$ satisfies $u_2 = 0$ and $\delta (S_1)_{12} = 0$ at $X_2 \in \{0, a_2\}$ identically. Exponential solutions $e^{k_2 q X_1}$ (with dimensionless reference decay exponent $q$) satisfy the characteristic equation
\begin{equation}
	\gred_{,xx}\mathcal{A}_{1212}\,q^4 - \Bigl[\gred_{,xx}\gred_{,yy} + \mathcal{A}_{1212}^2 - \bigl(\gred_{,xy} + \mathcal{A}_{1221}\bigr)^2\Bigr] q^2 + \mathcal{A}_{1212}\gred_{,yy} = 0\,.
	\label{eq:thinCharEq}
\end{equation}
Because thickness changes are unconstrained, plane-stress membrane strong ellipticity requires positive definiteness of the reference acoustic tensor for all non-zero in-plane rank-one increments $H = a \otimes N$ ($a, N \in \R^2\setminus\{0\}$, without $\iprod{a, N} = 0$), which holds if and only if
\begin{equation}
	\gred_{,xx} > 0\,, \qquad \gred_{,yy} > 0\,, \qquad \mathcal{A}_{1212} > 0\,, \qquad \abs{\gred_{,xy} + \mathcal{A}_{1221}} < \mathcal{A}_{1212} + \sqrt{\gred_{,xx}\,\gred_{,yy}}\,.
	\label{eq:membraneStrongEllipticity}
\end{equation}
Throughout this strongly elliptic regime, equation \eqref{eq:thinCharEq} has no purely imaginary roots and admits a unique pair of right-half-plane roots $q_1, q_2$ with $\real q_1 > 0$, $\real q_2 > 0$, $q_1 q_2 = \sqrt{\gred_{,yy}/\gred_{,xx}} > 0$, and $q_1 + q_2 > 0$. For $\gred_{,xy} + \mathcal{A}_{1221} \neq 0$ and $q_1 \neq q_2$, roller support on the back edge $X_1 = 0$ ($\widehat{u}_1(0) = 0$ and $\delta (S_1)_{21}(0, X_2) = 0$, hence $\widehat{u}_2'(0) = 0$) selects the two basis modes $\widehat{u}_1^{(i)}(X_1) = (\gred_{,xy} + \mathcal{A}_{1221})q_i\sinh(k_2 q_i X_1)$ and $\widehat{u}_2^{(i)}(X_1) = -(\gred_{,xx} q_i^2 - \mathcal{A}_{1212})\cosh(k_2 q_i X_1)$ ($i = 1, 2$). Introducing the loaded-edge normal- and shear-traction modal factors $\mathcal{P}_i \colonequals \gred_{,xx}\mathcal{A}_{1221}\,q_i^2 + \mathcal{A}_{1212}\gred_{,xy}$ and $\mathcal{Q}_i \colonequals \gred_{,xx}\mathcal{A}_{1212}\,q_i^2 - \mathcal{A}_{1212}^2 + \mathcal{A}_{1221}(\gred_{,xy} + \mathcal{A}_{1221})$, imposing homogeneous dead-load traction $\delta (S_1)_{11}(a_1, X_2) = \delta (S_1)_{21}(a_1, X_2) = 0$ on $X_1 = a_1$, and dividing out the non-zero basis factor $(\gred_{,xy} + \mathcal{A}_{1221})(q_1 - q_2)$ yields the normalized thin-sheet strip dispersion relation
\begin{equation}
	\Delta_{\mathrm{strip,2D}}(x, k_2 a_1)
	\colonequals \cfrac{\mathcal{P}_2\,q_1\mathcal{Q}_1\cosh(q_2 k_2 a_1)\sinh(q_1 k_2 a_1) - \mathcal{P}_1\,q_2\mathcal{Q}_2\cosh(q_1 k_2 a_1)\sinh(q_2 k_2 a_1)}{\bigl(\gred_{,xy}(x,1) + \mathcal{A}_{1221}\bigr)(q_1 - q_2)} = 0\,.
	\label{eq:thinStripDispersion}
\end{equation}
When $\gred_{,xy} + \mathcal{A}_{1221} \to 0$ (where \eqref{eq:thinMembranePDE} decouples into $\widehat{u}_1 = \sinh(k_2 q_1 X_1)$, $\widehat{u}_2 = 0$ and $\widehat{u}_1 = 0$, $\widehat{u}_2 = \cosh(k_2 q_2 X_1)$ with $q_1 = \sqrt{\mathcal{A}_{1212}/\gred_{,xx}}$ and $q_2 = \sqrt{\gred_{,yy}/\mathcal{A}_{1212}}$) or $q_1 \to q_2$, $\Delta_{\mathrm{strip,2D}}$ extends smoothly by continuity to
\begin{equation}
	\bigl(\mathcal{A}_{1212} + \sqrt{\gred_{,xx}\,\gred_{,yy}}\bigr)\Bigl[\gred_{,xx}\mathcal{A}_{1212}\,q_1 q_2\cosh(q_1 k_2 a_1)\sinh(q_2 k_2 a_1) - \mathcal{A}_{1221}^2\cosh(q_2 k_2 a_1)\sinh(q_1 k_2 a_1)\Bigr]
\end{equation}
and to the equal-root determinant, respectively.

Algebraic elimination via the Vieta identities of \eqref{eq:thinCharEq} establishes two exact asymptotic limits for \eqref{eq:thinStripDispersion}:
\begin{enumerate}
	\item[\textnormal{(i)}] \emph{Short-wave surface limit ($k_2 a_1 \to \infty$):} Dividing by $\cosh(q_1 k_2 a_1)\cosh(q_2 k_2 a_1)$ gives
	\begin{equation}
		\lim_{k_2 a_1 \to \infty} \cfrac{\Delta_{\mathrm{strip,2D}}(x, k_2 a_1)}{\cosh(q_1 k_2 a_1)\cosh(q_2 k_2 a_1)}
		= \Delta_{\mathrm{comp,2D}}(x,1)\,,
	\end{equation}
	where $\Delta_{\mathrm{comp,2D}}$ is the thin-sheet plane-stress surface complementing determinant \cite{stroh1962steady},
	\begin{equation}
		\Delta_{\mathrm{comp,2D}}(x, 1)
		\colonequals \mathcal{A}_{1212}\det\D^2\gred(x, 1)
		+ \sqrt{\gred_{,xx}(x, 1)\,\gred_{,yy}(x, 1)}\,\bigl(\mathcal{A}_{1212}^2 - \mathcal{A}_{1221}^2\bigr) = 0\,.
		\label{eq:surfaceComplementing}
	\end{equation}
	For $x > 1$ in the strongly elliptic tensile regime \eqref{eq:membraneStrongEllipticity} (where $\mathcal{A}_{1212} > 0$, $\gred_{,xx} > 0$, $\gred_{,yy} > 0$, and $t_1^{\rm ps}, t_2^{\rm ps} > 0$ imply $\mathcal{A}_{1212} - \mathcal{A}_{1221} = (t_1^{\rm ps} + t_2^{\rm ps})/(x + 1) > 0$), the symmetric in-plane reference shear stiffness $\mathcal{A}_{1212} + \mathcal{A}_{1221} = (t_1^{\rm ps} - t_2^{\rm ps})/(x - 1)$ in \eqref{eq:refShearEigenvalues} vanishes at the nontrivial principal nominal stress crossover $t_1^{\rm ps}(x,1) = t_2^{\rm ps}(x,1)$ and turns negative once $t_2^{\rm ps} > t_1^{\rm ps}$, making $\mathcal{A}_{1212}^2 - \mathcal{A}_{1221}^2 < 0$. When $\det\D^2\gred(x,1) > 0$, neutrality in \eqref{eq:surfaceComplementing} requires the negative shear contribution, weighted by the strictly positive factor $\sqrt{\gred_{,xx}\,\gred_{,yy}} > 0$, to balance the positive term $\mathcal{A}_{1212}\det\D^2\gred(x,1) > 0$. In the incompressible plane-stress membrane half-space, if $\det\D^2\gred(x_s,1) > 0$ at a short-wave neutral stretch $x_s$, then the principal nominal stresses must cross earlier at a stretch $1 < x_\times < x_s$. For the incompressible Mooney--Rivlin membrane, $\det\D^2\gred(x,1) > 0$ holds for all $x > 1$ when $0 < c_2/c_1 \le 1/3$. For $c_1 = c_2 = 1\,\mathrm{MPa}$, the nominal stresses cross at $x_\times = 2$, and $\Delta_{\mathrm{comp,2D}}(x,1)$ vanishes at $x_s = \lambda_{\mathrm{HS,2D}} = 2.09028$, where $\det\D^2\gred(x_s,1) > 0$. This neutral stretch lies strictly below both $\lambda_{\mathrm{HS,3D}} = 2.09340$ and $s_\ast = 2.22512$ \eqref{eq:MooneyPureShearCritical} (the nearly incompressible Ciarlet--Geymonat counterpart shifts to $2.09113$ at bulk-to-shear modulus ratio $\kappa_0/\mu_0 = 10^3$, Section~\ref{sec:mrVerification}). For $c_1 = 1\,\mathrm{MPa}$ and $c_2 = 1/4\,\mathrm{MPa}$, $\det\D^2\gred(x,1) > 0$ holds for all $x > 1$, nominal stress crossover occurs at $x_\times = 4.34417$, and $\Delta_{\mathrm{comp,2D}}(x,1)$ vanishes at $x_s = \lambda_{\mathrm{HS,2D}} = 6.18683$ ($6.18774$ at $\kappa_0/\mu_0 = 10^3$). Conversely, whenever global positive definiteness $\D^2\gred \in \Sym^{++}(2)$ holds on $\Rp^2$, Section~\ref{sec:unifiedConvexity} ensures both $\det\D^2\gred(x,1) > 0$ and $\mathcal{A}_{1212}^2 - \mathcal{A}_{1221}^2 > 0$ for every $x > 1$, keeping both determinants \eqref{eq:thickBlockLimit} and \eqref{eq:surfaceComplementing} strictly positive.
	\item[\textnormal{(ii)}] \emph{Long-wave homogeneous limit ($k_2 a_1 \to 0^+$, corresponding to a thin, long strip with $a_3 \ll a_1 \ll a_2$):} Expanding the hyperbolic functions in \eqref{eq:thinStripDispersion} to linear order yields
	\begin{equation}
		\lim_{k_2 a_1 \to 0^+} \cfrac{\Delta_{\mathrm{strip,2D}}(x, k_2 a_1)}{k_2 a_1}
		= (q_1 + q_2)\,\mathcal{A}_{1212}\det\D^2\gred(x,1)\,.
		\label{eq:thinStripLongWave}
	\end{equation}
	Because $q_1 + q_2 > 0$ and $\mathcal{A}_{1212} > 0$ hold throughout the membrane strongly elliptic regime \eqref{eq:membraneStrongEllipticity}, the long-wave limit recovers the homogeneous singularity $\det\D^2\gred(x,1) = 0$ of the reduced-energy Hessian identically, yielding $s_\ast = 2.22512$ \eqref{eq:MooneyPureShearCritical} (whose nearly incompressible thickness-condensed counterpart is evaluated in Section~\ref{sec:mrVerification}). This establishes the second exact boundary-value interpretation of $s_\ast$: on the transversely constrained planar-tension strip ($u_2 = 0$, $(S_1)_{12} = 0$ on $X_2 \in \{0, a_2\}$), fixing the fundamental harmonic $m = 1$ ($k_2 = \pi/a_2$) and taking the slender-strip limit $a_1/a_2 \to 0^+$ gives $k_2 a_1 = \pi a_1/a_2 \to 0^+$. Expanding \eqref{eq:thinStripDispersion} to third order in $k_2 a_1$ produces
	\begin{equation}
		\lambda_{\mathrm{cr}}^{(m=1)}(k_2 a_1) = s_\ast + c_{\mathrm{lw}}\,(k_2 a_1)^2 + \mathcal{O}\bigl((k_2 a_1)^4\bigr)\,,
		\qquad
		c_{\mathrm{lw}} = -\cfrac{\gred_{,yy}(s_\ast,1)\bigl(\mathcal{A}_{1212}^2 - \mathcal{A}_{1221}^2\bigr)}{3\,\mathcal{A}_{1212}\left.\frac{\mathrm{d}}{\mathrm{d}x}\det\D^2\gred(x,1)\right|_{x=s_\ast}}\,,
		\label{eq:longWaveAsymptotic}
	\end{equation}
	with long-wave dispersion curvature coefficient $c_{\mathrm{lw}} \approx -0.24846 < 0$ for equal-parameter Mooney--Rivlin ($c_1 = c_2 = 1\,\mathrm{MPa}$). Physically, $u_2 \propto \sin(\pi X_2/a_2)$ satisfies $u_2 = 0$ at both ends while allowing opposite-sign interior transverse stretch increments $\partial u_2/\partial X_2 \propto \cos(\pi X_2/a_2)$ across the two half-lengths at $\mathcal{O}\bigl((k_2 a_1)^2\bigr)$ shear energy cost (negative here because $\mathcal{A}_{1212}^2 - \mathcal{A}_{1221}^2 < 0$ at $s_\ast > 2$), so the fundamental mode approaches $s_\ast$ from below as $a_1/a_2 \to 0^+$.
\end{enumerate}

\paragraph[Effect of the strip dimensions.]{Effect of the strip dimensions.}
Let $r \colonequals a_2/a_1 > 0$ denote the aspect ratio of the reference strip (distinct from the plane-strain decay ratio in Section~\ref{sec:planeStrainStreamFunction}). For a single half-wave spanning the loaded edge ($m = 1$), \eqref{eq:longWaveAsymptotic} reads
\[
	\lambda_{\mathrm{cr}}^{(m=1)}\!\left(\frac{\pi}{r}\right) = s_\ast + c_{\mathrm{lw}}\,\frac{\pi^2}{r^2} + \mathcal{O}\!\left(r^{-4}\right)\,,
	\qquad r \to \infty\,.
\]
Thus, for large $r$, doubling the edge length at fixed width reduces the leading-order gap to $s_\ast$ by a factor of four. This limit is possible because the two halves of the strip can extend and contract transversely while the distance between the guides remains fixed. A uniform transverse stretch increment ($m = 0$) is excluded by the guides.

For a short loaded edge, the disturbance decays before it reaches the opposite support. The neutral stretch for $m = 1$ then approaches $\lambda_{\mathrm{HS,2D}} \approx 2.09028$. In a physical sheet the corresponding separation of scales is $a_3 \ll k_2^{-1} \ll a_1$.

\begin{figure}[htbp]
\centering
\includegraphics[width=\linewidth]{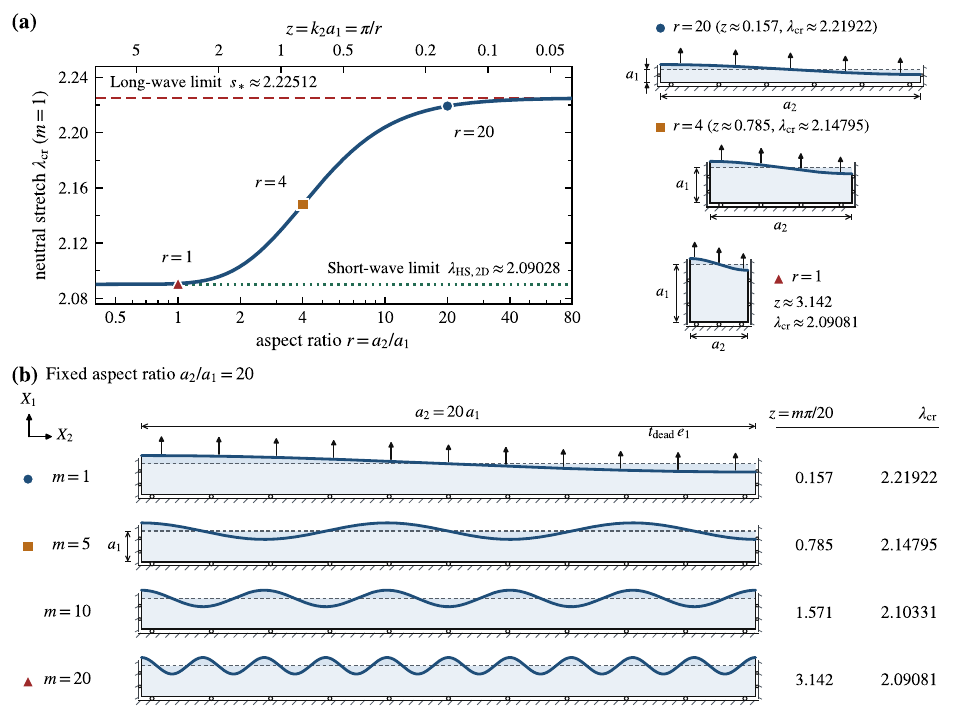}
\caption{Neutral stretches of an incompressible Mooney--Rivlin membrane with equal coefficients under planar tensile dead loading, computed from \eqref{eq:thinStripDispersion}. (a)~A single half-wave spans the loaded edge as $r = a_2/a_1$ varies (here $z \colonequals k_2 a_1 = m\pi/r$ temporarily denotes the width parameter, distinct from the thickness stretch $\lambda_3$ in Sections~\ref{sec:planeStressConvexity} and~\ref{sec:planeStrainStreamFunction} and Appendix~\ref{app:adina}). The sketches preserve the aspect ratios at different scales. (b)~Four modes on the same strip with $r = 20$. The profiles show the normal displacement $u_1(a_1, X_2) = U\cos(m\pi X_2/a_2)$ at a common magnified amplitude. Matching symbols identify equal half-wavelengths relative to the width.}
\label{fig:strip_geometry_modes}
\end{figure}

A long edge can accommodate short waves as well. Figure~\ref{fig:strip_geometry_modes} illustrates this directly. The specimen dimensions and the mode number enter \eqref{eq:thinStripDispersion} through $k_2 a_1 = m\pi/r$, giving $\Delta_{\mathrm{strip,2D}}(x, m\pi/r) = 0$. One half-wave on a square ($r = 1$) and twenty half-waves on a strip with $r = 20$ therefore give the same neutral stretch, $2.09081$. A single half-wave on the latter strip becomes neutral only at $2.21922$. In the ideal membrane, $\lambda_{\mathrm{HS,2D}} \approx 2.09028$ is the short-wave infimum and is not attained at any finite $m$.

The distinction between following one mode and finding the first instability is also evident in the three-dimensional calculations in Section~\ref{sec:mrVerification}. On the nearly incompressible strips with $a_1 = 1$ and $a_3 = 0.1$, doubling $a_2$ from $20$ to $40$ at fixed element size changed the first neutral half-wave count from $25$ to $51$ on the full-thickness meshes and from $27$ to $54$ on the half-thickness meshes. In both comparisons the onset stretch changed by less than $3 \times 10^{-6}$.

\paragraph[In-plane membrane wrinkling under tensile stresses.]{In-plane membrane wrinkling under tensile stresses.}
Along $F_0 = \diag(x, 1, x^{-1})$ ($x > 1$) with $t_3^{\rm ps} = 0$, the in-plane principal nominal (Biot) stresses $t_1^{\rm ps}, t_2^{\rm ps} > 0$ and Cauchy stresses $\sigma_1 = x \cdot t_1^{\rm ps} > 0$, $\sigma_2 = t_2^{\rm ps} > 0$ are all tensile. For out-of-plane perturbations $u_3(X_1, X_2)$ with reference gradients $H_{3i} = \partial u_3/\partial X_i$, the fixed-pressure out-of-plane reference shear moduli from Section~\ref{sec:unifiedConvexity} satisfy $\mathcal{A}_{1313} = \mathcal{A}_{3131} = x \cdot t_1^{\rm ps}/(x^2 - x^{-2}) > 0$, $\mathcal{A}_{1331} = x^{-1} t_1^{\rm ps}/(x^2 - x^{-2})$, $\mathcal{A}_{2323} = \mathcal{A}_{3232} = t_2^{\rm ps}/(1 - x^{-2}) > 0$, and $\mathcal{A}_{2332} = x^{-1} t_2^{\rm ps}/(1 - x^{-2})$. For $H = \nabla_X u$, the transverse-shear quadratic form reads
\begin{equation}
\begin{aligned}
	Q_{\mathrm{ts}}(H)\mathrel{\mathop{:}}\mkern-1.2mu
	&= \tfrac{1}{2}\bigl(\mathcal{A}_{1313} H_{13}^2 + 2\mathcal{A}_{1331} H_{13} H_{31} + \mathcal{A}_{3131} H_{31}^2 + \mathcal{A}_{2323} H_{23}^2 + 2\mathcal{A}_{2332} H_{23} H_{32} + \mathcal{A}_{3232} H_{32}^2\bigr) \\
	&= \tfrac{1}{2}\mathcal{A}_{1313}\bigl(H_{13} + x^{-2} H_{31}\bigr)^2 + \tfrac{1}{2}\mathcal{A}_{2323}\bigl(H_{23} + x^{-1} H_{32}\bigr)^2 + \tfrac{1}{2}\left(\frac{t_1^{\rm ps}}{x}\,H_{31}^2 + t_2^{\rm ps}\,H_{32}^2\right).
\end{aligned}
\label{eq:transverseShearBlock}
\end{equation}
The minimizer of \eqref{eq:transverseShearBlock} has $H_{13}=-x^{-2}H_{31}$ and $H_{23}=-x^{-1}H_{32}$, so $\delta(S_1)_{13}=\delta(S_1)_{23}=0$. For $(H_{31},H_{32})\neq(0,0)$ the minimum is positive.
\begin{equation}
	\min_{(H_{13}, H_{23}) \in \R^2} Q_{\mathrm{ts}}(H) =\; \frac{1}{2}\left(\frac{t_1^{\rm ps}}{x}\,H_{31}^2 + t_2^{\rm ps}\,H_{32}^2\right)
	= \frac{1}{2}\left[\sigma_1\left(\frac{\partial u_3}{\partial x_1}\right)^2 + \sigma_2\left(\frac{\partial u_3}{\partial x_2}\right)^2\right] > 0\,.
	\label{eq:outOfPlaneGeometricStiffness}
\end{equation}
With $t_1^{\rm ps},t_2^{\rm ps}>0$, \eqref{eq:transverseShearBlock}--\eqref{eq:outOfPlaneGeometricStiffness} give a positive definite transverse-shear block. Coupled flexural modes also involve in-plane gradients through the thickness. The in-plane Cauchy normal stress satisfies $\sigma_{nn}=\sigma_1\cos^2\theta+\sigma_2\sin^2\theta\ge\min(\sigma_1,\sigma_2)>0$ for $n=(\cos\theta,\sin\theta,0)^T$, with $\sigma_1=x \cdot t_1^{\rm ps}$ and $\sigma_2=t_2^{\rm ps}$. On the full-thickness mesh, the twelve lowest modes at the upper endpoint of the onset bracket have in-plane displacement fractions above $99.9994\%$ (Section~\ref{sec:mrVerification}).

For an in-plane displacement perturbation $u$ with reference gradient $H_{ij} = \partial u_i/\partial X_j$ and normal-stretch vector $h = \matrs{H_{11}\\ H_{22}}$, the external work of a constant nominal traction is strictly linear in $u$, so \eqref{eq:planar_tension_quadratic_form} decomposes the second-order total potential energy into three orthogonal channels:
\begin{equation}
 \frac12\delta^2\Pi[u]=\int_{\Omega_0}\left[
 \underbrace{\frac12\iprod{\D^2\gred.h,h}}_{\text{normal-stretch channel}}
 +\underbrace{\overbrace{\frac{t_1^{\rm ps}+t_2^{\rm ps}}{4(x+1)}}^{\mathclap{\text{micro-rotation stiffness}}}(H_{12}-H_{21})^2}_{\text{rotational channel}}
 +\underbrace{\frac{t_1^{\rm ps}-t_2^{\rm ps}}{4(x-1)}(H_{12}+H_{21})^2}_{\text{symmetric-shear channel}}
 \right]\mathrm dX .
\end{equation}
Whereas classical Biot compressive buckling relies on negative stresses to soften the micro-rotation stiffness $(t_1^{\rm ps} + t_2^{\rm ps})/[4(x + 1)]$, here both stresses are positive so the rotational channel stays strictly stabilizing; instead, the third, symmetric-shear channel turns negative once the transverse nominal tension overtakes the axial tension ($t_2^{\rm ps} > t_1^{\rm ps} > 0$). The underlying finite-strain kinematics is transparent on a pure symmetric reference shear $F(\gamma) = \matrs{x & \gamma \\ \gamma & 1}$ ($x > 1$, $\gamma^2 < x$): because $F(\gamma)$ is symmetric positive definite, its eigenvalues coincide directly with its principal stretches $\widetilde{\lambda}_1, \widetilde{\lambda}_2$, and its trace and characteristic polynomial give the exact identities
\begin{equation}
 \widetilde\lambda_1+\widetilde\lambda_2=x+1,\quad
 \widetilde\lambda_1-\widetilde\lambda_2=\sqrt{(x-1)^2+4\gamma^2},\quad
 \widetilde\lambda_1-x=1-\widetilde\lambda_2=\frac{\gamma^2}{x-1}+\mathcal O(\gamma^4).
 \label{eq:secondOrderPrincipalStretch}
\end{equation}
Thus, to second order in $\gamma$, the principal-axis tilt shortens the transverse principal stretch by the exact amount $\gamma^2/(x - 1)$ that it lengthens the axial principal stretch, leaving their sum $\widetilde{\lambda}_1 + \widetilde{\lambda}_2 = x + 1$ invariant. Expanding the reduced energy yields
\begin{equation}
 \gred(\widetilde\lambda_1,\widetilde\lambda_2)-\gred(x,1)
 =\frac{t_1^{\rm ps}-t_2^{\rm ps}}{x-1}\,\gamma^2+\mathcal O(\gamma^4).
\end{equation}
Whenever $t_2^{\rm ps} > t_1^{\rm ps} > 0$, unloading the stronger transverse tension releases more elastic energy than extending the weaker axial tension consumes, without introducing any compressive stress. Equivalently, introducing an in-plane rotation $Q(\vartheta) \in \SO(2)$ by angle $\vartheta$, the infinitesimal symmetric shear $F(\gamma)$ with $\gamma = (x - 1)\vartheta$ matches to first order the principal-stretch-preserving finite symmetric deformation $F_{\mathrm{sym}}(\vartheta) \colonequals Q(\vartheta)\,\diag(x, 1)\,Q(\vartheta)^T$, which rotates the material principal stretch axes without altering the stretches $(x, 1)$. By isotropy, its internal plane-stress strain energy $W^{\rm ps}(F_{2\times 2}) \colonequals W\bigl(\diag(F_{2\times 2}, (\det F_{2\times 2})^{-1})\bigr)$ remains constant, $W^{\rm ps}(F_{\mathrm{sym}}(\vartheta)) \equiv \gred(x, 1)$, whereas under constant nominal biaxial dead tractions $(t_1^{\rm ps}, t_2^{\rm ps})$ the change in total potential energy per unit reference area is
\begin{equation}
 \Delta\Pi_{\mathrm{hom}}(\vartheta)
 =(t_1^{\rm ps}-t_2^{\rm ps})(x-1)\sin^2\vartheta
 =\frac{t_1^{\rm ps}-t_2^{\rm ps}}{x-1}\,\gamma^2+\mathcal O(\vartheta^4).
\end{equation}
Under all-around dead loading with all four edges free (\cite{Hill68,chen1987stability}; \cite[Section~6.2.5]{OgdenBook}), once $t_2^{\rm ps} > t_1^{\rm ps} > 0$ ($x > 1$) the entire sheet lowers its total potential directly through a spatially homogeneous principal-axis rotation that turns the major stretch axis toward the stronger transverse tension. On the planar-tension strip, however, the side guides ($u_2 = 0$) kinematically block any global homogeneous axis reorientation while bulk strong ellipticity precludes interior shear-band localization. Only the dead-loaded edge allows both displacement traces to vary freely. The surface mode alternates in sign along that edge and decays into the interior.

To make this boundary-layer energy release explicit for a compatible displacement field on a bounded strip, shift the reference strip to $\Omega_0 = [-a_1, 0] \times [0, a_2]$, with back roller $u_1 = 0$ on $X_1 = -a_1$, side guides $u_2 = 0$ on $X_2 \in \{0, a_2\}$, and dead-loaded edge $S_1.e_1 = t_{\mathrm{dead}}\,e_1$ with outward normal $+e_1$ at $X_1 = 0$. Integration by parts reduces the mixed-gradient null Lagrangian $\det\nabla_X u$ to the loaded-edge trace integral
\begin{equation}
 \int_{\Omega_0}\det\nabla_Xu\,\mathrm dX
 =\int_{\Omega_0}[\partial_1(u_1u_{2,2})-\partial_2(u_1u_{2,1})]\,\mathrm dX
 =+\int_0^{a_2}u_1(0,X_2)\,\partial_{X_2}u_2(0,X_2)\,\mathrm dX_2 .
 \label{eq:loadedEdgeTrace}
\end{equation}
Under fully prescribed boundary displacements, the right-hand side of \eqref{eq:loadedEdgeTrace} vanishes identically, and strong ellipticity keeps the constant-coefficient quadratic energy strictly positive by zero extension and Fourier transformation. Under dead loading, however, the incremental boundary conditions $\delta(S_1)_{11} = \delta(S_1)_{21} = 0$ leave both boundary traces $u_1(0, X_2)$ and $u_2(0, X_2)$ free; substituting $H_{12} H_{21} = H_{11} H_{22} - \det\nabla_X u$ into the second-order energy converts the cross-shear coupling into the explicit boundary work $-\mathcal{A}_{1221}$ times \eqref{eq:loadedEdgeTrace}.

On the strongly elliptic membrane half-space, abbreviating $A = \gred_{,xx}$, $C = \gred_{,yy}$, $D = \gred_{,xy}$ (local shorthands distinct from the Carroll parameters of Section~\ref{sec:whyConvexGred}), $L = \mathcal{A}_{1212}$, $M = \mathcal{A}_{1221}$, $\rho = \sqrt{AC}$, and $q_\Sigma = q_1 + q_2 > 0$, the decaying bulk extension of a sinusoidal edge trace with amplitude vector $w = (\widehat{u}_1, \widehat{u}_2)^T$ obeys $w'' = q_\Sigma w' - (\rho/A) w$ (primes denoting $\mathrm{d}/\mathrm{d}(k_2 X_1)$). Substituting this relation into \eqref{eq:thinMembraneStress}--\eqref{eq:thinMembranePDE} gives the incremental traction amplitude $k_2 Z_2 w(0)$ governed by the symmetric surface impedance matrix
\begin{equation}
 Z_2=\frac1{L+\rho}\matr{q_\Sigma AL&DL-\rho M\\ DL-\rho M&q_\Sigma L\rho},\qquad
 \det Z_2=\frac{\Delta_{\mathrm{comp,2D}}}{L+\rho}.
 \label{eq:membraneImpedance}
\end{equation}
Integrating the bulk equilibrium equations against $u$ immediately expresses the second variation of the total potential as $\delta^2\Pi[u] = (a_2 k_2/2)\,w(0)^T Z_2 w(0)$. Because both diagonal entries of $Z_2$ are positive, $\Delta_{\mathrm{comp,2D}} = 0$ yields a neutral mode with zero incremental edge traction, and whenever $\Delta_{\mathrm{comp,2D}} < 0$, choosing $w(0)$ along the negative eigenvector of $Z_2$ produces an explicit decaying in-plane wrinkling field with strictly negative second variation $\delta^2\Pi[u] < 0$. By \eqref{eq:refShearEigenvalues}, $L^2 - M^2 = [(t_1^{\rm ps})^2 - (t_2^{\rm ps})^2]/(x^2 - 1)$ with $L > 0$. Where $\D^2\gred(x,1)$ is positive definite, neutrality requires the negative symmetric shear term to offset the positive bulk term in the surface determinant \eqref{eq:surfaceComplementing}. This Hessian condition holds along all of planar tension for $0<c_2/c_1\le1/3$ and up to $s_\ast$ for equal coefficients. For $c_1=c_2=1\,\mathrm{MPa}$ the nominal stresses cross at $x=2$ and the membrane becomes neutral at $x=2.09028$.

This loaded-edge instability differs from classical tensile-wrinkling mechanisms in the literature. In the plane-strain uniaxial tension geometry of Hill and Hutchinson \cite{hill1975bifurcation,OgdenBook}, where $F_0 = \diag(\lambda, \lambda^{-1}, 1)$ and the lateral face normal to $e_2$ is traction-free ($\sigma_2 = 0$, boundary coupling $\gamma - \sigma_2 = \gamma$ \cite{dowaikh1990surface}), every incompressible Mooney--Rivlin solid ($c_1, c_2 \ge 0$, $c_1 + c_2 > 0$) has $\alpha = 2(c_1 + c_2)\lambda^2$, $\gamma = 2(c_1 + c_2)\lambda^{-2}$, $2\beta = \alpha + \gamma$, and $\eta = \sqrt{\alpha/\gamma} = \lambda^2$ ($\eta > 1$ in tension), so the normalized Dowaikh--Ogden static surface equation reduces universally to
\begin{equation}
 \frac{\alpha\gamma+2\sqrt{\alpha\gamma}(\beta+\gamma)-\gamma^2}{\gamma^2}
 =\eta^3+\eta^2+3\eta-1=4+(\eta-1)(\eta^2+2\eta+5)>4 .
\end{equation}
Because its derivative $3\eta^2 + 2\eta + 3$ is strictly positive, its sole positive root lies in compression at Biot's surface-buckling stretch $\lambda \approx 0.5437$ \cite{Biot1963,dowaikh1990surface}, leaving the traction-free lateral face free of static surface modes throughout tension ($\lambda > 1$). Clamped stretched sheets instead wrinkle out of plane via clamp-induced transverse compression \cite{cerda2003geometry,puntel2011wrinkling,healey2013wrinkling}, and suction-driven tensile wrinkling of a neo-Hookean half-space relies on a follower traction that rotates with the deformed boundary \cite{springhetti2026tensile}.

In the strongly elliptic regime of the plane-stress membrane, $\det Z_2 = 0$ in \eqref{eq:membraneImpedance} yields a nontrivial decaying mode with zero incremental edge traction and marks failure of the Agmon--Lopatinski--Shapiro complementing condition under biaxial tension. Along this neutral mode the second variation vanishes, which by itself does not rule out boundary quasiconvexity. When $Z_2$ has a negative eigenvalue, localizing the associated decaying field produces a negative second variation under dead loading and rules out boundary quasiconvexity of the reduced membrane energy as a function of the full in-plane deformation gradient at the loaded edge \cite{ball1984quasiconvexity,simpson1985complementing,simpson1987positivity,mielke1998quasiconvexity}. Separately, for the incompressible block in plane strain, the complementing condition fails at $\widehat{\Delta}_{\mathrm{comp,3D,12}} = 0$ in \eqref{eq:thickBlockLimit}.

In experiments, rigid grips constrain the incremental displacement of the loaded edge ($u_1 = u_2 = 0$, so the boundary trace integral \eqref{eq:loadedEdgeTrace} vanishes). With discrete-hook loading fixtures \cite{treloar1948stresses,batra2005}, the spacing between attachment points may limit the range of observable wavelengths. A direct test of this tensile edge mode would require a uniform nominal dead load and full-field displacement measurements along the loaded edge.

For the incompressible Mooney--Rivlin model with equal coefficients, the long- and short-wave limits of the neutral stretch are $\sqrt{5} \approx 2.2361$ and $\lambda_{\mathrm{HS,3D}} = 2.0934$ in plane strain \eqref{eq:thickStripDispersion}, and $s_\ast \approx 2.2251$ and $\lambda_{\mathrm{HS,2D}} = 2.0903$ in the plane-stress membrane \eqref{eq:thinStripDispersion}. On a finite strip the admissible wavenumbers along the loaded edge are $k_2 = m\pi/a_2$ with $m = 1, 2, \dots$. Section~\ref{sec:3dVerification} examines these instabilities in three-dimensional mixed finite-element calculations.

\FloatBarrier
\section{Three-dimensional mixed finite-element verification and the direct exponential hyper-Hooke Carroll model}
\label{sec:3dVerification}

The three-dimensional calculations examine necking in a quadratic Hencky bar, edge wrinkling on Mooney--Rivlin strips and the planar-tension stability conditions for the compressible direct exponential hyper-Hooke Carroll energy. For the strips, $\lambda=\lambda_1=x$ and $\lambda_2=y=1$, with $(S_1)_{11}=t_1^{\rm ps}$ and $(S_1)_{22}=t_2^{\rm ps}$.

\subsection{Three-dimensional boundary-value problems and mixed variational verification setup}
\label{sec:stripFormulation}

\begin{figure}[htbp]
\centering
\includegraphics[width=0.92\linewidth]{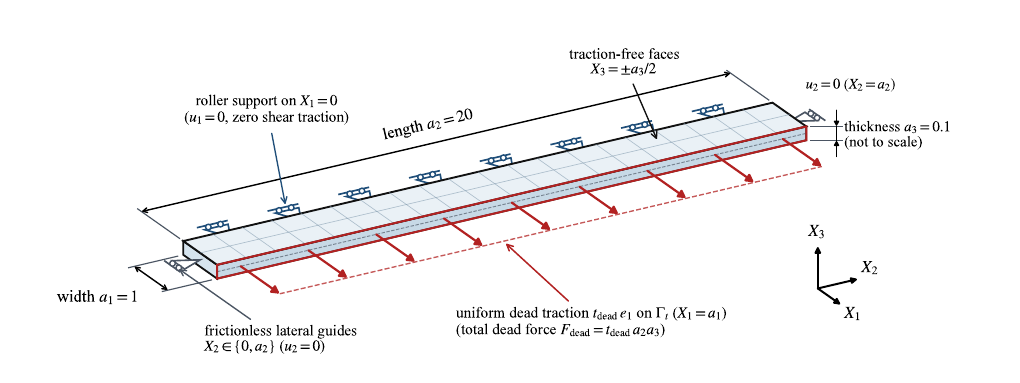}
\caption{Finite-element strip geometry: width $a_1 = 1$ along $X_1$, length $a_2 = 20$ along $X_2$, and thickness $a_3 = 0.1$ along $X_3$ (roller support $u_1 = 0$ on $X_1 = 0$, frictionless lateral guides $u_2 = 0$ on $X_2 \in \{0, a_2\}$, traction-free thickness faces $X_3 = \pm a_3/2$, and uniform nominal dead traction $t_{\mathrm{dead}}\,e_1$ with total dead force $F_{\mathrm{dead}} = t_{\mathrm{dead}}\,a_2 a_3$ on $\Gamma_t$ at $X_1 = a_1$).}
\label{fig:baaser_model_20}
\end{figure}

The benchmarks are a prismatic square bar under uniaxial tension (Section~\ref{sec:hencky3dNecking}) and the thin planar-tension strip of Fig.~\ref{fig:baaser_model_20}, occupying $\Omega_0 = [0, a_1] \times [0, a_2] \times [-a_3/2, a_3/2]$ with baseline dimensions $a_1 \times a_2 \times a_3 = 1 \times 20 \times 0.1$ (and $1 \times 40 \times 0.1$ in Section~\ref{sec:mrVerification}). The back face $X_1 = 0$ rests on rollers ($u_1 = 0$), the end guides $X_2 \in \{0, a_2\}$ impose $u_2 = 0$, the thickness faces $X_3 = \pm a_3/2$ remain traction-free, and the loaded face $\Gamma_t \colonequals \{a_1\} \times [0, a_2] \times [-a_3/2, a_3/2]$ carries the uniform dead-load nominal traction $t_{\mathrm{dead}}\,e_1$ (total force $F_{\mathrm{dead}} = t_{\mathrm{dead}}\,a_2 a_3$). On structured hexahedral meshes we employ a two-field Taylor--Hood $[Q_2]^3 \times Q_1$ discretization for the nearly incompressible quadratic Hencky bar (with exact spectral tangents) and for the Ciarlet--Geymonat compressible Mooney--Rivlin energy \cite{ciarlet1982lois} (via the exact Legendre transform of the volumetric penalty),
\begin{equation}
    W_{\mathrm{Mooney\text{--}Rivlin}}^{\mathrm{com}}(F)
    = c_1(I_1 - 3) + c_2(I_2 - 3) - (2c_1 + 4c_2)\log J + \frac{c_{\mathrm{vol}}}{4}\bigl(J^2 - 1 - 2\log J\bigr)\,,
    \label{eq:W_mr_com}
\end{equation}
with $\mu_0 = 2(c_1 + c_2)$, $c_{\mathrm{vol}} = \kappa_0 - \tfrac{2}{3}\mu_0 - 4c_2 > 0$, and $\kappa_0/\mu_0 = 10^3$, together with a three-field Hu--Washizu $[Q_2]^3 \times Q_1(\theta - 1) \times Q_1(p)$ discretization for the compressible direct exponential hyper-Hooke Carroll energy \eqref{eq:W_hh_com} of Section~\ref{sec:hyperHooke}:
\begin{equation}
    \Pi_h(u_h, \theta_h, p_h)
    = \int_{\Omega_0} \bigl[W_{\mathrm{Hu\text{--}Washizu}}(F, \theta_h) + p_h (J - \theta_h)\bigr]\,\mathrm{d}X
      - \int_{\Gamma_t} t_{\mathrm{dead}}\,\iprod{e_1, u_h}\,\mathrm{d}A\,,
    \qquad F = \id + \nabla_X u_h\,.
    \label{eq:huWashizu}
\end{equation}
We use three fields for the Carroll energy \eqref{eq:W_hh_com} of Section~\ref{sec:hyperHooke} because its volumetric completion $h_D(J)$ enters the exponential: $W_{\mathrm{Hu\text{--}Washizu}}(F,\theta_h)$ replaces $J$ by the independent volume ratio $\theta_h$ in $h_D$ and in the volumetric penalty $\Psi_{\mathrm{vol}}$, while the invariants $I_1(F) = \norm{F}^2$ and $K_2(F) = \sqrt{I_2(F)} = \norm{\Cof F}$ (Section~\ref{sec:whyConvexGred}) remain unsplit. Both half-thickness strips ($X_3 \in [0, a_3/2]$, $u_3 = 0$ at $X_3 = 0$) and full-thickness strips ($X_3 \in [-a_3/2, a_3/2]$, $u_3 = 0$ only along $X_1 = X_3 = 0$) are analyzed. All finite-element calculations in this section remain fully three-dimensional, with no a priori plane-stress reduction.

The traction-free condition $(S_1)_{33}=0$ determines the stationary thickness stretch $\lambda_3^\ast(\lambda_1,\lambda_2)$ locally where $W_{,\lambda_3\lambda_3}>0$. Evaluating the energy at this stretch gives the plane-stress reduced energy $W^{\mathrm{red}}(\lambda_1,\lambda_2)$. Its Hessian has entries $W_{,\lambda_i\lambda_j}-W_{,\lambda_i\lambda_3}W_{,\lambda_3\lambda_j}/W_{,\lambda_3\lambda_3}$ for $i,j\in\{1,2\}$. Thickness elimination leaves the in-plane shear moduli unchanged. The thin-sheet plane-stress complementing determinant $\Delta_{\mathrm{comp,2D}}$ is then obtained by replacing $\D^2\gred$ in \eqref{eq:surfaceComplementing} with $\D^2 W^{\mathrm{red}}$, whereas the thick-block plane-strain determinant $\Delta_{\mathrm{comp,3D,12}}$ evaluates the same formula on the uncondensed in-plane principal block $[W_{,\lambda_i\lambda_j}]_{i,j=1}^2$ ($\delta F_{33} = 0$). In the incompressible limit $\kappa_0/\mu_0 \to \infty$, $\Delta_{\mathrm{comp,2D}}$ converges directly to \eqref{eq:surfaceComplementing} while the normalized thick-block determinant $\widehat{\Delta}_{\mathrm{comp,3D,12}}^{\mathrm{com}} \colonequals \Delta_{\mathrm{comp,3D,12}}/\sqrt{W_{,\lambda_1\lambda_1} W_{,\lambda_2\lambda_2}}$ converges to \eqref{eq:thickBlockLimit}.

In the three-field discretization \eqref{eq:huWashizu}, the auxiliary saddle block $K_{\theta p} = \matrs{K_{\theta\theta} & -M_p \\ -M_p & 0}$ of the tangent stiffness matrix ($M_p \succ 0$ the $N_p \times N_p$ $Q_1$ mass matrix) has the Sylvester inertia $\operatorname{In}(K_{\theta p}) = (N_p, 0, N_p)$ for any symmetric $K_{\theta\theta}$, so the negative-eigenvalue count of the statically condensed displacement tangent $K_{\mathrm{cond}} = K_{uu} - K_{u,\theta p} K_{\theta p}^{-1} K_{u,\theta p}^T$ satisfies
\begin{equation}
    n_{\mathrm{neg,disp}} = n_{\mathrm{neg,total}}(K) - N_p\,.
    \label{eq:sylvesterInertia}
\end{equation}
Thus $n_{\mathrm{neg,disp}} = 0$ certifies strict linear stability of the discrete equilibrium, whereas $n_{\mathrm{neg,disp}} > 0$ signals at least one unstable displacement mode. The finite eigenvalues of the mixed problem $K\phi=\Lambda M_u\phi$, with $M_u=\diag(M_{uu},0)$, coincide with those of the condensed problem $K_{\mathrm{cond}}\phi_u=\Lambda M_{uu}\phi_u$, including multiplicities. This holds for both mixed discretizations. We solve the mixed system and trace the nonlinear branches by Riks arc-length continuation \cite{riks1979incremental}.

\subsection{Three-dimensional uniaxial necking of the quadratic Hencky solid}
\label{sec:hencky3dNecking}

The uniaxial benchmark uses a prismatic square bar $\Omega_{\mathrm{full}} = [-L_0/2, L_0/2] \times [-w_0/2, w_0/2]^2$ ($w_0 = 1$, $L_0/w_0 \in \{4, 6\}$, $\varphi(X) = X + u(X)$, outward unit normal $N$), discretized on the octant $[0, L_0/2] \times [0, w_0/2]^2$ with $S_1.N = 0$ laterally and a shear-free end $X_1 = L_0/2$. The quadratic Hencky energy $W_{\mathrm{Hencky}}(F) = \mu_0\norm{\dev_3\log U}^2 + \tfrac{\kappa_0}{2}(\log J)^2$ ($\dev_3 A \colonequals A - \tfrac{1}{3}(\tr A)\id$, $\kappa_0 = \lambda_{\mathrm{L},0} + \tfrac{2}{3}\mu_0$; $[Q_2]^3 \times Q_1$, exact spectral tangents) is compared with the modulus-matched Carroll model ($C/(2A) = 0.317$, \eqref{eq:huWashizu}) at $\mu_0 = 1\,\mathrm{MPa}$, $\kappa_0/\mu_0 = 10^3$ ($\nu_0 = 0.4995$).

The homogeneous quadratic Hencky bar loses dead-load stability at the Consid\`ere peak $\lambda_{\mathrm{dead}}=e\approx2.7183$ ($\tBiot^{1,{\rm uni}}=1.1033\,\mathrm{MPa}$). With sliding ends we prescribe $\bar\lambda_1\colonequals1+2u_1(L_0/2,\cdot)/L_0$. For aspect ratio $L_0/w_0=4$, both octant meshes ($20\times5\times5$ and $12\times3\times3$) give $\bar\lambda_{\mathrm{bif}}=2.7321$ for the first necking mode symmetric about $X_1=0$. For aspect ratio $6$, the $30\times5\times5$ mesh gives $2.7244$.

\begin{figure}[htbp]
    \centering
    \includegraphics[width=\linewidth]{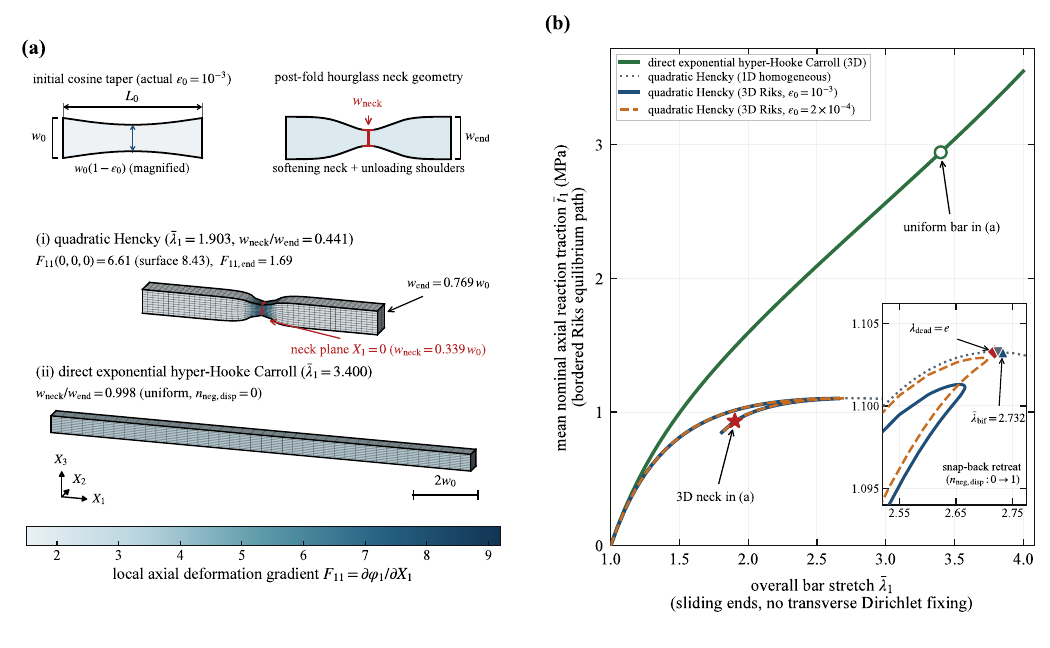}
    \caption{Three-dimensional uniaxial necking benchmark on a prismatic square bar ($4 \times 1 \times 1$, $20 \times 5 \times 5$ octant mesh, $\mu_0 = 1\,\mathrm{MPa}$, $\kappa_0/\mu_0 = 10^3$, traction-free lateral faces). (a) Top: half-cosine reference waist taper $w(X_1) = w_0[1 - \epsilon_0\cos(\pi X_1/L_0)]$ (magnified) and post-fold hourglass neck geometry ($w_{\mathrm{neck}}$ in red, $w_{\mathrm{end}}$ in black). Bottom: deformed bars colored by $F_{11} = \partial\varphi_1/\partial X_1$; the quadratic Hencky bar on the snap-back branch at $\bar{\lambda}_1 = 1.903$ ($w_{\mathrm{neck}}/w_{\mathrm{end}} = 0.441$) and the matched direct exponential hyper-Hooke Carroll bar ($C/(2A) = 0.317$) at $\bar{\lambda}_1 = 3.400$ ($w_{\mathrm{neck}}/w_{\mathrm{end}} = 0.998$). (b) Mean nominal axial reaction traction $\bar{t}_1$ versus overall bar stretch $\bar{\lambda}_1$: homogeneous Hencky curve peaking at $\lambda_{\mathrm{dead}} = e \approx 2.7183$, bifurcation at $\bar{\lambda}_{\mathrm{bif}} = 2.7321$, and bordered Riks snap-back paths for $\epsilon_0 = 10^{-3}$ and $2 \times 10^{-4}$ with folds at $\bar{\lambda}_1 = 2.6659$ and $2.7059$ (inset), against the monotone Carroll response. See Supplementary Video~1.}
    \label{fig:s3_hencky_3d_necking}
\end{figure}

To place the neck at the symmetry plane $X_1 = 0$, we impose the half-cosine reference waist taper $X_i \mapsto X_i\bigl[1 - \epsilon_0\cos(\pi X_1/L_0)\bigr]$ ($i \in \{2,3\}$, $\epsilon_0 \in \{10^{-3}, 2 \times 10^{-4}\}$), which narrows the mid-span width to $w_0(1 - \epsilon_0)$ and leaves the end width unchanged (Fig.~\ref{fig:s3_hencky_3d_necking}a). Bordered Riks arc-length continuation \cite{riks1979incremental} of the sliding-end mean nominal axial reaction traction $\bar{t}_1 \colonequals w_0^{-2}\int_{X_1 = L_0/2}(S_1)_{11}\,\mathrm{d}A$ passes the flat peak ($\bar{t}_1 = 1.1013\,\mathrm{MPa}$ at $\bar{\lambda}_1 = 2.6576$ for $\epsilon_0 = 10^{-3}$) and reaches the displacement fold at $\bar{\lambda}_{\mathrm{fold}} = 2.6659$ ($2.7059$ for $\epsilon_0 = 2 \times 10^{-4}$), where $n_{\mathrm{neg,disp}}$ from \eqref{eq:sylvesterInertia} jumps from $0$ to $1$. Once the neck passes the nominal stress peak, it lengthens under falling traction while the wider shoulders unload and shorten. Their shortening exceeds the extension of the neck, so the overall stretch decreases along the snap-back branch (Fig.~\ref{fig:s3_hencky_3d_necking} and Supplementary Video~1). The matched direct exponential hyper-Hooke Carroll bar with the same taper $\epsilon_0 = 10^{-3}$ extends monotonically up to $\bar{\lambda}_1 = 4.0$ ($\bar{t}_1 = 3.551\,\mathrm{MPa}$) with $n_{\mathrm{neg,disp}} = 0$ and $\max\abs{w_{\mathrm{neck}}/w_{\mathrm{end}} - 1} = 1.9 \times 10^{-3}$ (Fig.~\ref{fig:s3_hencky_3d_necking}).

\subsection{In-plane wrinkling onset and post-bifurcation of Mooney--Rivlin strips}
\label{sec:mrVerification}

We first locate the onset of wrinkling, then follow the finite-amplitude branches and order their energies at a fixed dead load, compare the computed energies with the crude global lower bound derived in Appendix~\ref{app:globalLowerBound}, and test direct three-dimensional minimization and stability on the full strip.

\begin{figure}[htbp]
\centering
\includegraphics[width=\linewidth]{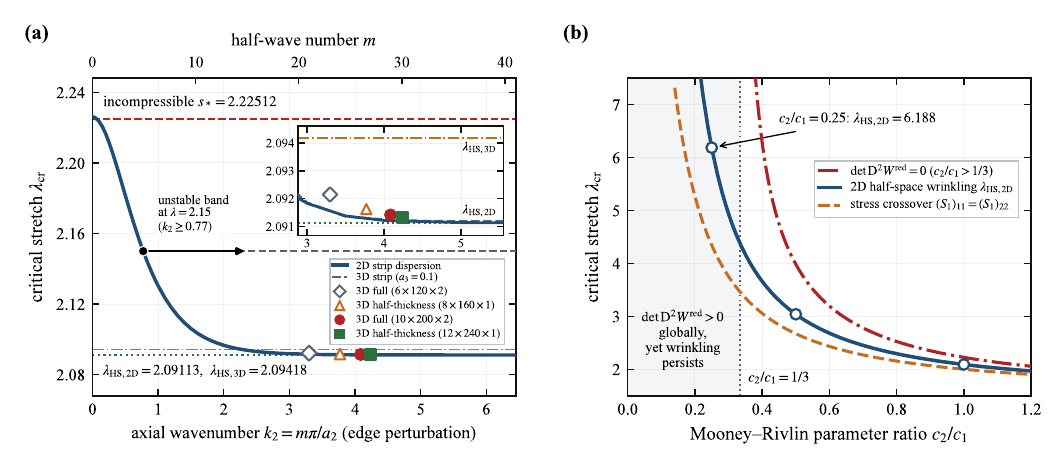}
\caption{Finite-strip neutral curves, three-dimensional finite-element onset estimates, and material-parameter stability phase diagram for Ciarlet--Geymonat compressible Mooney--Rivlin strips ($\kappa_0/\mu_0 = 10^3$). (a)~Critical dead-load stretch $\lambda_{\mathrm{cr}}$ versus wavenumber along the loaded edge $k_2 = m\pi/a_2$ (top axis: half-wave number $m$ for $a_1 = 1$, $a_2 = 20$) at $c_1 = c_2 = 1\,\mathrm{MPa}$. The compressible membrane neutral curve descends from the homogeneous singularity $\det\D^2 W^{\mathrm{red}} = 0$ ($\lambda = 2.2260$) to the half-space limit $\lambda_{\mathrm{HS,2D}} = 2.0911$, below the plane-strain limit $\lambda_{\mathrm{HS,3D}} = 2.0942$; the horizontal reference marks the incompressible root $s_\ast = 2.2251$, and the horizontal slice at $\lambda = 2.15$ marks the unstable membrane band $k_2 a_1 > 0.774$ ($m \ge 5$). The inset compares the four mixed finite-element onset brackets of Table~\ref{tab:mr_mesh_convergence} (plotted at $k_2 = m_{\mathrm{hi}}\pi/a_2$) against the dashed periodic finite-thickness ($a_3 = 0.1$) curve. (b)~Stability phase diagram in the $(c_2/c_1, \lambda_{\mathrm{cr}})$ plane showing the nominal stress crossover $(S_1)_{11} = (S_1)_{22}$, the half-space neutral curve $\lambda_{\mathrm{HS,2D}}$, and the homogeneous membrane boundary $\det\D^2 W^{\mathrm{red}} = 0$ (approaching $\det\D^2\gred = 0$, $c_2/c_1 > 1/3$, as $\kappa_0/\mu_0 \to \infty$), with open circles at $c_2/c_1 \in \{0.25, 0.50, 1.00\}$. In the shaded band $0 < c_2/c_1 \le 1/3$, $\det\D^2\gred(\lambda,1) > 0$ holds for all $\lambda > 1$ while dead-load in-plane wrinkling persists; in the incompressible neo-Hookean limit $c_2/c_1 = 0$, neither stress crossover nor a tensile loaded-edge neutral mode occurs in either two-dimensional reduction.}
\label{fig:s5_1}
\end{figure}

\paragraph[Onset of wrinkling.]{Onset of wrinkling.}
Figure~\ref{fig:s5_1} shows the dispersion curves and the stability diagram for Ciarlet--Geymonat compressible Mooney--Rivlin strips at $\kappa_0/\mu_0=10^3$. With equal coefficients the compressible membrane curve descends from $2.22605$ to $2.09113$. At thickness $a_3=0.1$ the two lowest periodic samples, at $k_2a_1=5.0$ and $5.5$, both give $\lambda_{\mathrm{cr}}\approx2.09119$ within a stretch resolution of $3.48\times10^{-7}$. They correspond to $k_2a_2/\pi\approx31.8$ and $35.0$ for $a_2/a_1=20$.

The guided strip admits only integer half-wave numbers. The first neutral harmonic is $m=25$ on the $10\times200\times2$ full-thickness mesh and $m=27$ on the $12\times240\times1$ half-thickness mesh, with wavelengths $1.60a_1$ and $1.48a_1$, respectively. The two onset estimates differ by less than $10^{-4}$ in stretch and both precede the compressible membrane singularity. For the compressible plane-stress membrane model in Fig.~\ref{fig:s5_1}a, the unstable range at $\lambda=2.15$ is $k_2 a_1 > k_{\min} a_1 \approx 0.774$ ($m\ge5$ for $a_2/a_1=20$), and $k_{\min} a_1$ tends to zero at the compressible membrane singularity $\lambda=2.22605$.

Across the $(c_2/c_1, \lambda_{\mathrm{cr}})$ plane (Fig.~\ref{fig:s5_1}b), for the incompressible reduced energy, homogeneous membrane loss of convexity ($\det\D^2\gred(\lambda,1) = 0$) occurs only for $c_2/c_1 > 1/3$, matching the boundary case $c_2/c_1 = 1/3$ in Appendix~\ref{app:adina}. At $\kappa_0/\mu_0 = 10^3$, the compressible neutral curve $\det\D^2 W^{\mathrm{red}} = 0$ tracks this limit across the plotted range. For weak second-invariant weights $0 < c_2/c_1 \le 1/3$, however, $\det\D^2\gred(\lambda,1) > 0$ holds for all $\lambda > 1$, yet the transverse nominal stress $(S_1)_{22} \sim 2\.c_2\.\lambda^2$ still overtakes the axial stress $(S_1)_{11} \sim 2\.(c_1 + c_2)\.\lambda$ at finite stretch. At $c_2/c_1 = 0.25$ and $\kappa_0/\mu_0 = 10^3$, principal nominal stress crossover ($(S_1)_{11} = (S_1)_{22}$) occurs at $\lambda = 4.34475$ and precedes thin-sheet dead-load in-plane wrinkling at $\lambda_{\mathrm{HS,2D}} = 6.18774$ (slightly above the incompressible values $4.34417$ and $6.18683$ in Section~\ref{sec:thinSheetDispersion}). In the incompressible neo-Hookean limit $c_2 = 0$, no nominal stress crossover occurs along planar tension and neither two-dimensional reduction admits a tensile loaded-edge neutral mode.

We resolve each harmonic by imposing a phase shift of $m\pi/N_2$ per axial element and check the negative eigenvalue count using \eqref{eq:sylvesterInertia}. On both meshes with $N_2=200$, $m=25$ reaches neutrality about $1.83\times10^{-7}$ in stretch before $m=26$. At the upper bracket endpoint on the full $10\times200\times2$ mesh, three eigenvalues are negative and the lowest belongs to $m=26$. All twelve lowest modes there are edge wrinkles with in-plane displacement fraction $E_{xy}/E_{\mathrm{tot}}\colonequals\int_{\Omega_0}(\phi_{u,1}^2+\phi_{u,2}^2)\,\mathrm{d}X/\int_{\Omega_0}\norm{\phi_u}^2\,\mathrm{d}X\ge0.999994$, indicating that over $99.999\%$ of the modal displacement norm lies in the $(X_1,X_2)$ plane with negligible out-of-plane deflection.

\begin{table}[htbp]
\centering
\caption{Mixed finite-element onset estimates and Riks continuation for Ciarlet--Geymonat compressible Mooney--Rivlin strips ($[Q_2]^3\times Q_1$, $c_1=c_2=1\,\mathrm{MPa}$, $\kappa_0/\mu_0=10^3$, $a_1\times a_2\times a_3=1\times20\times0.1$). The reported $\lambda_{\mathrm{cr}}$ is the onset bracket midpoint and $t_{\mathrm{cr}}=(S_1)_{11}(\lambda_{\mathrm{cr}})$. The harmonic $m_{\mathrm{cr}}$ reaches neutrality first. The harmonic $m_{\mathrm{hi}}$ dominates the lowest mode at the upper endpoint.}
\label{tab:mr_mesh_convergence}
\footnotesize
\setlength{\tabcolsep}{4.0pt}
\begin{tabular}{lrrrrrrrrr}
\toprule
mesh (thickness) & DOFs & $\lambda_{\mathrm{cr}}$ & \begin{tabular}[c]{@{}r@{}}$t_{\mathrm{cr}}$\\{}[MPa]\end{tabular} & $m_{\mathrm{hi}}$ & $m_{\mathrm{cr}}$ & Riks seed $m$ & \begin{tabular}[c]{@{}r@{}}$t_{\mathrm{fold}}$\\{}[MPa]\end{tabular} & $\max \bar{\lambda}_1$ & $\max A_{u_1}$ \\
\midrule
$6\times 120\times 1$ (half)  & $29{,}891$  & $2.0922$ & $7.9311$ & $21$ & $21$ & ---  & --- & --- & --- \\
$6\times 120\times 2$ (full)  & $49{,}536$  & $2.0922$ & $7.9311$ & $21$ & $21$ & $21$ & $7.714$ & $2.433$ & $1.580$ \\
$8\times 160\times 1$ (half)  & $52{,}011$  & $2.0916$ & $7.9287$ & $24$ & $24$ & $24$ & $7.767$ & $2.427$ & $0.419$ \\
$10\times 200\times 1$ (half) & $80{,}211$  & $2.0914$ & $7.9278$ & $26$ & $25$ & ---  & --- & --- & --- \\
$10\times 200\times 2$ (full) & $132{,}948$ & $2.0914$ & $7.9277$ & $26$ & $25$ & $25$ & $7.746$ & $2.382$ & $0.377$ \\
$12\times 240\times 1$ (half) & $114{,}491$ & $2.0913$ & $7.9273$ & $27$ & $27$ & $27$ & $7.867$ & $2.121$ & $0.152$ \\
$12\times 240\times 1$ (half)$^\dagger$ & $114{,}491$ & $2.0913$ & $7.9273$ & $27$ & $27$ & $24$ & $7.811$ & $2.244$ & $0.151$ \\
\bottomrule
\end{tabular}\\[0.45em]
\parbox{\linewidth}{\raggedright\scriptsize $^\dagger$The second continuation on this mesh uses seed $m=24$. Across all rows, $\min E_{xy}/E_{\mathrm{tot}} \ge 0.999994$ (evaluated over the lowest $12$ modes in rows~1--5, six in row~6, and ten in row~7). The fold traction $t_{\mathrm{fold}}$ is the minimum along the subcritical branch. Equation \eqref{eq:meanLoadedEdgeStretch} defines $\bar{\lambda}_1$, and $A_{u_1}\colonequals\max_{X_2\in[0,a_2]}\abs{u_1(a_1,X_2,a_3/2)-(\bar{\lambda}_1-1)a_1}$ is the loaded-edge normal wrinkle amplitude.}
\end{table}
Doubling $a_2$ from $20$ to $40$ at fixed element size nearly doubles the first neutral count ($25$ to $51$ and $27$ to $54$), with changes in onset stretch below $3\times10^{-6}$. Finite thickness adds transverse contraction stiffness of order $(k_2a_3)^2$. A higher-order cross-section calculation gives a minimum $\lambda_{\mathrm{cr}}\approx2.09117$ at $k_2^\ast a_1=5.3448$, corresponding to $34.03$ half-waves at $a_2/a_1=20$. The full $10\times200\times2$ and half $12\times240\times1$ onset estimates exceed this minimum by $2.51\times10^{-4}$ and $1.54\times10^{-4}$, respectively.

\begin{figure}[htbp]
\centering
\includegraphics[width=\linewidth]{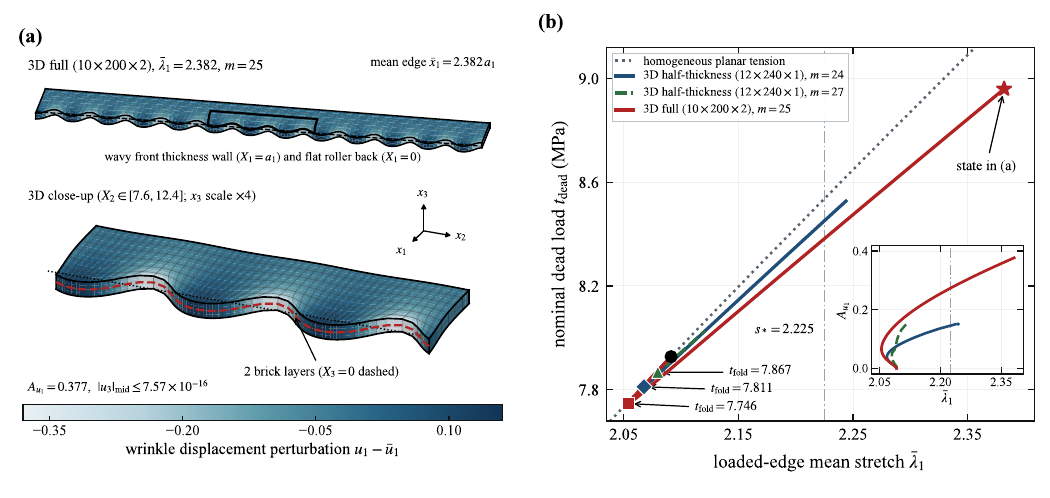}
\caption{Edge wrinkles and post-bifurcation paths of a Ciarlet--Geymonat compressible Mooney--Rivlin strip ($c_1=c_2=1\,\mathrm{MPa}$, $\kappa_0/\mu_0=10^3$, $a_3=0.1$). (a) Full-thickness $10\times200\times2$ strip on the $m=25$ branch at $\bar{\lambda}_1=2.382$. Color shows $u_1-(\bar{\lambda}_1-1)X_1$. The lower panel magnifies the thickness over the deformed axial interval $[7.6,12.4]$. Here $A_{u_1}=0.377$ and the maximum absolute midplane deflection is $7.57\times10^{-16}$ or less. (b) Traction versus mean stretch for the homogeneous path and the branches seeded by $m=24$ and $27$ on the $12\times240\times1$ mesh and by $m=25$ on the $10\times200\times2$ mesh. The folds occur at $7.811$, $7.867$ and $7.746\,\mathrm{MPa}$, respectively. The state in (a) is reached at $t_{\mathrm{dead}}=8.9596\,\mathrm{MPa}$. The inset shows wrinkle amplitude versus mean stretch.}
\label{fig:s5_2}
\end{figure}

\paragraph[Finite-amplitude continuation and energy ordering.]{Finite-amplitude continuation and energy ordering.}
We parameterize the wrinkled branches by the loaded-edge mean stretch. Per unit reference volume, the external work increment equals the nominal traction times the increment of this stretch \eqref{eq:huWashizu}.
\begin{equation}
    \bar{\lambda}_1 \colonequals 1 + \frac{1}{a_1 a_2 a_3}\int_{X_1 = a_1} u_1(a_1, X_2, X_3)\,\mathrm{d}A
    = \frac{1}{\abs{\Omega_0}}\int_{\Omega_0} F_{11}(X)\,\mathrm{d}X\,,
    \label{eq:meanLoadedEdgeStretch}
\end{equation}
The second equality follows from $u_1=0$ at $X_1=0$ by the divergence theorem. The interior near the roller stays nearly homogeneous as the loaded edge wrinkles (Figs.~\ref{Wrinkle_Profile} and~\ref{fig:s5_2}a). The three branches in Fig.~\ref{fig:s5_2}b fold and then stiffen. The full-thickness branch with $m=25$ passes smoothly through the two homogeneous membrane singularity values, $2.22512$ for the incompressible model and $2.22605$ for the compressible model. The midplane deflection is negligible on this branch (Supplementary Video~2).

\begin{figure}[htbp]
\centering
\includegraphics[width=0.96\linewidth]{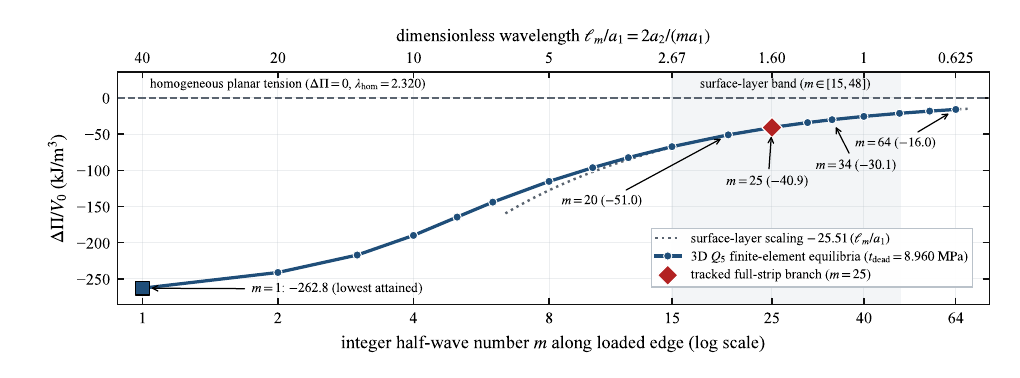}
\caption{Total potential energy change per unit reference volume $\Delta\Pi / V_0$ relative to homogeneous planar tension ($\Delta\Pi = 0$, $\lambda_{\mathrm{hom}} = 2.320$) across $18$ converged three-dimensional quintic ($Q_5$) pure-displacement finite-element wrinkled equilibria ($m = 1$ to $64$, relative nodal force residuals below $10^{-9}$) for the Ciarlet--Geymonat compressible Mooney--Rivlin strip \eqref{eq:W_mr_com} ($c_1 = c_2 = 1\,\mathrm{MPa}$, $\kappa_0/\mu_0 = 10^3$, $a_1 \times a_2 \times a_3 = 1 \times 20 \times 0.1$) at dead load $t_{\mathrm{dead}} = 8.9596\,\mathrm{MPa}$. The top axis gives the dimensionless wavelength $\ell_m / a_1 = 2a_2/(m a_1)$. The red diamond marks the tracked $m = 25$ full-strip branch of Fig.~\ref{fig:s5_2}a ($\Delta\Pi / V_0 = -40.9\,\mathrm{kJ/m^3}$); the dotted curve shows the surface-layer scaling $-25.51\,(\ell_m / a_1)\,\mathrm{kJ/m^3}$ across $m \in [15, 48]$ (shaded). For $m < 10$ the wrinkled zone reaches the back roller, slowing the linear growth while the total potential energy continues to decrease monotonically down to $-262.8\,\mathrm{kJ/m^3}$ at $m = 1$.}
\label{fig:s5_wavelength_energy}
\end{figure}

Arc-length continuation follows a single short-wave branch from onset and does not compare wavelengths at fixed load. We therefore compare energies at the dead load of Fig.~\ref{fig:s5_2}a, $t_{\mathrm{dead}} = 8.959595\,\mathrm{MPa}$ (rounded below to $8.9596\,\mathrm{MPa}$, $\lambda_{\mathrm{hom}} = 2.320$). By \eqref{eq:meanLoadedEdgeStretch}, the potential energy is $\Pi(\varphi) = \int_{\Omega_0}\bigl[W(F) - t_{\mathrm{dead}}(F_{11} - 1)\bigr]\,\mathrm{d}X$, and we report $\Delta\Pi(\varphi)/V_0 \colonequals \bigl[\Pi(\varphi) - \Pi(\varphi_{\mathrm{hom}})\bigr]/V_0$ relative to homogeneous planar tension $\varphi_{\mathrm{hom}}$, with $V_0 \colonequals \abs{\Omega_0}$. The tracked $m = 25$ equilibrium gives $-39.6\,\mathrm{kJ/m^3}$ on $[Q_2]^3 \times Q_1$ and $-40.9\,\mathrm{kJ/m^3}$ with quintic ($Q_5$) pure-displacement elements. Across $18$ converged $Q_5$ equilibria of \eqref{eq:W_mr_com} from $m = 64$ to $m = 1$ (relative nodal force residuals below $10^{-9}$), longer wavelengths $\ell_m = 2a_2/m$ penetrate deeper into the strip and lower $\Delta\Pi/V_0$ monotonically (Fig.~\ref{fig:s5_wavelength_energy}). Over $15 \le m \le 48$, $A_{u_1}/\ell_m \approx 0.238$ and $-\Delta\Pi/V_0 \approx 25.51\,(\ell_m/a_1)\,\mathrm{kJ/m^3}$. For $m < 10$ the wrinkled zone reaches the back roller, and $\Delta\Pi/V_0$ decreases further to $-262.8\,\mathrm{kJ/m^3}$ at $m = 1$.

\begin{figure}[p]
\centering
\includegraphics[width=0.98\linewidth]{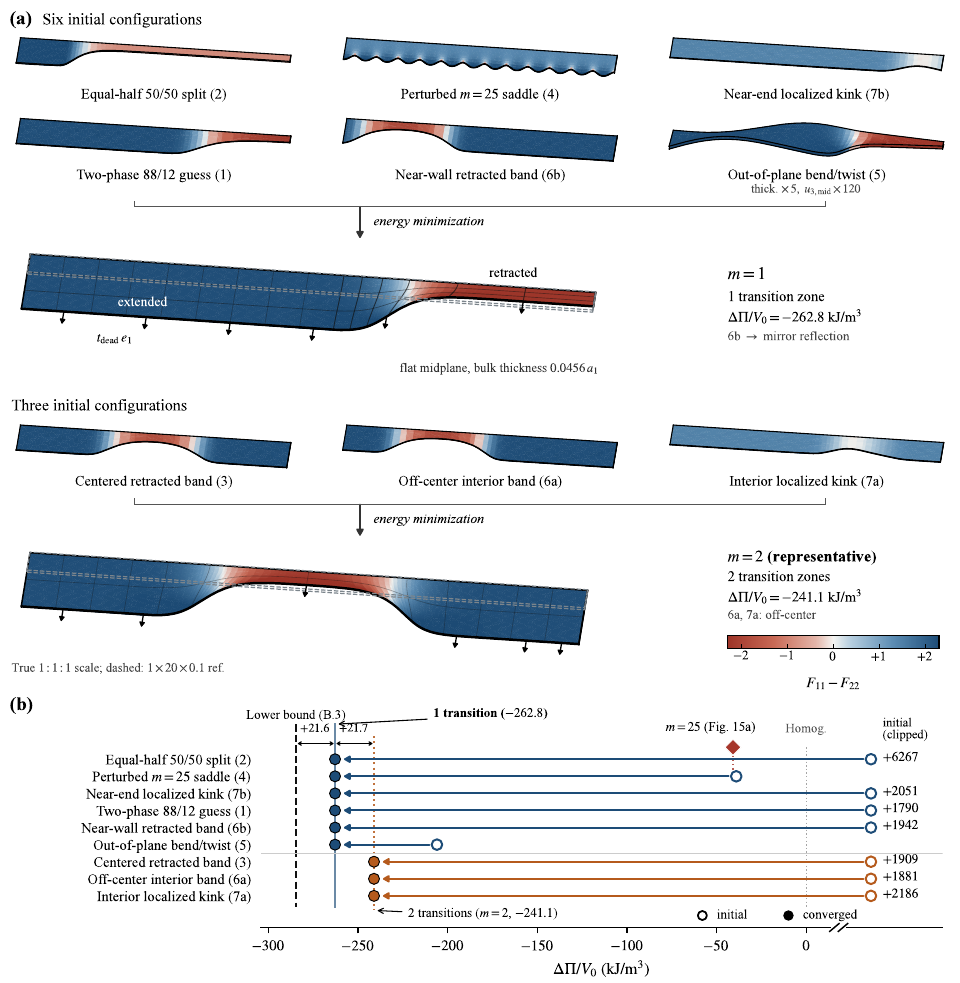}
\caption{Direct three-dimensional energy minimization for the unconstrained Ciarlet--Geymonat compressible Mooney--Rivlin strip \eqref{eq:W_mr_com} at $t_{\mathrm{dead}} = 8.9596\,\mathrm{MPa}$ ($c_1 = c_2 = 1\,\mathrm{MPa}$, $\kappa_0/\mu_0 = 10^3$, $a_1 \times a_2 \times a_3 = 1 \times 20 \times 0.1$). (a)~Vertical summary mapping all nine three-dimensional initial configurations (arrows denote numerical energy minimization from different initial guesses, not evolution in time) to the two converged equilibrium classes ($6 \times 48 \times 1$ $Q_5$ solids at true $1{:}1{:}1$ scale colored by $F_{11} - F_{22}$ against the dashed $1 \times 20 \times 0.1$ reference box). Top group: five independent initializations (1, 2, 4, 6b, 7b) plus the out-of-plane stability perturbation~(5) (shown with thickness magnified $5\times$ and midplane deflection $u_{3,\mathrm{mid}} \times 120$ for visibility) converge to the planar single-transition $m = 1$ state ($\Delta\Pi/V_0 = -262.79\,\mathrm{kJ/m^3}$; run~6b converges to its mirror reflection along $e_2$). Deformed material lines on the $m = 1$ top face trace the smooth in-plane shear transition; both bulk phases thin uniformly to $F_{33} = 0.456$ (thickness $0.0456\,a_1$) with a flat midplane. Ideal zero-interface diagonal projection \eqref{eq:leverRuleDef} gives deformed $e_2$-length fractions $f_A = 65.2\%$ extended and $1 - f_A = 34.8\%$ retracted, whereas the computed $m = 1$ midline divided at $F_{11} = F_{22}$ gives $67.4\%$ extended and $1 - 13.487/20 \approx 32.6\%$ retracted. Bottom group: the three interior double-transition seeds (3, 6a, 7a) converge near $\Delta\Pi/V_0 = -241.1\,\mathrm{kJ/m^3}$ (represented by centered $m = 2$ from~(3) at $-241.07\,\mathrm{kJ/m^3}$; runs~6a and~7a yield off-center two-transition states). (b)~Start-to-end potential-energy changes across all nine runs in the same top-to-bottom order as~(a) (synthetic initial energies above $+20\,\mathrm{kJ/m^3}$ appear to the right of the axis break with their rounded initial values). Vertical reference lines mark the relative pointwise lower bound $\Delta\pi_{\mathrm{inf}} = -284.4\,\mathrm{kJ/m^3}$ from \eqref{eq:pointwiseLowerBound}, the single-transition ($-262.8\,\mathrm{kJ/m^3}$) and two-transition ($-241.1\,\mathrm{kJ/m^3}$) levels separated by nearly equal steps of $+21.6$ and $+21.7\,\mathrm{kJ/m^3}$, the $m = 25$ branch of Fig.~\ref{fig:s5_2}a ($-40.9\,\mathrm{kJ/m^3}$, red diamond), and homogeneous planar tension ($0$). See Supplementary Video~3.}
\label{fig:s5_global_minimizer}
\end{figure}

\paragraph[Direct three-dimensional minimization and stability.]{\normalcolor Direct three-dimensional minimization and stability.}
The computed $m = 1$ strip consists of an extended region ($F_{11} > F_{22}$) and a retracted region ($F_{11} < F_{22}$) joined by a single smooth shear transition layer. At $t_{\mathrm{dead}} = 8.9596\,\mathrm{MPa}$, the crude lower bound \eqref{eq:pointwiseLowerBound} of Appendix~\ref{app:globalLowerBound} lies at $\Delta\pi_{\mathrm{inf}} \approx -284.36\,\mathrm{kJ/m^3}$ relative to homogeneous planar tension. It corresponds to two homogeneous regions without a transition layer, the extended one occupying $f_A^0 \approx 88.3\%$ of the reference volume \eqref{eq:leverRuleRef} and $f_A \approx 65.2\%$ of the deformed length along $e_2$ \eqref{eq:leverRuleDef}. To search for further equilibria and test their stability, we minimize the potential energy of the full-thickness strip from nine initial deformations in seven families, using $Q_5$ elements and trust-region Newton iterations without assuming symmetry or periodicity (Fig.~\ref{fig:s5_global_minimizer}a,b). Six runs (1, 2, 4, 5, 6b, 7b), including run~5 with a $0.1\,a_3$ out-of-plane perturbation, converge to the same planar single-transition $m = 1$ state up to $e_2$-reflection. Its energy on the refined $6 \times 48 \times 1$ mesh is $\Delta\Pi/V_0 = -262.79\,\mathrm{kJ/m^3}$, or $92.4\%$ of the largest decrease permitted by the lower bound. This value was checked at quadrature order $15$ and on a two-layer $4 \times 32 \times 2$ mesh. The shear layer is $2.12\,a_1$ wide along $X_2$, measured between the $5\%$ and $95\%$ levels of $F_{11} - F_{22}$ on the midline, consistent with the exclusion of sharp equilibrium shear bands in Appendix~\ref{app:globalLowerBound}. Both regions thin uniformly to $F_{33} = 0.456$ (thickness $0.0456\,a_1$). The midline crossing $F_{11} = F_{22}$ lies at $88.2\%$ of the reference length ($X_2 = 17.638\,a_1$) and $67.4\%$ of the deformed length ($x_2 = 13.487\,a_1$), close to $f_A^0$ and $f_A$. The three runs started with an interior band (3, 6a, 7a) converge to two-transition states near $-241.1\,\mathrm{kJ/m^3}$ ($-241.07\,\mathrm{kJ/m^3}$ for the centered $m = 2$ state). The excess above $\Delta\pi_{\mathrm{inf}}$ is $43.29\,\mathrm{kJ/m^3}$ for two transitions and $21.58\,\mathrm{kJ/m^3}$ for one, a ratio of $2.006$, so each shear layer carries nearly the same energy. The centered $m = 2$ band is almost free to shift along $e_2$: the corresponding eigenvalue drops from $3.22 \times 10^{-2}$ to $1.94 \times 10^{-6}\,\mathrm{MPa}/a_1^2$ under in-plane mesh refinement.

The $m = 1$ state is stable in the discretized problem: on the $6 \times 48 \times 1$ $Q_5$ mesh its tangent stiffness is positive definite over all $132{,}659$ independent admissible displacement increments, as verified by Cholesky factorization. The lowest in-plane and flexural eigenvalues of $K v = \Lambda M_{uu} v$ (consistent mass, zero-mean $v_{h,3}$) are $\Lambda_1 = +0.132$ and $\Lambda_2 = +0.288\,\mathrm{MPa}/a_1^2$. Both in-plane principal Cauchy stresses are tensile throughout the strip, with a minimum of $4.02\,\mathrm{MPa}$, and run~5 returns to a flat midplane ($\max\abs{u_3}_{X_3=0} \le 5.5 \times 10^{-9}$). By contrast, the $m = 25$ equilibrium, repeated periodically across the strip, is unstable. On the $18 \times 300 \times 4$ $Q_5$ mesh (quadrature order $17$), two $K$-orthogonal coarsening perturbations give Rayleigh quotients $-0.0218$ and $-0.0450\,\mathrm{MPa}/a_1^2$, so its Morse index is at least two. In run~4, a perturbed $m = 25$ state on a $2 \times 50 \times 1$ full-strip mesh relaxes to the $m = 1$ state with monotonically decreasing potential energy (Fig.~\ref{fig:s5_global_minimizer}a,b).

The single-transition $m = 1$ state is therefore a local minimizer of the discretized problem and has the lowest potential energy among the equilibria found. The corresponding state may well be a global minimizer for the continuum strip, but a proof remains open. Appendix~\ref{app:globalLowerBound} proves that a global minimizer exists and that no admissible deformation attains $\Delta\pi_{\mathrm{inf}}$. The computed trial field gives
\[
    \Delta\pi_{\mathrm{inf}} < \min_\varphi \frac{\Delta\Pi(\varphi)}{V_0} \le -262.78\,\mathrm{kJ/m^3}\,,
\]
where $\Delta\pi_{\mathrm{inf}} \approx -284.36\,\mathrm{kJ/m^3}$ and the computed energy $-262.79\,\mathrm{kJ/m^3}$ is rounded upward.

Two-phase coexistence requires distinct minimizers of $W - t_{\mathrm{dead}}(F_{11} + F_{22})$. For any incompressible isotropic material whose reduced energy $\gred$ is globally strictly convex on $\Rp^2$, such splitting is excluded: planar tension satisfies $t_1^{\rm ps} > t_2^{\rm ps} > 0$ for every $x_0 > 1$. Setting the constant lateral traction in \eqref{eq:lateralTractionIdentity} to $t_{\mathrm{lat}} = t_2^{\rm ps}(x_0, 1)$ and restricting the infimum in \eqref{eq:pointwiseLowerBound} to $\det F = 1$, we see from von Neumann's trace inequality that homogeneous planar tension is the unique global minimizer (up to constant $e_3$-translations) at every realized dead load $t_{\mathrm{dead}} = t_1^{\rm ps}(x_0, 1)$. For the incompressible direct exponential hyper-Hooke Carroll model with $C \le 2A$, this holds for all $t_{\mathrm{dead}} > 0$.

\FloatBarrier

\subsection{Dead-load planar-tension stability of the direct exponential hyper-Hooke Carroll model}
\label{sec:hyperHooke}

\looseness=-1
This subsection extends the reduced-energy convexity analysis of Section~\ref{sec:whyConvexGred} to the compressible direct exponential hyper-Hooke Carroll energy \cite{carroll2011strain,bai2026hyperhooke,bai2026carroll} and uses $C\le2A$, $a_D>0$ and $b_D\ge0$ to establish nominal stress ordering in planar tension. For a deformation gradient $F \in \GLp(3)$ with $I_1 = \norm{F}^2$, $I_2 = \norm{\Cof F}^2$, $K_2 = \sqrt{I_2}$, and $J = \det F > 0$, the compressible direct exponential hyper-Hooke Carroll energy is given by
\begin{equation}
\begin{aligned}
    W_{k,D}^{\mathrm{com}}(F) &= \frac{1}{k}\bigl(e^{k \. Q_D(F)} - 1\bigr) + \Psi_{\mathrm{vol}}(J)\,, \qquad
    Q_D(F) = A I_1 + B I_1^4 + C K_2 + h_D(J)\,, \\
    h_D(J) &= \left(A + \frac{C}{\sqrt{3}}\right)\left(\frac{3}{J} + J - 7\right) + B(135 - 216 J) + D\left(J + \frac{1}{J} - 2\right), \\
    \Psi_{\mathrm{vol}}(J) &= \frac{\kappa_{\mathrm{add}}}{2 a_{\mathrm{vol}}}\left(e^{a_{\mathrm{vol}}(\log J)^2} - 1\right),
\end{aligned}
\label{eq:W_hh_com}
\end{equation}
understood in the continuous limit $Q_D(F) + \Psi_{\mathrm{vol}}(J)$ as $k \to 0^+$. Here $k \ge 0$ denotes the inverse-stress exponential stiffening parameter, $a_{\mathrm{vol}} > 0$ is dimensionless, and $A > 0$, $B, C, \kappa_{\mathrm{add}} \ge 0$, and $D$ carry stress units. The volumetric completion $h_D(J)$ enforces a zero-energy, stress-free reference state ($Q_D(\id) = 0$, $\D_F Q_D(\id) = 0$), while $\Psi_{\mathrm{vol}}(J)$ adjusts compressibility independently, yielding infinitesimal shear and bulk moduli $\mu_0 = 2A + 216B + C/\sqrt{3}$ and $\kappa_0 = \tfrac{16}{3}(A + C/\sqrt{3}) + 360B + 2D + \kappa_{\mathrm{add}}$.

In the incompressible plane-stress limit ($J = 1$, $(S_1)_{33} = 0$, $\gred(x,y) = \bigl(e^{k \. Q_{\rm red}(x,y)} - 1\bigr)/k$ with $Q_{\rm red}$ from Section~\ref{sec:whyConvexGred}), differentiating along planar tension $(\lambda, 1)$ ($\lambda > 1$) yields $(S_1)_{11} - (S_1)_{22} = e^{k \. Q_{\rm red}}(1 - \lambda^{-2})(\lambda + \lambda^{-1} - 1)\bigl[2A + 8B I_1^3 - C\,\varrho(\lambda)\bigr]$ with $\varrho(\lambda) \colonequals (\lambda^2 - \lambda - \lambda^{-1})/\bigl[(\lambda + \lambda^{-1} - 1)\sqrt{\lambda^2 + 1 + \lambda^{-2}}\bigr] < 1$. Hence $C \le 2A$ ensures $(S_1)_{11} > (S_1)_{22} > 0$, while \eqref{eq:hh_core_convexity_bound}--\eqref{eq:hh_outer_convexity_chain} yield $\D^2\gred \in \Sym^{++}(2)$ on $\Rp^2$ and exclude all three tensile instabilities by Section~\ref{sec:unifiedConvexity} (whereas for $B = 0$ and $C > 2A$, the stresses cross at $\varrho(\lambda_\ast) = 2A/C$ and \eqref{eq:surfaceComplementing} vanishes at finite stretch).

For the compressible model \eqref{eq:W_hh_com}, write $Q_D = G + h_D(J)$ with $G \colonequals A I_1 + B I_1^4 + C K_2$ and $h_D(J) = a_D/J + b_D J + \mathrm{const}$, where $a_D \colonequals 3(A + C/\sqrt{3}) + D > 0$ and $b_D \colonequals A + C/\sqrt{3} - 216 B + D \ge 0$. Under these bounds, both $h_D$ and $\Psi_{\mathrm{vol}}$ are convex in $\log J$. Writing $K_2 = \norm{(\lambda_2\lambda_3, \lambda_3\lambda_1, \lambda_1\lambda_2)}$ in principal stretches, convexity of the Euclidean norm and Sylvester's criterion yield $\D^2 K_2 \succeq [(1-\delta_{ij})\lambda_i\lambda_j/K_2]_{ij} \succ -\id_3$, so $\D^2 G \succ 0$ whenever $C \le 2A$. Along $(\lambda, 1, \lambda_3)$ with $\lambda > 1$, the energy is coercive and strictly convex in $\log\lambda_3$ with $W_{,\lambda_3} > 0$ at $\lambda_3 = 1$. The traction-free condition $(S_1)_{33} = W_{,\lambda_3} = 0$ therefore fixes a unique thickness stretch $\lambda_3 \in (0,1)$ and forces the volumetric derivative to be negative,
\begin{equation*}
    J\bigl(e^{kQ_D} h_D'(J) + \Psi_{\mathrm{vol}}'(J)\bigr) = -e^{kQ_D}\lambda_3 G_{,\lambda_3} < 0\,.
\end{equation*}
Differentiating \eqref{eq:W_hh_com} through $\log J$ with $k \ge 0$ and dropping the positive semidefinite rank-one gradient terms leaves this negative factor multiplying $\D^2\log J = -\diag(\lambda_i^{-2}) \prec 0$, whence
\begin{equation*}
    \D^2 W \succeq e^{kQ_D}\bigl(\D^2 G - \lambda_3 G_{,\lambda_3}\,\D^2\log J\bigr) \succeq e^{kQ_D}\D^2 G \succ 0\,.
\end{equation*}
Eliminating the thickness increment at $(S_1)_{33} = 0$ via the Schur complement of Section~\ref{sec:stripFormulation} gives $\D^2 W^{\mathrm{red}} \succ\nobreak 0$. Permutation symmetry and strict convexity of $G$ then yield $(S_1)_{11} > (S_1)_{22} > (S_1)_{33} = 0$.

\begin{figure}[htbp]
\centering
\includegraphics[width=\linewidth]{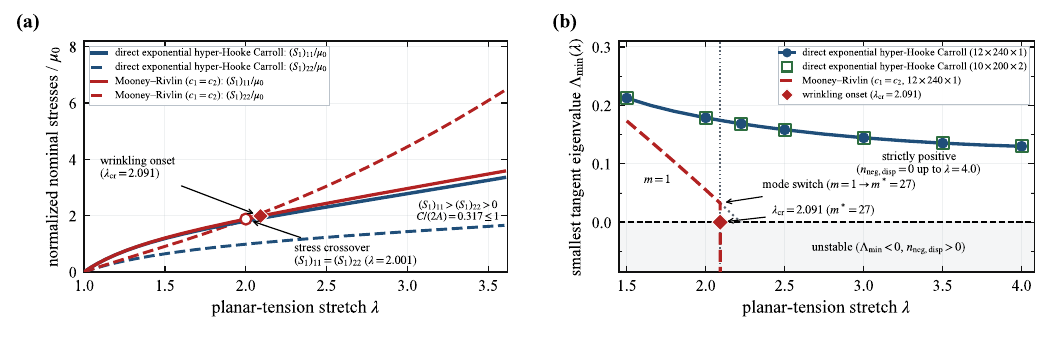}
\caption{Principal nominal stress mechanism ($C \le 2A$) and three-dimensional dead-load stability of the direct exponential hyper-Hooke Carroll model. (a) Normalized principal nominal stresses $(S_1)_{11}/\mu_0$ (solid) and $(S_1)_{22}/\mu_0$ (dashed) versus $\lambda$ ($\kappa_0/\mu_0 = 10^3$): equal-parameter Ciarlet--Geymonat Mooney--Rivlin crosses at $\lambda = 2.001$ and wrinkles at $\lambda_{\mathrm{cr}} = 2.091$, whereas the Carroll model (Treloar calibration, $C/(2A) = 0.317$) keeps $(S_1)_{11} > (S_1)_{22} > 0$. (b) Smallest displacement tangent eigenvalue $\Lambda_{\min}(\lambda)$ of the modulus-matched Carroll strip ($\mu_0 = 4\,\mathrm{MPa}$, $12\times 240\times 1$ and $10\times 200\times 2$ meshes, $n_{\mathrm{neg,disp}} = 0$), against the $12\times240\times1$ half-thickness Mooney--Rivlin strip. The arrow compares sampled modes. Here $m^\ast=27$ is the first neutral harmonic ($\lambda_{\mathrm{cr}}\approx 2.091$).}
\label{fig:s5_3}
\end{figure}

Figure~\ref{fig:s5_3}a and Table~\ref{tab:analytic_comparison} quantify this mechanism. Both physical calibrations of the direct exponential hyper-Hooke Carroll energy \cite{bai2026carroll} (Treloar rubber, $C/(2A) = 0.317$; silicone rubber, $C/(2A) = 0.470$) lie inside $C < 2A$ and show $(S_1)_{11}/(S_1)_{22} > 1.76$, positive complementing determinants, no finite-strip dispersion roots for $k_2 \in [0.05, 30]$ and $\lambda \in [1.02, 6.0]$, and positive three-dimensional Stroh surface impedance \cite{stroh1962steady} for all propagation angles in the $(X_2, X_3)$ plane. Probes with $B = 0$ and $C/(2A) \in \{0.50, 0.90, 0.99, 1.50, 3.00\}$ show the change across the bound: $C/(2A) \le 0.99$ remains wrinkling-free in the sampled range. The probes with $C/(2A) = 1.50$ and $3.00$ undergo stress crossover followed by thin-sheet wrinkling (at $C/(2A) = 1.50$, $\Delta_{\mathrm{comp,2D}}$ vanishes at $\lambda_{\mathrm{HS,2D}} = 3.3382$ while $\widehat{\Delta}_{\mathrm{comp,3D,12}}^{\mathrm{com}} = 3.5687 > 0$).

\begin{table}[htbp]
\centering
\caption{Analytical planar-tension stability thresholds across Ciarlet--Geymonat compressible Mooney--Rivlin calibrations ($\kappa_0/\mu_0 = 10^3$, compared against the incompressible limits \eqref{eq:surfaceComplementing} and \eqref{eq:thickBlockLimit} in the text), physical direct exponential hyper-Hooke Carroll calibrations, and theoretical $B = 0$ probes ($\mu_0 = 4\,\mathrm{MPa}$, $\kappa_0/\mu_0 = 10^3$). Dash (---) indicates no root in $\lambda \in [1.01, 10.0]$. The stress ratio column lists $(S_1)_{11}/(S_1)_{22}$ at $\lambda = 2.225$ for Mooney--Rivlin and $\min_{\lambda \in [1.01, 6.0]} (S_1)_{11}/(S_1)_{22}$ for the direct exponential hyper-Hooke Carroll cases.}
\label{tab:analytic_comparison}
\footnotesize
\setlength{\tabcolsep}{3.4pt}
\begin{tabular}{lrrrrrrrr}
\toprule
model calibration & \begin{tabular}[c]{@{}r@{}}$\mu_0$\\{}[MPa]\end{tabular} & $\kappa_0/\mu_0$ & \begin{tabular}[c]{@{}r@{}}$2A - C$\\{}[MPa]\end{tabular} & $\lambda_{(S_1)_{11}=(S_1)_{22}}$ & $\lambda_{\mathrm{HS,2D}}$ & $\lambda_{\mathrm{HS,3D}}$ & $\lambda_{\det\D^2 W^{\mathrm{red}}=0}$ & $(S_1)_{11}/(S_1)_{22}$ \\
\midrule
Mooney--Rivlin ($c_2/c_1 = 0.00$) & $2.00$ & $1000$ & --- & --- & --- & --- & --- & $2.675$ \\
Mooney--Rivlin ($c_2/c_1 = 0.25$) & $2.50$ & $1000$ & --- & $4.3448$ & $6.1877$ & $9.8105$ & --- & $1.495$ \\
Mooney--Rivlin ($c_2/c_1 = 0.50$) & $3.00$ & $1000$ & --- & $2.6725$ & $3.0405$ & $3.2350$ & $3.9868$ & $1.155$ \\
Mooney--Rivlin ($c_2/c_1 = 1.00$) & $4.00$ & $1000$ & --- & $2.0008$ & $2.0911$ & $2.0942$ & $2.2260$ & $0.899$ \\
\midrule
\multicolumn{9}{l}{\emph{Direct exponential hyper-Hooke Carroll (physical calibrations)}} \\
Treloar (unscaled) & $0.355$ & $4775$ & $+0.205$ & --- & --- & --- & --- & $1.827$ \\
Treloar ($\mu_0 = 4$, $\kappa_{\mathrm{add}} > 0$) & $4.00$ & $1000$ & $+2.310$ & --- & --- & --- & --- & $1.828$ \\
Treloar ($\mu_0 = 4$, $\kappa_{\mathrm{add}} = 0$) & $4.00$ & $1000$ & $+2.310$ & --- & --- & --- & --- & $1.828$ \\
Silicone (unscaled) & $0.312$ & $5432$ & $+0.122$ & --- & --- & --- & --- & $1.768$ \\
\midrule
\multicolumn{9}{l}{\emph{Direct exponential hyper-Hooke Carroll ($B = 0$ theoretical probes)}} \\
probe $B=0$, $C/(2A) = 0.50$ & $4.00$ & $1000$ & $+1.552$ & --- & --- & --- & --- & $1.596$ \\
probe $B=0$, $C/(2A) = 0.90$ & $4.00$ & $1000$ & $+0.263$ & --- & --- & --- & --- & $1.119$ \\
probe $B=0$, $C/(2A) = 0.99$ & $4.00$ & $1000$ & $+0.026$ & --- & --- & --- & --- & $1.046$ \\
probe $B=0$, $C/(2A) = 1.50$ & $4.00$ & $1000$ & $-1.072$ & $2.5667$ & $3.3382$ & --- & $6.5797$ & $0.779$ \\
probe $B=0$, $C/(2A) = 3.00$ & $4.00$ & $1000$ & $-2.928$ & $1.8391$ & $1.8867$ & $1.8917$ & $1.9591$ & $0.491$ \\
\bottomrule
\end{tabular}
\end{table}

The smallest displacement eigenvalue on both Carroll meshes stays positive at the seven tested stretches through $\lambda=4.0$ (Fig.~\ref{fig:s5_3}b). For the matched Treloar calibration ($\mu_0 = 4\,\mathrm{MPa}$, $\kappa_0/\mu_0 = 10^3$; $(S_1)_{11}/(S_1)_{22} = 1.877$ at $\lambda = 2.5$), across $\lambda \in \{1.5, 2.0, 2.225, 2.5, 3.0, 3.5, 4.0\}$ equation \eqref{eq:sylvesterInertia} gives $n_{\mathrm{neg,disp}} = 0$ and $\Lambda_{\min} \in [0.1298, 0.2124]$, agreeing to six digits on $12\times 240\times 1$ and $10\times 200\times 2$ ($\Lambda_{\min} \in [0.0115, 0.0149]$ at $\mu_0 = 0.3549\,\mathrm{MPa}$). Four perturbations $\delta t = 10^{-3} t_{\mathrm{dead}} \cos(m\pi X_2/a_2)$ at $\lambda \in \{2.5, 3.0\}$, $m \in \{6, 24\}$ ($A_{u_1} \in [7.2 \times 10^{-4}, 2.6 \times 10^{-3}]$) return to flat after removal ($A_{u_1} \le 2.03 \times 10^{-14}$).

\FloatBarrier

\section{Conclusion}
\label{sec:conclusion}

Global strict convexity of the plane-stress reduced energy $\gred(x,y)$ on $\Rp^2$ provides a direct criterion for selecting physically admissible incompressible elastic strain-energy functions. Unlike pointwise material stability conditions such as Legendre--Hadamard ellipticity and TSTS-M$^{++}$, which constrain only one material point, global convexity of $\gred$ is a structural stability property linking cross-sectional area reduction, dead-load reference tractions, and global stretch coupling across $\Rp^2$. Global positive definiteness $\D^2\gred \in \Sym^{++}(2)$ simultaneously ensures strict monotonicity and global injectivity of the active Biot stress along all three classical Treloar deformation modes and excludes uniaxial Consid\`ere necking, equibiaxial Treloar--Kearsley bifurcation, and tensile in-plane dead-load planar-tension wrinkling across all wavenumbers. Global strict convexity of $\gred$ on $\Rp^2$ is incompatible with tension--compression symmetry $W(F) = W(F^{-1})$ for any objective isotropic incompressible strain energy, and likewise excludes uniaxial Cauchy-stress antisymmetry. Positive-weight Ogden models with all exponents $\alpha_n\ge 1$ have strictly convex reduced energies. For multi-term elastomer calibrations with negative or sub-linear exponents convexity depends on the coefficients. The silicone-rubber calibration loses positive definiteness of the Hessian $\D^2\gred$ of the reduced energy, while cancellation between powers leaves only a small positive margin in Ogden's 1972 Treloar fit.

Turning to the boundary-value instabilities, the closed-form dispersion relations and three-dimensional mixed finite-element calculations in Sections~\ref{sec:analyticalBifurcation}--\ref{sec:3dVerification} distinguish a change of sign in the symmetric shear stiffness from the onset of wrinkling. Whenever $\D^2\gred(x,1)$ is positive definite, in-plane wrinkling requires $t_2^{\rm ps}>t_1^{\rm ps}$. For equal Mooney--Rivlin coefficients the stresses cross at $x=2$ and the membrane surface determinant first vanishes at $x=2.09028$. For $0<c_2/c_1\le1/3$ $\D^2\gred(x,1)$ stays positive definite along planar tension, yet the loaded edge can wrinkle. The finite-thickness modes near onset are predominantly in-plane. Beyond onset under dead loading, equilibrium loses uniqueness to a family of wrinkled branches with distinct total potential energies, all lower than that of homogeneous stretching and decreasing monotonically with wavelength across the eighteen equilibria computed at $t_{\mathrm{dead}} = 8.9596\,\mathrm{MPa}$ down to $m = 1$. At this load the single-transition $m = 1$ state is the lowest-energy equilibrium found and a local minimizer of the discretized problem, whereas the periodically repeated $m = 25$ equilibrium is a saddle point. The $m = 1$ state attains $92.4\%$ of the maximum energy drop permitted by the crude lower bound \eqref{eq:pointwiseLowerBound} in Appendix~\ref{app:globalLowerBound}. The corresponding state may well be a global minimizer for the continuum strip, but a proof remains open. The logarithmically convex quadratic Hencky solid undergoes three-dimensional post-Consid\`ere hourglass necking. By contrast, the Carroll-based direct exponential hyper-Hooke formulation guarantees global strict convexity of $\gred$ structurally via the linear inequality $C \le 2A$ ($A > 0$, $B, C, k \ge 0$) in the incompressible model and preserves planar-tension nominal stress ordering and surface stability in its compressible extension under two linear volumetric bounds (Section~\ref{sec:hyperHooke}), alongside its separate polyconvexity and TSTS-M$^{++}$ conditions in \cite{bai2026hyperhooke,xie2026polyconvex,bai2026carroll}.

These analytical and numerical results support a model-selection principle based on Occam's razor. If two isotropic incompressible strain-energy functions reproduce Treloar's classical uniaxial, equibiaxial, and planar-tension data equally well, parsimony favors the one that does not admit the Treloar--Kearsley instability or related biaxial stretch-reversal pathologies \cite{voss2026tk,ciambella2026stable}. Those benchmark datasets come exclusively from homogeneous, symmetric deformations, so they provide no information on whether asymmetric dead-load equilibria exist. The Treloar--Kearsley instability is therefore an additional qualitative prediction dictated solely by the chosen functional form of the strain energy, and dependence on $I_2$ does not force it, as shown by the square-root cofactor Carroll model under $C \le 2A$. Retaining a strain-energy function that predicts spontaneous symmetry breaking without experimental necessity introduces an unsupported constitutive assumption.

Moreover, an equibiaxially loaded elastomeric sheet possesses other well-understood ways of leaving the homogeneous symmetric state without invoking that assumption. Under force control, localized axisymmetric necking can develop once material stiffening no longer compensates cross-sectional thinning. For the class of strain energies studied by \citet{Fu_TK}, the critical stretch for axisymmetric necking lies above the Treloar--Kearsley threshold yet below the load limit point, whereas under displacement control the Treloar--Kearsley mode is suppressed while localized necking appears instead. Surface wrinkles and creases can also arise under compression or growth \cite{benamar2005growth,benamar2025wrinkles}. In a test with discrete hooks, local compression can occur between adjacent attachments. The tensile edge mode studied here also exists under uniform dead loading. The membrane analysis in Section~\ref{sec:analyticalBifurcation} predicts strictly in-plane wrinkling under tensile dead loads. In the three-dimensional calculations of Section~\ref{sec:3dVerification}, the corresponding modes are predominantly in-plane. A symmetry-breaking deformation pattern is therefore possible without out-of-plane deflection and without the Treloar--Kearsley mechanism. Localized necking, in-plane or boundary-induced wrinkling, minor loading imperfections, and inelastic effects (such as Mullins softening, viscoelastic effects, and permanent set) can each produce apparently unequal principal stretches.

The classical experimental reports commonly cited for the Treloar--Kearsley instability (Treloar's equibiaxial sheet experiment \cite{treloar1948stresses} and subsequent dead-load biaxial tests such as Batra, M\"uller, and Strehlow \cite{batra2005}) rely on discrete edge-hook loading attachments and lack full-field thickness and out-of-plane displacement tracking, and therefore do not rule out those competing mechanisms (localized necking, in-plane or edge-induced wrinkling, discrete loading imperfections, or Mullins softening). Absent reliable contrary evidence, the more parsimonious constitutive choice is an energy satisfying global planar Biot monotonicity ($\D^2\gred \in \Sym^{++}(2)$ on $\Rp^2$) and predicting a unique, stable homogeneous response across uniaxial, equibiaxial, and planar-tension dead loading. Within the hyper-Hooke framework \cite{bai2026hyperhooke,xie2026polyconvex,bai2026carroll,neff2024hauptproblem_slides}, global strict convexity of $\gred$ provides a route to polyconvex, TSTS-M$^{++}$, and planar-stress dead-load-stable hyperelastic energies. Testing whether purely tensile in-plane wrinkling occurs in elastomers calls for high-precision planar-tension and equibiaxial tests on nearly elastic rubbers under constant nominal tractions with full-field three-dimensional displacement measurement to distinguish localized necking, edge wrinkling, and loading imperfections from Treloar--Kearsley bifurcation. A planar-tension test of a homogeneous isotropic elastomer must extend beyond the predicted stress crossover to the surface threshold. If the loaded edge remains flat there, this would weigh against a model predicting wrinkling under those test conditions and support the more parsimonious choice of a globally strictly convex reduced energy. Conversely, observing such a wrinkle under uniform tensile tractions would provide a test of the symmetric shear mechanism in Section~\ref{sec:thinSheetDispersion}.

\section*{Acknowledgments}

The idea for this paper grew out of a prolonged discussion between Afshin Anssari-Benam and Patrizio Neff on the meaning of requiring $\gred$ to be convex, starting in November~2024. Kai Zhang was supported by the National Natural Science Foundation of China (No.~12372173) and the Natural Science Foundation of Shanghai (No.~23ZR1468600).

\section*{Supplementary material\hfill{\normalfont\normalsize\url{https://doi.org/10.5281/zenodo.25815031}}}
\addcontentsline{toc}{section}{\texorpdfstring{Supplementary material}{Supplementary material}}

\textbf{Supplementary Video~1: Snap-back necking of a quadratic Hencky bar}\newline \texttt{hencky\_snapback\_necking\_riks.mp4}. The tapered bar passes through the load peak and the displacement fold before snap-back (Fig.~\ref{fig:s3_hencky_3d_necking}).

\textbf{Supplementary Video~2: In-plane loaded-edge wrinkling of a Mooney--Rivlin strip under dead-load planar tension}\newline \texttt{mr\_planar\_tension\_wrinkling\_deadload.mp4}. The full-thickness strip passes through stress crossover at $\lambda=2.001$ and wrinkles at $\lambda_{\mathrm{cr}}=2.0914$. The 25-half-wave branch then folds and stiffens (Fig.~\ref{fig:s5_2}).

\textbf{Supplementary Video~3: Direct three-dimensional energy minimization of a Mooney--Rivlin strip under dead-load planar tension}\newline \texttt{planar\_tension\_3d\_minimization\_1080p.mp4}. Side-by-side numerical energy-minimization trajectories (not physical time evolution) for all nine three-dimensional initial configurations of Fig.~\ref{fig:s5_global_minimizer}: six relax to the planar single-transition $m = 1$ state and three interior-band initializations converge to two-transition states.

\FloatBarrier
\appendix
\begingroup
\footnotesize
\section{\texorpdfstring{Analytical congruence of the ADINA$^{\rm TM}$ stability indicators}{Analytical congruence of the ADINA TM stability indicators}}
\label{app:adina}

This appendix derives the exact matrix congruence connecting the ADINA$^{\rm TM}$ material stability formulation \cite[Section~3.8.8, pp.~546--552]{ADINA2012} to the Hessian $\D^2\gred(x,y)$ of the plane-stress reduced energy summarized in Section~\ref{sec:ADINA}, and evaluates the three incompressible benchmark materials presented in ADINA$^{\rm TM}$--Bentley Communities knowledge-base article KB0115733.\footnote{\raggedright See \url{https://bentleysystems.service-now.com/community?id=kb_article&sysparm_article=KB0115733}, accessed on 29/12/2026.\par}

In \cite[Section~3.8.8, pp.~546--552]{ADINA2012}, the ADINA$^{\rm TM}$ material stability check examines homogeneous principal stretches under prescribed nominal tractions $R_i$ in logarithmic strain coordinates $e_i = \log\lambda_i$ subject to $\sum_{i=1}^3 e_i = 0$. Writing $\Phi(e) \colonequals g(e^{e_1}, e^{e_2}, e^{e_3})$, equilibrium reads $\Phi_{,i} + m = R_i\lambda_i$ with hydrostatic Lagrange multiplier $m$, so differentiating at fixed load yields the stiffness matrix $(\mathbf{KEE})_{ij} = \Phi_{,ij} - R_i\lambda_i\delta_{ij}$. Projecting $\mathbf{KEE}$ onto the two-dimensional subspace of isochoric logarithmic increments $\sum_{i=1}^3 \Delta e_i = 0$ eliminates the multiplier increment; letting the orthonormal columns of $\mathbf A$ span this subspace, denoting its first two rows by $\mathbf B$, and setting $\Lambda = \diag(x,y)$, we have
\begin{equation}
 \mathbf A=\matr{2/\sqrt6&0\\-1/\sqrt6&1/\sqrt2\\-1/\sqrt6&-1/\sqrt2},\quad
 \mathbf B=\matr{2/\sqrt6&0\\-1/\sqrt6&1/\sqrt2},\quad
 \mathbf B\mathbf B^{\mathsf T}=\frac13\matr{2&-1\\-1&2}.
\end{equation}
Eliminating $z = (xy)^{-1}$ yields the dead-load potential $\Pi(x,y) = \gred(x,y) - R_1 x - R_2 y - R_3 z$ (up to an additive constant), whose second derivative in $(e_1, e_2)$ at equilibrium ($\D\Pi = 0$) is $\Lambda\D^2\Pi\,\Lambda$ by the chain rule. Since $\Lambda\D^2 z\,\Lambda = z(\mathbf B\mathbf B^{\mathsf T})^{-1}$, projecting onto the columns of $\mathbf A$ yields the exact identity
\begin{equation}
 \mathbf{KYY}_{2\times2}=\mathbf A^{\mathsf T}\mathbf{KEE}\,\mathbf A
 =\mathbf B^{\mathsf T}\Lambda\,\D^2\gred(x,y)\,\Lambda\mathbf B-\frac{R_3}{xy}\id_2 .
 \label{eq:adina_congruence}
\end{equation}
Under plane stress ($R_3 = 0$), equation \eqref{eq:adina_congruence} becomes a strict matrix congruence between $\mathbf{KYY}_{2\times2}$ and $\D^2\gred(x,y)$: both matrices share the same Sylvester inertia, so whenever both isochoric increments are retained, $\lambda_{\min}(\mathbf{KYY}_{2\times2}) > 0$ holds if and only if $\D^2\gred(x,y) \in \Sym^{++}(2)$, even though the individual eigenvalue magnitudes depend on the choice of strain coordinates.

\textbf{Along the equibiaxial path} ($x = y = s$), the matrix $\mathbf B\mathbf B^{\mathsf T}$ has eigenvalues $1$ and $1/3$ along the in-plane antisymmetric unit logarithmic increment $(1,-1,0)^T/\sqrt{2}$ and the symmetric increment $(1,1,-2)^T/\sqrt{6}$, respectively, so the two eigenvalues of $\mathbf{KYY}_{2\times2}$ take the explicit form
\begin{equation}
 \lambda_{\mathrm{TK}}^{\mathrm{ADINA}}=s^2\omega_{\mathrm{TK}}(s),\qquad
 \lambda_{\mathrm{sym}}^{\mathrm{ADINA}}=\tfrac13s^2\omega_{\mathrm{rad}}(s).
 \label{eq:adina_biax_eigs}
\end{equation}
The smaller of the two defines the equibiaxial ADINA$^{\rm TM}$ indicator. For the incompressible Mooney--Rivlin energy ($c_1, c_2 \ge 0$, $c_1 + c_2 > 0$), direct differentiation yields
\begin{equation}
 \begin{aligned}
 \lambda_{\mathrm{TK}}^{\mathrm{ADINA}}&=2c_1(s^2+s^{-4})+2c_2(3s^{-2}-s^4),\qquad
 \lambda_{\mathrm{sym}}^{\mathrm{ADINA}}=\tfrac23c_1(s^2+5s^{-4})+2c_2(s^{-2}+s^4),\\
 \lambda_{\mathrm{sym}}^{\mathrm{ADINA}}-\lambda_{\mathrm{TK}}^{\mathrm{ADINA}}
 &=\frac{4(s^6-1)}{3s^4}(3c_2s^2-c_1).
 \end{aligned}
 \label{eq:adina_branch_diff}
\end{equation}
\begin{figure}[htbp]
    \centering
    \includegraphics[width=\linewidth]{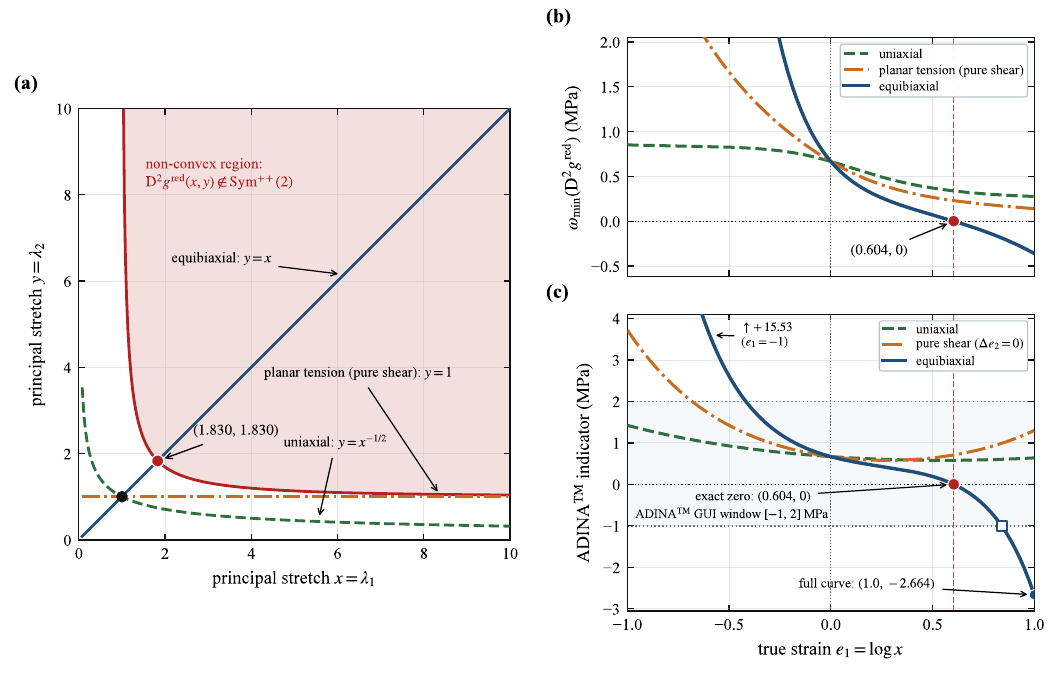}
    \caption[Quantitative comparison of the ADINA stability check and the positive definiteness of $\D^2\gred(x,y)$ for the Mooney--Rivlin model.]{%
    Incompressible Mooney--Rivlin model with $c_1 = 1/8\,\mathrm{MPa}$ and $c_2 = 1/24\,\mathrm{MPa}$ \cite[Section~3.8.8]{ADINA2012}. (a) Positive-definiteness domain of $\D^2\gred(x,y)$: the equibiaxial path enters the shaded non-positive-definite region at $(1.830, 1.830)$, whereas the uniaxial and planar-tension paths remain inside the positive-definite domain throughout. (b) Minimum eigenvalue of $\D^2\gred$ versus $e_1 = \log x$. (c) Analytical ADINA$^{\rm TM}$ stability indicators from \eqref{eq:adina_congruence}--\eqref{eq:adina_ps_1dof}, showing the entire negative equibiaxial branch (including the portion below $-1\,\mathrm{MPa}$ for $e_1 > 0.840$); dotted lines delimit the original $[-1, 2]\,\mathrm{MPa}$ display window, and the arrow marks the off-scale compressive value at $e_1 = -1$.}
    \label{Afshin_ADINACheckPlot_Example2}
\end{figure}

\textbf{Along the uniaxial path} ($y = z = x^{-1/2}$), interchanging axes $2$ and $3$ leaves the first column of $\mathbf A$ invariant and reverses the second, diagonalizing $\mathbf{KYY}_{2\times2}$; setting $h(x) = \gred(x, x^{-1/2})$ and using $\gred_{,y}(x, x^{-1/2}) = 0$, the axial and transverse eigenvalues for the incompressible Mooney--Rivlin solid read
\begin{equation}
 \begin{aligned}
 \lambda_\parallel&=\tfrac23x^2 h''(x)=\tfrac43c_1(x^2+2x^{-1})+4c_2x^{-2},\qquad
 \lambda_\perp=\tfrac12y^2\gred_{,yy}=4(c_1/x+c_2x),\\
 \lambda_\parallel-\lambda_\perp&=\frac{4(x^3-1)}{3x^2}(c_1x-3c_2).
 \end{aligned}
 \label{eq:adina_uniaxial}
\end{equation}
In uniaxial loading $\lambda_\parallel$ and $\lambda_\perp$ stay strictly positive for all $x > 0$; for $c_1, c_2 > 0$ the smaller one is $\lambda_\parallel$ between $1$ and $3c_2/c_1$ and $\lambda_\perp$ outside this interval. In equibiaxial loading instability is always triggered by the antisymmetric Treloar--Kearsley branch $\lambda_{\mathrm{TK}}^{\mathrm{ADINA}}$ crossing zero, while the symmetric branch $\lambda_{\mathrm{sym}}^{\mathrm{ADINA}}$ is smaller only between $1$ and $\sqrt{c_1/(3c_2)}$; at the ratio $c_2/c_1 = 1/3$ of ADINA$^{\rm TM}$--Bentley KB0115733 neither path switches branches.

\textbf{In planar tension (pure shear)}, however, the ADINA$^{\rm TM}$ check constrains the transverse logarithmic increment to $\Delta e_2 = 0$ \cite[Section~3.8.8.4, pp.~550--551]{ADINA2012}, leaving only the single unit direction $(1,0,-1)^T/\sqrt{2}$ (up to sign) and reducing the stability indicator for the incompressible Mooney--Rivlin energy to
\begin{equation}
 KYY_{11}^{\rm ps}=\tfrac12 x^2\gred_{,xx}(x,1)
 =(c_1+c_2)(x^2+3x^{-2})>0 .
 \label{eq:adina_ps_1dof}
\end{equation}
Because this one-dimensional projection locks out transverse increments, it misses the homogeneous planar-tension singularity entirely: for $c_1 = c_2 = 1\,\mathrm{MPa}$, the constrained indicator remains $11.1141\,\mathrm{MPa}$ at $s_\ast = 2.22512$, where the unrestricted two-dimensional minimum eigenvalue vanishes along a null vector carrying a non-zero transverse component. At the earlier thin-sheet surface wrinkling threshold $x = 2.09028$, the constrained and unrestricted indicators are still positive at $10.1118$ and $0.7435\,\mathrm{MPa}$, respectively, and for $0 < c_2/c_1 \le 1/3$ the unrestricted homogeneous matrix stays positive definite for every $x > 0$, showing that loaded-edge wrinkling is a non-homogeneous boundary-layer instability beyond the reach of any homogeneous material check (Sections~\ref{sec:analyticalBifurcation}--\ref{sec:3dVerification}).

As an explicit quantitative example, consider the incompressible Mooney--Rivlin model \cite[p.~547]{ADINA2012} with $c_1 = 1/8\,\mathrm{MPa}$ and $c_2 = 1/24\,\mathrm{MPa}$ ($c_2/c_1 = 1/3$). From $\D^2\gred(x,y)$ one obtains the radial stretch $\lambda_1 = \lambda_2 = s_{\mathrm{TK}} \approx 1.8297$ ($e_1 = \log x \approx 0.6041$) as the point where positive definiteness is lost, whereas the uniaxial and planar-tension paths remain inside the positive-definite domain across all stretches. Figure~\ref{Afshin_ADINACheckPlot_Example2} compares the positive-definiteness domain in the $(x,y)$ plane, the minimum eigenvalue of $\D^2\gred$, and the ADINA$^{\rm TM}$ indicators \eqref{eq:adina_congruence}--\eqref{eq:adina_ps_1dof}. At $c_2/c_1 = 1/3$, equation \eqref{eq:adina_branch_diff} selects the antisymmetric equibiaxial eigenvalue across the entire interval $-1 \le e_1 \le 1$, decreasing monotonically from $15.529$ to $-2.664\,\mathrm{MPa}$ and crossing zero at $e_1 = 0.6041$, whereas the constrained pure-shear indicator stays strictly positive with its minimum $1/\sqrt{3}\,\mathrm{MPa}$ at $e_1 = (\log 3)/4$.

ADINA$^{\rm TM}$--Bentley Communities KB0115733 (``Instability of Two-Term Mooney--Rivlin Model'') compares three incompressible laws with $E = 3\mu_0 \approx 1.0$: (1)~neo-Hookean ($c_1 = 1/6$, $c_2 = 0$); (2)~Mooney--Rivlin ($c_1 = 1/8$, $c_2 = 1/24$, Fig.~\ref{Afshin_ADINACheckPlot_Example2}); and (3)~three-term Ogden ($\mu_1 = 0.497$, $\alpha_1 = 1.3$; $\mu_2 = 0.001$, $\alpha_2 = 5.0$; $\mu_3 = -0.0079$, $\alpha_3 = -2.0$, rescaled from \cite[eq.~(7.2.31)]{OgdenBook} to $E = \tfrac{3}{2}\sum_{n=1}^3 \mu_n \alpha_n = 1.0004$). All three have rising uniaxial and equibiaxial curves; Table~\ref{tab:adina_bentley_examples} lists their indicators from \eqref{eq:adina_congruence}--\eqref{eq:adina_ps_1dof}. Material~1 satisfies $\D^2\gred \in \Sym^{++}(2)$ globally ($\inf_{\Rp^2}\lambda_{\min}(\D^2\gred) = 2c_1 = 1/3$). Material~2 loses equibiaxial positive definiteness at $s_{\mathrm{TK}} = 1.8297$ ($e_1 = 0.6041$), matching $e_1 \approx 0.6$ and the two KB0115733 finite-element tests (a plane-stress element with decreasing displacement under rising force and a pressurized cylinder jumping past critical pressure); in planar tension $\D^2\gred(x,1) \in \Sym^{++}(2)$ holds, yet $t_2^{\rm ps}$ overtakes $t_1^{\rm ps}$ at $x = 3.4675$ and edge wrinkling starts at $\lambda_{\mathrm{HS,2D}} = 4.3905$ ($\lambda_{\mathrm{HS,3D}} = 5.6472$) while ADINA$^{\rm TM}$ indicators stay positive. Material~3's $\alpha_3 = -2.0$ term is non-convex (Section~\ref{sec:whyConvexGred}), yet the positive powers keep $\lambda_{\min}(\D^2\gred) \ge 0.0996 > 0$ on $\Rp^2$ (minimum at $x = y \approx 2.5106$) and ADINA$^{\rm TM}$ indicators positive on $-1 \le e_1 \le 1$ by parameter-dependent cancellation.

\begin{table}[htbp]
\centering
\scriptsize
\setlength{\tabcolsep}{3.2pt}
\caption{Analytical stability verification of the three incompressible benchmark materials ($E \approx 1.0$) in ADINA$^{\rm TM}$--Bentley Communities KB0115733 evaluated via the exact matrix congruence \eqref{eq:adina_congruence}--\eqref{eq:adina_ps_1dof} and the thin-sheet surface complementing determinant \eqref{eq:surfaceComplementing}.}
\label{tab:adina_bentley_examples}
\begin{tabular}{@{}lcccccc@{}}
\toprule
Material model &
$\inf_{\Rp^2}\lambda_{\min}$ &
$\min\lambda_{\mathrm{eq}}^{\mathrm{ADINA}}$ &
$\min\lambda_{\mathrm{uni}}^{\mathrm{ADINA}}$ &
$\min KYY_{11}^{\rm ps}$ &
$s_{\mathrm{TK}}$ ($e_1$) &
$\lambda_{\mathrm{HS,2D}}$ \\
(KB0115733) & of $\D^2\gred$ & ($e_1 \in [-1,1]$) & ($e_1 \in [-1,1]$) & ($e_1 \in [-1,1]$) & & ($t_2^{\rm ps}=t_1^{\rm ps}$) \\
\midrule
1.~Neo-Hookean ($c_1 = 1/6$) & $+0.3333$ & $+0.3591$ & $+0.2453$ & $+0.5774$ & --- & --- \\
\begin{tabular}[t]{@{}l@{}}2.~Two-term Mooney--Rivlin\\ \quad ($c_1 = 1/8$, $c_2 = 1/24$)\end{tabular} & $-\infty$ & $-2.6642$ & $+0.5774$ & $+0.5774$ & $1.8297$ ($0.6041$) & $4.3905$ ($3.4675$) \\
\begin{tabular}[t]{@{}l@{}}3.~Three-term Ogden\\ \quad (rescaled \cite{OgdenBook})\end{tabular} & $+0.0996$ & $+0.3353$ & $+0.3807$ & $+0.4793$ & --- & --- \\
\bottomrule
\end{tabular}
\end{table}

\FloatBarrier
\FloatBarrier
\endgroup

\begingroup
\footnotesize
\section[Global lower bound for the potential energy of the planar-tension strip]{Global lower bound for the potential energy of the planar-tension strip}
\label{app:globalLowerBound}

Consider the full-thickness strip of Section~\ref{sec:stripFormulation} with the Ciarlet--Geymonat energy \eqref{eq:W_mr_com}. Let $\Omega_0 = (0, a_1) \times (0, a_2) \times (-a_3/2, a_3/2)$ and $V_0 = \abs{\Omega_0} = a_1 a_2 a_3$. We consider finite-energy deformations $\varphi(X) = X + u(X)$ in $W^{1,2}(\Omega_0; \R^3)$ with $F = \D_X\varphi$ and $J = \det F > 0$ almost everywhere. The back roller imposes $u_1 = 0$ on $X_1 = 0$ and the lateral guides impose $u_2 = 0$ on $X_2 \in \{0, a_2\}$. We fix translation along $e_3$ by $\int_{\Omega_0} u_3\,\mathrm{d}X = 0$. As in Section~\ref{sec:mrVerification}, $\Delta\Pi(\varphi) = \Pi(\varphi) - \Pi(\varphi_{\mathrm{hom}})$, where $\varphi_{\mathrm{hom}}$ is the homogeneous planar-tension state at the same nominal dead traction $t_{\mathrm{dead}}\,e_1$ on $X_1 = a_1$. We evaluate the bound at $t_{\mathrm{dead}} = 8.959595\,\mathrm{MPa}$.

Because $F_{22} = 1 + \partial u_2 / \partial X_2$ and the lateral guides impose $u_2 = 0$ on $X_2 \in \{0, a_2\}$, integrating along $X_2$ by the fundamental theorem of calculus forces the volume average of $F_{22}$ to equal unity:
\begin{equation}
    \int_{\Omega_0}(F_{22} - 1)\,\mathrm{d}X
    = \int_0^{a_1}\!\int_{-a_3/2}^{a_3/2}\bigl[u_2(X_1, a_2, X_3) - u_2(X_1, 0, X_3)\bigr]\,\mathrm{d}X_3\,\mathrm{d}X_1 = 0\,.
    \label{eq:meanF22Constraint}
\end{equation}
Any constant uniform lateral nominal traction $t_{\mathrm{lat}} \in \R$ therefore performs zero total external work on every deformation satisfying the lateral-guide condition. Adding $-t_{\mathrm{lat}}\int_{\Omega_0}(F_{22} - 1)\,\mathrm{d}X = 0$ leaves the dead-load potential energy $\Pi(\varphi) = \int_{\Omega_0}\bigl[W(F) - t_{\mathrm{dead}}(F_{11} - 1)\bigr]\,\mathrm{d}X$ (via \eqref{eq:meanLoadedEdgeStretch}) unchanged:
\begin{equation}
    \Pi(\varphi) = \int_{\Omega_0}\Bigl[W(F) - t_{\mathrm{dead}}(F_{11} - 1) - t_{\mathrm{lat}}(F_{22} - 1)\Bigr]\,\mathrm{d}X\,.
    \label{eq:lateralTractionIdentity}
\end{equation}
Dropping the kinematic compatibility condition $F = \D_X\varphi$, minimizing the local potential-energy density pointwise over all $F \in \GLp(3)$, dividing by $V_0$, and taking the supremum over $t_{\mathrm{lat}} \in \R$ yields a compatibility-relaxed pointwise lower bound valid for every admissible three-dimensional deformation, including arbitrary rotations and out-of-plane deflections. We denote the bound relative to homogeneous planar tension by $\Delta\pi_{\mathrm{inf}}$:
\begin{equation}
    \frac{\Pi(\varphi)}{V_0}
    \ge \sup_{t_{\mathrm{lat}} \in \R}\inf_{F \in \GLp(3)}
    \Bigl[W(F) - t_{\mathrm{dead}}(F_{11} - 1) - t_{\mathrm{lat}}(F_{22} - 1)\Bigr]
    {}= \frac{\Pi(\varphi_{\mathrm{hom}})}{V_0} + \Delta\pi_{\mathrm{inf}}\,.
    \label{eq:pointwiseLowerBound}
\end{equation}
Every fixed $t_{\mathrm{lat}} \in \R$ gives a valid lower bound in \eqref{eq:pointwiseLowerBound}, so we may evaluate $t_{\mathrm{lat}} > 0$. By objectivity and isotropy, $W(F)$ depends only on the principal stretches $\lambda_1, \lambda_2, \lambda_3 > 0$ (the eigenvalues of $U = \sqrt{F^T F}$). By von Neumann's trace inequality \cite{vonNeumann1937,Mirsky1975}, for prescribed principal stretches the external work density $t_{\mathrm{dead}} F_{11} + t_{\mathrm{lat}} F_{22} = \tr\bigl(\diag(t_{\mathrm{dead}}, t_{\mathrm{lat}}, 0)\,F^T\bigr)$ is maximized when $F$ is a positive diagonal stretch matrix whose entries are ordered in the same order as $(t_{\mathrm{dead}}, t_{\mathrm{lat}}, 0)$. The pointwise infimum in \eqref{eq:pointwiseLowerBound} therefore takes the same value when restricted to positive diagonal stretch matrices $F = \diag(\lambda_1, \lambda_2, \lambda_3)$.

Consider first the equibiaxial candidate traction $t_{\mathrm{lat}} = t_{\mathrm{dead}}$, which recovers the equibiaxial dead-load problem of Sections~\ref{sec:convexity_plots}--\ref{sec:whyConvexGred}. For the equal-coefficient Ciarlet--Geymonat compressible Mooney--Rivlin energy \eqref{eq:W_mr_com} ($c_1 = c_2 = 1\,\mathrm{MPa}$, $c_{\mathrm{vol}} = 11980/3\,\mathrm{MPa}$), write a positive diagonal stretch state in terms of the in-plane area ratio $J_\parallel \colonequals \lambda_1 \lambda_2 > 0$, the sum $\lambda_1 + \lambda_2 > 0$, and $\lambda_3^2 > 0$, so that $I_1 = (\lambda_1 + \lambda_2)^2 - 2J_\parallel + \lambda_3^2$, $I_2 = J_\parallel^2 + \bigl[(\lambda_1 + \lambda_2)^2 - 2J_\parallel\bigr]\lambda_3^2$, and $J = J_\parallel \lambda_3$. At fixed $J_\parallel, \lambda_3 > 0$, the local potential density $W\bigl(\diag(\lambda_1, \lambda_2, \lambda_3)\bigr) - t_{\mathrm{dead}}(\lambda_1 + \lambda_2)$ is a strictly convex quadratic in $\lambda_1 + \lambda_2$, namely $c_1(1 + \lambda_3^2)(\lambda_1 + \lambda_2)^2 - t_{\mathrm{dead}}(\lambda_1 + \lambda_2)$ up to terms independent of $\lambda_1 + \lambda_2$, with unique stationary point $\lambda_1 + \lambda_2 = t_{\mathrm{dead}}/\bigl[2 c_1(1 + \lambda_3^2)\bigr] > 0$. Substituting this expression back leaves a bounded negative term together with the $\lambda_3$-independent term $c_1(J_\parallel^2 - 2J_\parallel)$ (growing quadratically for large $J_\parallel$), a $\lambda_3^2$-term whose coefficient satisfies $c_1(1 - 2J_\parallel) + \frac{c_{\mathrm{vol}}}{4} J_\parallel^2 \ge c_1 - 4c_1^2/c_{\mathrm{vol}} > 0$ (since $c_{\mathrm{vol}} > 4c_1$), and logarithmic terms that diverge to $+\infty$ under extreme compression ($J_\parallel \to 0^+$ or $\lambda_3 \to 0^+$). Relaxing $(\lambda_1 + \lambda_2)^2 \ge 4J_\parallel$ to $(\lambda_1 + \lambda_2, J_\parallel, \lambda_3) \in \Rp^3$, the objective grows quadratically at large stretches and therefore attains its global minimum at an interior equilibrium satisfying the three stationarity equations
\begin{equation}
    \lambda_3^2 = \frac{c_{\mathrm{vol}} + 12 c_1 - 4 c_1 J_\parallel(J_\parallel - 1)}{c_{\mathrm{vol}} J_\parallel^2 - 4 c_1 J_\parallel}\,, \quad
    (\lambda_1 + \lambda_2)^2 = (J_\parallel - 1)\!\left(1 + \frac{J_\parallel}{\lambda_3^2}\right)\,, \quad
    t_{\mathrm{dead}} = 2 c_1(1 + \lambda_3^2)(\lambda_1 + \lambda_2)\,.
    \label{eq:compressibleUniqueness}
\end{equation}
Positivity of $(\lambda_1 + \lambda_2)^2$ requires $J_\parallel > 1$, which ensures $c_{\mathrm{vol}} J_\parallel^2 - 4 c_1 J_\parallel > 0$. For $1 < J_\parallel \le 3/2$ one has $0.44 < \lambda_3^2 < 1.01$ and $t_{\mathrm{dead}} < 5\,c_1 = 5\,\mathrm{MPa}$. For $J_\parallel > 3/2$ (where the numerator of $\lambda_3^2$ remains positive), $\lambda_3^2$ lies in $(0, 1/2)$ and decreases strictly with $J_\parallel$, whereas $(1 + \lambda_3^2)^2(J_\parallel + \lambda_3^2)/\lambda_3^2$ decreases strictly with $\lambda_3^2$ on $(0, 1/2)$ and increases strictly with $J_\parallel$; hence $t_{\mathrm{dead}}(J_\parallel)$ increases strictly with $J_\parallel$. At $t_{\mathrm{dead}} = 8.959595\,\mathrm{MPa}$, \eqref{eq:compressibleUniqueness} has the unique root $J_\parallel \approx 2.1924054$, which satisfies $(\lambda_1 + \lambda_2)^2 > 4J_\parallel$ strictly and uniquely determines the ordered minimizing principal stretches $(\lambda_+, \lambda_-, \lambda_3) = (2.96944, 0.73832, 0.45631)$ together with the two diagonal minimizers $F_A = \diag(\lambda_+, \lambda_-, \lambda_3)$ and $F_B = \diag(\lambda_-, \lambda_+, \lambda_3)$. To see that $t_{\mathrm{lat}} = t_{\mathrm{dead}}$ yields the tightest bound in \eqref{eq:pointwiseLowerBound}, observe that $F_A$ and $F_B$ share the same minimum local potential-energy density at $t_{\mathrm{lat}} = t_{\mathrm{dead}}$. For any $t_{\mathrm{lat}} \neq t_{\mathrm{dead}}$, the integrands at $F_A$ and $F_B$ shift by $(t_{\mathrm{lat}} - t_{\mathrm{dead}})(1 - \lambda_-)$ and $(t_{\mathrm{lat}} - t_{\mathrm{dead}})(1 - \lambda_+)$, respectively; because $\lambda_- < 1 < \lambda_+$, one of these shifts is strictly negative, so the pointwise infimum lies strictly below its value at $t_{\mathrm{lat}} = t_{\mathrm{dead}}$. Evaluating \eqref{eq:pointwiseLowerBound} at this traction gives
\[
    \Delta\pi_{\mathrm{inf}} = W(F_A) - t_{\mathrm{dead}}(\lambda_+ + \lambda_- - 2) - \frac{\Pi(\varphi_{\mathrm{hom}})}{V_0} \approx -284.36\,\mathrm{kJ/m^3}
\]
(rounded to $-284.4\,\mathrm{kJ/m^3}$, compared with $-285.3\,\mathrm{kJ/m^3}$ in the incompressible limit), so that $\Delta\Pi(\varphi)/V_0 \ge \Delta\pi_{\mathrm{inf}}$ for every admissible three-dimensional deformation $\varphi$.

In an ideal zero-interface strip composed solely of the two diagonal states $F_A$ and $F_B$, the lateral-guide constraint \eqref{eq:meanF22Constraint} fixes their proportions in both the reference strip and its deformed length along $e_2$. Let $f_A^0 \in (0, 1)$ denote the reference length (and reference volume) fraction occupied by the extended diagonal state $F_A$, and $1 - f_A^0$ that occupied by the retracted state $F_B$. Enforcing $f_A^0 \lambda_- + (1 - f_A^0)\lambda_+ = 1$ from \eqref{eq:meanF22Constraint} gives
\begin{equation}
    f_A^0 = \frac{\lambda_+ - 1}{\lambda_+ - \lambda_-}\,, \qquad
    \frac{f_A^0}{1 - f_A^0} = \frac{\lambda_+ - 1}{1 - \lambda_-}\,.
    \label{eq:leverRuleRef}
\end{equation}
Along the guide direction $e_2$, the extended state contracts by factor $\lambda_-$ whereas the retracted state expands by factor $\lambda_+$. Their deformed length fractions along $e_2$ are therefore $f_A \colonequals \lambda_- f_A^0$ and $1 - f_A = \lambda_+(1 - f_A^0)$, giving
\begin{equation}
    f_A = \frac{\lambda_-(\lambda_+ - 1)}{\lambda_+ - \lambda_-}\,, \qquad
    1 - f_A = \frac{\lambda_+(1 - \lambda_-)}{\lambda_+ - \lambda_-}\,, \qquad
    \frac{f_A}{1 - f_A} = \frac{1 - \lambda_+^{-1}}{\lambda_-^{-1} - 1}\,.
    \label{eq:leverRuleDef}
\end{equation}
Reference equal division ($f_A^0 = 1/2$) occurs if and only if the arithmetic mean equals unity, $(\lambda_+ + \lambda_-)/2 = 1$, whereas deformed equal division along $e_2$ ($f_A = 1/2$) occurs if and only if the harmonic mean equals unity, $\lambda_+^{-1} + \lambda_-^{-1} = 2$. At $t_{\mathrm{dead}} = 8.9596\,\mathrm{MPa}$ ($(\lambda_+, \lambda_-) = (2.96944, 0.73832)$), equations \eqref{eq:leverRuleRef}--\eqref{eq:leverRuleDef} give reference fractions $f_A^0 = 88.3\%$ and $1 - f_A^0 = 11.7\%$ (ratio $7.53{:}1$), projecting to deformed $e_2$-length fractions $f_A = 65.2\%$ and $1 - f_A = 34.8\%$ (ratio $1.87{:}1$, close to $2{:}1$) because the retracted region expands nearly threefold along $e_2$. This deformed ratio varies with both the strain-energy function and the dead load. For the present equal-coefficient compressible Mooney--Rivlin strip, equibiaxial asymmetric phase splitting begins at the homogeneous planar-tension crossover $\lambda_- = 1$ ($f_A^0 = f_A = 100\%$), corresponding to the onset traction $t_0 = 7.50305\,\mathrm{MPa}$ ($\lambda_+ = 2.00080$). As the load increases, $f_A/(1 - f_A)$ falls through $1.87$ at $t_{\mathrm{dead}} = 8.9596\,\mathrm{MPa}$, reaches equal deformed lengths along $e_2$ ($f_A = 1/2$, $\lambda_+^{-1} + \lambda_-^{-1} = 2$) at $t_{1:1} = 11.60674\,\mathrm{MPa}$ ($\lambda_+ = 4.44092$, $\lambda_- = 0.56344$, $f_A^0 = 88.7\%$), and reverses to $f_A < 1/2$ at higher loads.

In contrast, the reference fraction $f_A^0$ obeys a model-independent lower bound for every isotropic incompressible hyperelastic solid ($\lambda_+ \lambda_- \lambda_3 = 1$) forming two diagonal states at a minimizer $(\lambda_+, \lambda_-, \lambda_3)$ of $W(F) - t_{\mathrm{dead}}(F_{11} + F_{22})$ with $t_{\mathrm{dead}} > 0$ and $\lambda_+ > 1 > \lambda_- > 0$. Minimality requires $\lambda_- \ge \lambda_3$: if instead $\lambda_3 > \lambda_-$, exchanging the second and third principal stretches leaves $W(F)$ unchanged by isotropy while increasing the external work $t_{\mathrm{dead}}(\lambda_+ + \lambda_3) > t_{\mathrm{dead}}(\lambda_+ + \lambda_-)$. Combining $\lambda_- \ge \lambda_3$ with incompressibility $\lambda_3 = (\lambda_+ \lambda_-)^{-1}$ gives $\lambda_+ \ge \lambda_-^{-2}$. Substituting this inequality into \eqref{eq:leverRuleRef} yields, for all $\lambda_- \in (0, 1)$,
\begin{equation}
    \frac{f_A^0}{1 - f_A^0} = \frac{\lambda_+ - 1}{1 - \lambda_-} \ge \frac{\lambda_-^{-2} - 1}{1 - \lambda_-}
    = \frac{1 + \lambda_-}{\lambda_-^2} > 2
    \qquad \Longrightarrow \qquad f_A^0 > \frac{2}{3}\,,
    \label{eq:refFractionBound}
\end{equation}
where $(1 + \lambda_-)/\lambda_-^2 > 2$ follows from $(1 + \lambda_-) - 2\lambda_-^2 = (1 - \lambda_-)(1 + 2\lambda_-) > 0$ on $(0, 1)$. For any isotropic incompressible energy producing two diagonal phases, the extended phase therefore always occupies more than two thirds of the reference strip, whereas the deformed ratio $f_A/(1 - f_A)$ has no such universal bound.

Returning to the compressible strip \eqref{eq:W_mr_com} at $t_{\mathrm{dead}} = 8.959595\,\mathrm{MPa}$, dead loading also suppresses local material rotations and forbids any zero-energy transition between phases. For any deformation gradient $F \in \GLp(3)$ having the unique minimizing principal stretches $(\lambda_+, \lambda_-, \lambda_3)$ of \eqref{eq:compressibleUniqueness}, write the polar decompositions $F = R U = V R$ with $R \in \SO(3)$, $U = \sqrt{F^T F} \in \Sym^{++}(3)$, and $V = R U R^T \in \Sym^{++}(3)$. Expanding $\iprod{U.(R^T.e_i - e_i), R^T.e_i - e_i} = V_{ii} + U_{ii} - 2 F_{ii}$ and using $\tr U = \tr V = \lambda_+ + \lambda_- + \lambda_3$ yields the identity
\begin{equation}
    2(\lambda_+ + \lambda_- - F_{11} - F_{22})
    = \iprod{(U + V).e_3, e_3} - 2\lambda_3 + \sum_{i=1}^2 \iprod{U.(R^T.e_i - e_i), R^T.e_i - e_i} \ge 0\,.
    \label{eq:deadLoadNoRotation}
\end{equation}
Because $U$ and $V$ are positive definite with smallest eigenvalue $\lambda_3$, equality holds in \eqref{eq:deadLoadNoRotation} if and only if $R^T.e_1 = e_1$ and $R^T.e_2 = e_2$ (which forces $R = \id_3$ in $\SO(3)$ and hence $F = U = U^T$) together with $U.e_3 = \lambda_3 e_3$. Every element of the minimizing set $\mathcal{M} \subset \GLp(3)$ of $W(F) - t_{\mathrm{dead}}(F_{11} + F_{22})$ is therefore a rotation-free pure stretch $U$ sharing $U.e_3 = \lambda_3 e_3$, constant trace $\tr U = \lambda_+ + \lambda_- + \lambda_3$, and constant first invariant $I_1(F) = \norm{U}^2 = \lambda_+^2 + \lambda_-^2 + \lambda_3^2$. For any two distinct pure stretches $F^+, F^- \in \mathcal{M}$, the third row and column of $F^+ - F^-$ vanish while the $2 \times 2$ in-plane block $F_\parallel^+ - F_\parallel^-$ is non-zero, symmetric, and trace-free, so
\begin{equation}
    \det(F_\parallel^+ - F_\parallel^-) = -(F_{11}^+ - F_{11}^-)^2 - (F_{12}^+ - F_{12}^-)^2 < 0\,,
    \label{eq:hadamardIncompatibility}
\end{equation}
which gives $\rank(F^+ - F^-) = 2$. By Hadamard's kinematic jump condition (requiring $\rank(F^+ - F^-) = 1$ across a coherent sharp interface), no two distinct states in $\mathcal{M}$ can meet along a sharp zero-energy interface. Purely kinematically, an in-plane rigid rotation by $\chi = \pm\arccos\bigl[2\lambda_+ \lambda_- / (\lambda_+^2 + \lambda_-^2)\bigr] \approx \pm 62.1^\circ$ restores a rank-one connection between $F_A$ and $F_B$ along reference planes at $\pm 45^\circ$, but under equibiaxial dead loading it incurs the positive external-work penalty $t_{\mathrm{dead}}(\lambda_+ + \lambda_-)(1 - \cos\chi) > 0$.

The compressible Ciarlet--Geymonat Mooney--Rivlin energy \eqref{eq:W_mr_com} ($c_1, c_2, c_{\mathrm{vol}} > 0$) is strongly Legendre--Hadamard elliptic on all of $\GLp(3)$, and the incompressible Mooney--Rivlin energy ($c_1 > 0$, $c_2 \ge 0$) is so on all of $\SL(3)$. Consequently, without interfacial forces, neither model admits piecewise-$C^1$ equilibria with sharp shear bands or other coherent gradient discontinuities, even when the deformation gradient lies outside $\mathcal{M}$ (see \cite{knowles1978failure,rosakis1990ellipticity} for the general relation between strong ellipticity and gradient discontinuities).

This leaves smooth transition layers, but no admissible deformation, smooth or not, attains the bound. Equality in \eqref{eq:pointwiseLowerBound} would require a homogeneous deformation with gradient in $\mathcal{M}$, which violates the lateral guides. To see this, set $t_{\mathrm{lat}} = t_{\mathrm{dead}}$, so that the local excess over the pointwise minimum is non-negative. If its integral vanishes, then $F = \D_X\varphi = U \in \mathcal{M}$ almost everywhere in $\Omega_0$. Writing $\partial_j = \partial/\partial X_j$ and $\Delta_X = \sum_{j=1}^3 \partial_j^2$, we have $\partial_j\varphi_i = \partial_i\varphi_j$ and $\div_X\varphi = \tr U = \mathrm{const}$. For each $i \in \{1, 2, 3\}$, the distributional Laplacian satisfies
\[
\begin{aligned}
    -\iprod{\Delta_X\varphi_i,\zeta}_{\mathcal{D}'(\Omega_0),\mathcal{D}(\Omega_0)}
    &= \int_{\Omega_0}\iprod{\D_X\varphi_i,\D_X\zeta}\,\mathrm{d}X
     = \sum_{j=1}^3\int_{\Omega_0}\partial_i\varphi_j\,\partial_j\zeta\,\mathrm{d}X \\
    &= -\sum_{j=1}^3\int_{\Omega_0}\varphi_j\,\partial_j\partial_i\zeta\,\mathrm{d}X
     = \int_{\Omega_0}(\tr U)\,\partial_i\zeta\,\mathrm{d}X = 0
    \qquad \forall\,\zeta\in C_c^\infty(\Omega_0)\,,
\end{aligned}
\]
where the mixed derivatives of $\zeta$ commute. By Weyl's lemma each $\varphi_i$ has a smooth harmonic representative in $\Omega_0$, so $U_{ij} = \partial_j\varphi_i$ is harmonic there. Since $\norm{U}^2$ is constant almost everywhere and hence everywhere by continuity,
\[
    0 = \Delta_X\bigl(\norm{U}^2\bigr)
    = 2\sum_{i,j=1}^3\bigl(\norm{\D_X U_{ij}}^2 + U_{ij}\Delta_X U_{ij}\bigr)
    = 2\sum_{i,j=1}^3\norm{\D_X U_{ij}}^2
    \qquad \text{in }\Omega_0\,.
\]
Thus $\D_X U = 0$, and connectedness of $\Omega_0$ gives $\varphi(X) = U.X + \varphi_0$ with constant $U \in \mathcal{M}$ and $\varphi_0 \in \R^3$. As $U.e_3 = \lambda_3 e_3$ and $U = U^T$, we have $U_{23} = 0$. The trace $u_2 = 0$ on $X_2 = 0$ yields $U_{21} = U_{12} = 0$ and $(\varphi_0)_2 = 0$, and the trace on $X_2 = a_2$ then yields $U_{22} = 1$, contradicting $U_{22} \in \{\lambda_-, \lambda_+\}$ because $\lambda_- < 1 < \lambda_+$.

A minimizer exists by the direct method of nonlinear elasticity \cite{ball1976convexity,ciarlet1982lois}, since \eqref{eq:W_mr_com} is polyconvex and diverges as $J \downarrow 0$. Its quadratic growth in $F$, $\Cof F$, and $J$ controls the linear dead-load work, while the trace conditions and the zero mean of $u_3$ control translations. A minimizing sequence therefore admits a subsequence converging weakly in $W^{1,2}(\Omega_0;\R^3)$ and strongly in $L^2(\Omega_0;\R^3)$, with cofactors and determinants bounded in $L^2(\Omega_0)$. Writing the second-order minors in divergence form identifies the weak cofactor limit, and the Piola identity $3\det F = \div_X\bigl((\Cof F)^T.\varphi\bigr)$ for $F = \D_X\varphi$ identifies the weak determinant limit. Weak lower semicontinuity yields a minimizer. Since equality in \eqref{eq:pointwiseLowerBound} is impossible, at this load every finite strip satisfies
\[
    \Delta\pi_{\mathrm{inf}} < \min_\varphi \frac{\Delta\Pi(\varphi)}{V_0}\,.
\]
Every admissible deformation therefore leaves $\mathcal{M}$ on a set of positive reference volume.

Although this excess energy above $\Delta\pi_{\mathrm{inf}}$ is strictly positive on every finite strip, its value per unit reference volume vanishes in the long-strip limit $a_2/a_1 \to \infty$. For any strip long enough that $a_1/2 < \min(f_A^0, 1 - f_A^0) a_2$, consider the explicit $C^1$ kinematically admissible deformation field
\begin{equation}
    \begin{aligned}
        \varphi(X) &= \biggl(\bigl(\lambda_+ + \lambda_- - b(X_2)\bigr) X_1,\; \int_0^{X_2} b(Y_2)\,\mathrm{d}Y_2,\; \lambda_3 X_3\biggr)\,, \\
        b(X_2) &= \begin{cases}
            \lambda_-\,, & X_2 \le f_A^0 a_2 - a_1/2\,, \\
            \dfrac{\lambda_+ + \lambda_-}{2} + \dfrac{\lambda_+ - \lambda_-}{2}\sin\!\left(\dfrac{\pi(X_2 - f_A^0 a_2)}{a_1}\right), & \abs{X_2 - f_A^0 a_2} < a_1/2\,, \\[0.6em]
            \lambda_+\,, & X_2 \ge f_A^0 a_2 + a_1/2\,.
        \end{cases}
    \end{aligned}
    \label{eq:smoothAdmissibleDeformation}
\end{equation}
At both transition endpoints $X_2 = f_A^0 a_2 \pm a_1/2$, $b$ matches $\lambda_\pm$ with $b' = 0$, so $\varphi \in C^1(\overline{\Omega}_0; \R^3)$ has a continuous deformation gradient without jumps. Odd symmetry of the sine term about $f_A^0 a_2$ gives $a_2^{-1}\int_0^{a_2} b(Y_2)\,\mathrm{d}Y_2 = f_A^0 \lambda_- + (1 - f_A^0)\lambda_+ = 1$, so \eqref{eq:smoothAdmissibleDeformation} satisfies the back roller ($u_1 = 0$ on $X_1 = 0$), the lateral guides ($u_2 = 0$ on $X_2 \in \{0, a_2\}$), and zero-mean $u_3 = (\lambda_3 - 1)X_3$ identically. Everywhere in $\Omega_0$, the volume ratio satisfies $J = \det(\D_X\varphi) = \lambda_3\bigl[\lambda_+ \lambda_- + (b - \lambda_-)(\lambda_+ - b)\bigr] \ge \lambda_3 \lambda_+ \lambda_- > 0$, while the shear component $F_{12} = -b'(X_2) X_1$ ($F_{21} = 0$) satisfies the uniform bound $\abs{F_{12}} \le \frac{\pi}{2}(\lambda_+ - \lambda_-)$. For fixed material and load ratios, the excess density in \eqref{eq:lateralTractionIdentity} is bounded by a constant times $c_1$ in the width-$a_1$ transition layer and vanishes outside it (where $\D_X\varphi$ equals $F_A$ or $F_B$). The layer occupies the reference volume fraction $a_1/a_2$. Comparison with \eqref{eq:smoothAdmissibleDeformation} therefore gives
\[
    0 < \min_\varphi \frac{\Delta\Pi(\varphi)}{V_0} - \Delta\pi_{\mathrm{inf}}
    = O\!\left(c_1\frac{a_1}{a_2}\right)
    \qquad \text{as } a_2/a_1 \to \infty\,.
\]

\FloatBarrier
\endgroup

\footnotesize
\section*{References}
\addcontentsline{toc}{section}{References}
\setlength{\bibitemsep}{1.25pt}
\printbibliography[heading=none]

\end{document}